\documentclass[a4paper, english]{amsart}
\usepackage[english]{babel}
\usepackage{csquotes}
\usepackage[T1]{fontenc}
\usepackage{geometry}
\usepackage{amssymb} 
\usepackage[style=alphabetic]{biblatex}
\usepackage[pdflang=en, bookmarksdepth=2]{hyperref}
\usepackage{my-macros-en}
\usepackage{booktabs}

\theoremstyle{plain}
\newtheorem*{thmintro}{Theorem}

\title{The weighted fundamental lemma via $p$-adic integration}

\author{Léo Gratien and Xavier Pigé}
\begin{document}
\begin{abstract}
We prove the geometric stabilization identities underlying the global weighted fundamental lemmas, in their standard and non-standard forms, for quasi-split groups. The proof combines the $p$-adic integration method of Groechenig, Wyss and Ziegler with the geometry of the truncated Hitchin fibration of Chaudouard and Laumon, generalized to the quasi-split setting by Halleck-Dubé.
\end{abstract}

\maketitle

\tableofcontents

\section{Introduction}

\subsection{Context and motivation} 
We establish the geometric stabilization identities of the global weighted fundamental lemmas, standard and non-standard, for quasi-split group schemes over a smooth proper curve over a finite field, under the hypotheses specified below.

These lemmas were conjectured in the context of the stabilization of the Arthur--Selberg trace formula, the main tool for studying automorphic representations and comparing them across different reductive groups. The trace formula expresses in two ways the trace of a convolution operator on the space of automorphic forms: on the one hand a spectral expansion involving automorphic representations, on the other hand a geometric expansion involving orbital integrals.

At the heart of this analysis lies the principle of endoscopy, developed among others by Langlands, Shelstad, Kottwitz and Arthur. The aim is to rewrite certain invariant distributions on a reductive group $G$ in terms of stable distributions on its endoscopic groups $H$. This stabilization process requires local identities between orbital integrals on $G$ and stable orbital integrals on $H$.

An additional difficulty appears in Arthur's trace formula. The geometric side, taken naively, does not converge; a truncation procedure is necessary. It gives rise to weighted orbital integrals $J^G_M(\gamma,f)$, indexed by the Levi subgroups $M$ of $G$, whose integrands involve a weight $v_M^G$ depending on the geometry of the parabolic reductions with Levi $M$. When $M=G$, one recovers ordinary orbital integrals. The weighted fundamental lemma refers to the local identities between these contributions and those of the endoscopic groups.
\medskip

The geometric nature of these identities was gradually brought to light through the study of affine Springer fibres, introduced by Kazhdan and Lusztig \cite{kazhdan_fixed_1988}. Over a local field of positive characteristic, orbital integrals (of units) are interpreted as point counts of these fibres, then as traces of Frobenius on their cohomology. The work of Goresky, Kottwitz and MacPherson \cite{goresky_homology_2004} made the fundamental lemmas conditional on purity properties of the cohomology of these affine Springer fibres. Despite substantial progress in this direction, this route remains open.

The decisive observation that allowed B. C. Ngô to prove the fundamental lemma for Lie algebras \cite{ngo_lemme_2010} was to organize these fibres into a family, the Hitchin fibration. It has good geometric properties, such as properness over the anisotropic locus. This allows precise control of its cohomology via the Beilinson--Bernstein--Deligne--Gabber decomposition theorem for perverse sheaves and Ngô's support theorem. The work \cite{ngo_lemme_2010} thus settles the anisotropic case.

\subsection{The weighted fundamental lemma}

The question of the weighted case naturally arises. The approach to geometric stabilization via perverse sheaves, relating the cohomologies of the Hitchin stack for $G$ and for its endoscopic groups, has since been the main tool in the approach to the fundamental lemmas -- it is however not the approach followed here, as will be explained below. Ngô's approach was generalized by P.-H. Chaudouard and G. Laumon \cite{chaudouard_lemme_2010, chaudouard_lemme_2012}, one of whose main achievements is a geometric truncation procedure for the Hitchin stack mimicking Arthur's truncation mentioned above. Their observation is that Arthur's truncation has a geometric analogue on Hitchin fibrations, and that the convex sets whose volume is Arthur's weight $v_M^G$ are naturally interpreted in this fibration. To this end, one associates with a Higgs bundle, from the degrees of its parabolic reductions, a polytope in the real space of cocharacters. A GIT-inspired stability condition gives rise to a stack whose point count gives exactly the weighted orbital integrals.

A bundle is $\xi$-stable if its convex set contains $\xi$, a generic parameter in this real space. The stacks of $\xi$-stable bundles are smooth, Deligne--Mumford, tame and proper over the base of $M$-elliptic characteristics. Chaudouard and Laumon then extend the support theorems to this situation and obtain a proof of the standard weighted fundamental lemma for split reductive groups over the finite field $k$.

It remained, within Arthur's programme on the endoscopy of classical groups, to treat the quasi-split case. Monodromy acts on the root data, the Levi subgroups, the convex sets, the stability conditions, and so on. This additional effort of lifting weights and untangling roots was completed very recently by C. Halleck-Dubé \cite{halleck-dube_weighted_2026}. In her thesis, she establishes the essential geometric properties, proves a cohomological version of the weighted fundamental lemma and of its non-standard variant, and gives an arithmetic statement of it.

\subsection{The proof by \texorpdfstring{$p$}{p}-adic integration}
Another route appeared in the work of M. Groechenig, D. Wyss and P. Ziegler \cite{groechenig_geometric_2020}, recently corrected with X. Li \cite{groechenig_twisted_2026}. The Hitchin systems for two dual groups give an example of a mirror pair, in the sense of \cite{SYZ}. One of the expectations of mirror symmetry is a duality between the generic fibres of the two fibrations. It is realized by Donagi and Pantev \cite{donagi_langlands_2012} for dual Hitchin systems. In \cite{groechenig_mirror_2020}, the authors combine these results with $p$-adic integration to prove, for $\mathrm{SL}_n$ and $\mathrm{PGL}_n$, the topological mirror symmetry of \cite{HT}. In a second paper, Groechenig, Wyss and Ziegler directly compare point counts by $p$-adic integration to establish stabilization. It is this second approach that we seek to extend to the weighted fundamental lemma. 

The standard case illustrates the principle of this geometric approach, which carries over almost unchanged to the weighted fundamental lemma. It rests on a classical fact of $p$-adic integration. If $\cO$ is the ring of integers of a local field $F$ with residue field $k$ and $X/\cO$ is a smooth scheme, then there is a canonical measure $\mu$ on $X(F)$, called the Weil measure, such that $\mu(X(\cO)) = q^{-\dim X}\,\# X(k)$, where $q=|k|$. A stack-theoretic analogue was developed by Yasuda, Denef and Loeser \cite{yasuda_motivic_2006, denef_motivic_2002} and, in the form we use, Groechenig, Wyss and Ziegler \cite[Theorem 2.21]{groechenig_geometric_2020}. The advantage is that we can compute the integral by Fubini's theorem and restrict the base to a dense open subset. Generically, the Hitchin fibration is a torsor, trivialized by the Kostant--Hitchin section, under a Picard stack which is itself generically a Beilinson $1$-motive, a stack-theoretic generalization of an abelian variety. Moreover, the Picard stacks attached to Langlands dual groups are dual as Beilinson $1$-motives. This duality extends that of abelian varieties (\cite{donagi_langlands_2012} over $\C$ and \cite{chen_geometric_2017} in positive characteristic). Using the classical fact that dual abelian varieties have the same volume, together with local Tate duality, Groechenig, Wyss and Ziegler prove an equality of volumes and hence of point counts for the Hitchin fibres of Langlands dual groups, or more precisely for their twisted inertia stacks. A decomposition theorem for twisted inertia, stated in \cite{groechenig_geometric_2020} and corrected and strengthened in \cite{groechenig_twisted_2026}, then yields the fundamental lemma.

\medskip 

This approach is thus similar to Ngô's in its geometric content, with the major novelty of using Chen--Zhu duality, generalized to quasi-split groups. On the counting side, however, it is far more elementary: instead of relying on the powerful machinery of perverse sheaves, it only uses simple integration arguments, in particular Fubini's theorem. Moreover, it is in a sense more intrinsic, more motivic, which allowed Forey, Loeser and Wyss \cite{forey_motivic_2026} to use this approach to establish a motivic version of the fundamental lemma -- recall in this regard that motivic integration, via the transfer principle, is already the main way to deduce from the fundamental lemma in characteristic $p$, obtained by the geometric approach, its analogue in mixed characteristic, as done by Cluckers, Hales and Loeser \cite{cluckers_transfer_2007}. Their argument gives a conceptual interpretation of Waldspurger's explicit proof of the change of characteristic \cite{waldspurger_endoscopie_2006}.

\subsection{Main results} 
\subsubsection{Geometric stabilization} Let $G$ and $\widehat G$ be Langlands dual groups over a curve $X$, let $M$ and $\widehat M$ be corresponding standard Levi subgroups, and let $a$ be an $M$-elliptic point of their common Hitchin base. We impose the hypotheses of Convention \ref{conv_hyp} throughout.

In these statements, $N^\lambda_a(H)=C_M\,q^{-\dim(\cM_H)/2}\,\#^\lambda\sfM^{\xi_\cE}_{H,a_H}(k)$ denotes the normalized $\lambda$-isotypic count of the truncated Hitchin fibre attached to a coendoscopic datum $\cE$ over $a$ with group $H=H_\cE$ (Definition \ref{def_comptage_norm}). We set $c_M=|Z_M^\Gamma/(Z_M^0)^\Gamma|^{-1}$ (see \eqref{eq_cGM}) and write $C_M$ for the constant in Definition \ref{def_comptage_norm}, and similarly for $\widehat M$.

\begin{thmintro}[Non-standard geometric stabilization, Th. \ref{thm_stab_NS}] We have

\[c_MC_M^{-1}\sum_{\cE\in\cE_{G,1}(a)} N^1_a(H_\cE) = c_{\widehat M}C_{\widehat M}^{-1}\sum_{\widehat\cE\in\cE_{\hG,1}(a)}N^1_a(\widehat H_{\widehat\cE}),\]
where the sums run respectively over the elliptic coendoscopic data of $G$ and of $\widehat G$ above $a$, of central type in $M$ and $\widehat M$.
\end{thmintro}

\begin{thmintro}[Standard geometric stabilization, Th. \ref{thm_stab_lambda}]
For every $M$-elliptic character $\lambda$, we have
\[c_MC_M^{-1}\sum_{\cE\in\cE_{G,1}(a)} N^\lambda(H_\cE) = c_{\widehat M}C_{\widehat M}^{-1}\sum_{\widehat\cE\in\cE_{\hG,\lambda}(a)}N^1(\widehat H_{\widehat\cE}),\]
where the sum on the left runs over the same data as before, while the one on the right runs over the elliptic coendoscopic data of $\widehat G$ whose type coincides with $\lambda^{-1}$ modulo the centre of $\widehat M$.
\end{thmintro}

\begin{rmk*}
We have stated the geometric stabilization identities in terms of normalized counts. In \S\ref{sec_stabilisation_orbitale} we reformulate them in terms of normalized stable counts, defined inductively (Definition \ref{def_comptage_st}) in analogy with stable orbital integrals. An inductive calculation yields Corollaries \ref{cor_stab_geo_NS_v3} and \ref{cor_stab_lambda_v2}, the analogues of the standard and non-standard global weighted fundamental lemmas, respectively \cite[Theorem 15.18 and Corollary 17.14]{halleck-dube_weighted_2026}.

Halleck-Dubé's point-counting formula \cite[Theorem 15.11]{halleck-dube_weighted_2026} then relates these identities to global stable and weighted orbital integrals.

Our approach also allows us to dispense with
the assumption $a\in\A^{\mathrm{bon}}$ in
\cite[Theorem 15.18 and Corollary 17.14]{halleck-dube_weighted_2026}.
\end{rmk*}

\subsubsection{New ingredients}

A proof of the weighted fundamental lemma for quasi-split groups by $p$-adic means requires developing two distinct aspects: the truncated Hitchin fibration and its properties must be established for every group; the techniques of $p$-adic integration must be generalized to this slightly richer geometry. We shall freely use the results of the thesis of C. Halleck-Dubé \cite{halleck-dube_weighted_2026} concerning the first aspect. Our aim is to highlight the developments required for the second; we single out five new ingredients.
\medskip 

\emph{Axiomatics.} \cite{groechenig_geometric_2020} defines a substack of the Picard stack, $\sfP^\square\subset \sfP$, which carries the Poincaré biextension. Above an $M$-elliptic point, the degree-zero Picard stack respects the truncation and the regular locus may contain several orbits. Section \S\ref{ssec_dualite} formulates a common axiomatics and gives the following geometric meaning to the square Picard stack. Stein factorization organizes the geometric connected components of the Hitchin fibration. The square Picard stack is the kernel of the action of the Picard stack on the torsor of generic components (\S\ref{sssec_feuilles}). This dispenses with the stacks $\widetilde\cM_G^\blacksquare$, $\widetilde\cM_\cE^\blacklozenge$ and $\widetilde\cP_\cE^\blacklozenge$ of \cite{groechenig_geometric_2020}.
\medskip 

\emph{Gerbe and linking.} An essential observation of \cite{groechenig_geometric_2020} towards geometric stabilization is the identification of the inertia character with the Tate character. These live respectively on the special and the generic fibre, and are denoted $\gamma_s\circ e$ and $\chi_s$ in \emph{loc. cit}. Their argument is incomplete as it stands. We propose a correction that clarifies this identification. 

Let $\cT$ and $\cS$ be two torsors under the square Picard stacks of $G$ and $\hG$. They form a gerbe $\cG(\cT,\cS)$ from the biextension $\cW$ given by the extension of the Poincaré bundle. Now a gerbe on a Stein leaf pulled back to a twisted henselian neighbourhood admits two numerical evaluations: one at the generic point $\Spec F$ and the other at the special point $B_k\mu_n$. The constant relating them comes from a biadditive linking pairing
\[
\operatorname{Lk}_\cW:
H^1_\mathfrak{m}(U_a,\sfP_G^\square)
\times
H^1_\mathfrak{m}(U_a,\sfP_\hG^\square)
\longrightarrow \bQ/\bZ.
\]

The $p$-adic integrals of the associated inertia characters both vanish if one of the torsors is generically nontrivial. Otherwise, they are given, up to a factor, by the phases (Theorem \ref{thm_tate_phases})
\[
\exp(2\pi i\operatorname{Lk}(\cT,\cS))
\quad\text{and}\quad
\exp(-2\pi i\operatorname{Lk}(\cT,\cS)).
\]
This result corrects the relation between Tate duality and the inertia character in \cite{groechenig_geometric_2020}. In its application to Hitchin systems, the identification of the inertia characters rests on the compatibility of the Poincaré extension with the Abel–Jacobi modifications at the marked point (\S\ref{sssec_pont}).
\medskip

\emph{Twisted inertia.} Over the anisotropic locus, \cite{groechenig_twisted_2026} decomposes twisted inertia into Hitchin stacks attached to coendoscopic groups and twisted by central gerbes $\beta_\cE$. We extend this decomposition to the $M$-elliptic locus by comparing the $\xi$-stability conditions. The centralizer $C_\cE=\Cent_{D_\cE}(A_M)$ of the split centre of $M$ in the disconnected coendoscopic group $D_\cE$, which we call the disconnected Levi subgroup, yields a common reduction $F_{C,U}$ over the regular locus. This reduction gives rise to the global parabolic reductions and directly identifies their degrees in the space of the ambient Levi subgroup \eqref{eq_co_degres}. Thus each sector of the twisted inertia of $I_\hmu \sfM_G^{\xi}$ identifies with the $\xi_\cE$-stable locus $\sfM_{\cE}^{\xi_\cE}$ of the stack of Higgs $H_\cE$-bundles twisted by $\beta_\cE$. Moreover, the weight is constant on each sector (Proposition \ref{prop_co_poids_constant}).

We thus obtain, above an $M$-elliptic point, a decomposition
\[
I_\hmu\sfM^\xi_{G,a}
\simeq
\bigsqcup_{\cE}
\sfM^{\xi_\cE}_{\cE,a_H},
\]
equivariant for the action of the degree-zero Picard stack (Theorem \ref{thm_co_decomposition}).
\medskip 

\emph{Cohomological untwisting.} The point is to generalize the results of \cite{groechenig_twisted_2026} to the truncated case. We check that twisting preserves the truncation at a fixed parameter: a rational abelian neutralization allows one to correct a geometric neutralization at $\infty$, and the twisted counts of $\sfM^{\xi_\cE}_\cE$ and of $\sfM^{\xi_\cE}_H$ differ by translation by the class $\tau_a$ of its rationality defect (\S\ref{ssec_detorsion}). For central types, on the side of $G$, the gerbe is neutral over $k$, so that the isotypic parts can be compared. For $\lambda$-types, on the dual side, the abelian splitting shows that $\tau_a$ comes from the group of coarse twists, and it disappears in the stable count, which is an average over these twists. We thus obtain standard and non-standard stabilization identities between untwisted counts (Theorems \ref{thm_stab_lambda} and \ref{thm_stab_NS}).

\medskip 

\emph{Groupes appariés.} Finally, we treat the geometric comparison for reductive \emph{groupes appariés} with anisotropic centre (Appendix \ref{sec_annexe}). After separating the central tori, an \emph{appariement} decomposes, simple factor by simple factor, into central isogenies and Langlands dualities. Beyond the dual case, it therefore suffices to study the behaviour of stable counts under a central isogeny $G'\to G$. We establish a canonical equivalence between the quotients of the Hitchin fibres by their respective Picard stacks. In the anisotropic case, the equality of stable counts follows directly. In the weighted case, the failure of equality is controlled by the morphism
\[
f:\pi_0(\mathrm{Bun}_{M'^{\mathrm{ab}}})
\longrightarrow
\pi_0(\mathrm{Bun}_{M^{\mathrm{ab}}}).
\]

Comparing the constants in these counts completes the reduction from \emph{groupes appariés} to Langlands dual pairs.
\subsection{Contents}

In Section \ref{sec_integration_champetre}, we develop, independently of Hitchin systems, a formalism for comparing, by $p$-adic integration, families equipped with actions of Picard stacks. Stein factorization allows us to isolate the square Picard stacks introduced in \cite[\S 6.1]{groechenig_geometric_2020}. The extension of the Poincaré biextension and the construction of the gerbes associated with torsors lead to the definition of linking and to the phase formula.

In Section \ref{sec_application}, we apply this formalism to the truncated Hitchin fibrations of two Langlands dual groups. The compatibility of the Poincaré morphism with the Abel–Jacobi modifications allows us to identify the inertia character of the gerbe with the character given by the type at the marked point. We deduce a counting identity on the twisted inertia stacks.

Section \ref{sec_levis} is devoted to the geometry of coendoscopic data for quasi-split groups, in particular to their monodromy, their ellipticity and the non-connected Levi subgroups they define. In Section \ref{sec_hitchin_inertie}, the comparison of the degrees of parabolic reductions allows us to transfer the truncation to the coendoscopic Hitchin stacks and to obtain a decomposition of the twisted inertia of the truncated stack.

In Section \ref{sec_stabilisation} we extract the Fourier coefficients of the counting identity. We then study the effect of central gerbes on truncation and on isotypic counts. This leads to the standard and non-standard geometric stabilization identities for untwisted Hitchin fibres. In Section \ref{sec_stabilisation_orbitale} we use the point-counting results of \cite{halleck-dube_weighted_2026} to deduce the standard and non-standard global weighted fundamental lemmas.

Finally, in Appendix \ref{sec_annexe}, we compare stable counts under central isogenies and reduce the case of reductive \emph{groupes appariés} with anisotropic centre to that of dual pairs.
\medskip

\subsection{Setting and hypotheses}

\begin{convention}\label{conv_hyp}\label{conv_co_Gamma}
Throughout the paper, we make the following conventions:
\begin{enumerate}
\item $k=\bF_q$ is a finite field of characteristic $p$, and $X/k$ is a smooth, proper, geometrically connected curve, equipped with a point $\infty\in X(k)$.
\item $G/X$ is a quasi-split reductive group scheme with anisotropic centre, defined by an $\Out(\bG)$-torsor $\rho$ pointed at $\infty$ as in \cite{groechenig_twisted_2026}, with the induced maximal torus $T$, Borel subgroup $B$ and pinning. Evaluation at $\infty$ identifies $(G_\infty,T_\infty,B_\infty)$ with $(\bG,\bT,\bB)$, a split $k$-group. We write $\Gamma\subset\Out(\bG)$ for the image of $\pi_1(X,\infty)$ under the monodromy of $\rho$ and $(X',\infty')$ for the pointed component of $\rho$. This is a pointed Galois cover with group $\Gamma$ that splits $G$. We also write $\mathfrak g,\ft$ for the Lie algebras of $G$ and $T$, respectively, and $\bg,\bt$ for those of $\bG,\bT$. We write $\bW$ for the Weyl group of $\bG$.
\item We also denote by $(\widehat\bG,\widehat\bT,\widehat\bB)$ the split pinned $k$-group with root datum dual to that of $(\bG,\bT,\bB)$. Thanks to the identification $\Out(\bG)=\Out(\widehat\bG)$, we deduce a quasi-split group scheme over $X$, $\hG = \widehat\bG\times^{\Out(\widehat \bG)}\rho$, equipped with a maximal torus $\hT$ and a Borel subgroup $\hB$. We call $\hG$ the Langlands dual of $G$.
\item $p\nmid|\bW|$ and $p\nmid|\Gamma|$. We further assume that $p$ is strictly greater
than twice the Coxeter number of each simple factor of $\bG$.
\item $D$ is an effective divisor on $X$, of the form $D=2D'$, with $\deg D>2g(X)$.
\item $\xi\in\fa_T=X_*(\bT)^\Gamma\otimes\bR$ and $\hxi\in\fa_{\hT}$ are in general position \cite[Definition 5.11]{halleck-dube_weighted_2026}.
\item If $\cX/k$ is a stack, we denote by $I_\hmu\cX$ its twisted inertia \cite[Definition 2.9]{groechenig_geometric_2020}.
\item We denote by $\A$ the compatible locus of the marked Hitchin base for $G$ (or for $\hG$) \cite[Definition 3.9]{halleck-dube_weighted_2026}, and by $\cM^\xi_G\to\A$ the truncated Hitchin fibration for $G$ (\emph{loc. cit.}, Definition 5.10). Finally, we denote by $\sfM^\xi_G\to\A$ the rigidification of $\cM^\xi_G$ by the action of $Z(X,G)$, in the sense of \cite{abramovich_twisted_2003}, see also \cite[Definition 4.12]{groechenig_geometric_2020}.
\end{enumerate}
\end{convention}

\subsection*{Acknowledgements}
We thank our respective PhD advisors, Bao Châu Ngô for Léo Gratien and Arthur Forey and Raf Cluckers for Xavier Pigé, for their guidance and support throughout this project. We also thank Pierre-Henri Chaudouard, Cass Halleck-Dubé and Dimitri Wyss for helpful discussions. We are particularly grateful to Alexander Beilinson for suggesting the approach via the Poincaré biextension.

Xavier Pigé was partially supported by project R-CDP-24-004-C2EMPI, funded by the French government through the France 2030 programme, the University of Lille and its Initiative of Excellence, and the Métropole Européenne de Lille.

\subsection*{Use of artificial intelligence tools}
The authors used a language model (Claude Opus 5.5, Anthropic) to locate the reference \cite{waldspurger_endoscopie_2008} for \emph{groupes appariés}. This model and GPT-6.2 (OpenAI) identified several typos and errors during the final proofreading.

The original manuscript was written in French. GPT-6.2 was used to translate it into English.

\section{Stacky integration}\label{sec_integration_champetre}

This section isolates the geometric mechanism used in the sequel. It does not depend on the Hitchin fibration. We start from a proper family equipped with the action of a Picard stack. Its Stein factorization defines the leaves of the family; the action of the Picard stack on these leaves canonically singles out the sub-Picard stack which preserves them. Over a henselian neighbourhood, the leaves of the generic and special fibres are then the fibres of one and the same open and closed decomposition. 

We have in mind its application to the concrete situation of the truncated Hitchin fibration for a quasi-split group.

Throughout, $F=k(\!(\varpi)\!)$ and $\cO_F=k[\![\varpi]\!]$. An arc of a $k$-scheme $\A$ is a point $b\in\A(\cO_F)$; we denote by $b_F$ its generic fibre and by $\bar b\in\A(k)$ its reduction.

\subsection{\texorpdfstring{$p$}{p}-adic integration on a stack}
We recall the constructions of \cite[section 2]{groechenig_geometric_2020}, extended to tame orbifolds by Angelinos \cite{angelinos_padic_2023}.

\subsubsection{Canonical measure}\label{ssec_mes_can_champ}
Let $\sfM/\cO_F$ be a smooth, separated, tame Deligne--Mumford stack of finite type, of relative dimension $n$, with trivial generic stabilizers. Let $q:\sfM\to M$ be its coarse moduli space \cite{keel_quotients_1997}, and let $V\subset M$ be the maximal open subset over which $q$ is an isomorphism. Étale-locally on $M$, the stack $\sfM$ is a quotient $[U/\Gamma]$ with $U$ smooth and $\Gamma$ finite étale of order prime to $p$ (\cite[Theorem 3.2]{abramovich_olsson_vistoli_tame_2008}, \cite[Lemma 2.2.11]{angelinos_padic_2023}). We set
\[M(\cO_F)^\natural = M(\cO_F)\cap V(F)\,,\]
which is identified with a subset of $\sfM(F)$.

\begin{prop}[Canonical orbifold measure]\label{prop_mesure_champ}
There exists a unique Borel measure $\Vol_{\sfM}$ on $M(\cO_F)$ such that:
\begin{enumerate}
\item $\Vol_\sfM(M(\cO_F)\setminus M(\cO_F)^\natural)=0$ ;
\item for every elementary étale neighbourhood $(W,w)\to(M,m)$ of a point $m\in M(k)$ and every generating section $\omega$ of $(\Omega^n_{\sfM\times_M W/\cO_F})^{\otimes r}$, the induced measure on the reduction tube of $w$ is $|\omega|^{1/r}$.
\end{enumerate}
\end{prop}
\begin{proof}
For $r$ divisible by the orders of the stabilizers, $(\Omega^n_{\sfM/\cO_F})^{\otimes r}$ descends to $M$; see \cite[section 3.3]{angelinos_padic_2023} and \cite[section 2]{groechenig_geometric_2020}.
\end{proof}

\begin{rmk}
To do measure theory, it is preferable to work in $M(\cO_F)$, which is a set, and even an analytic space over $F$, rather than in $\sfM(\cO_F)$, which is a groupoid. Over $V$, $M$ and $\sfM$ are identified; since $V$ is a dense open subset, from the point of view of measure theory one hardly sees the difference between $V$ and $M$, at least over $F$.
\end{rmk}

\subsubsection{Twisted inertia and specialization}

We denote by $\bN'$ the set of natural numbers prime to $p$ and set $\hmu = \varprojlim_{n\in\bN'} \mu_n$. It is an affine group scheme over $\cO_F$, a projective limit of finite étale groups.

\begin{dfn}
Let $\cX/\Spec(k)$ be an algebraic stack over $k$. The associated twisted inertia stack is
\[I_{\hmu}\cX = \colim_{n\in\bN'}\Hom(B\mu_n,\cX)\,,\]
viewed as a stack over $\cX$.
\end{dfn}

We assume that the diagonal of $\cX$ is of finite presentation. If $x\in\cX(\bF_q)$ is a rational point, we denote by $\varphi:\Aut_{\cX(\overline{\bF}_q)}(x)\to \Aut_{\cX(\overline{\bF}_q)}(x)$ the map induced by Frobenius; on $\hmu(\overline\bF_q)$, it acts by $\zeta\mapsto\zeta^q$.
\begin{lem}[{\cite[Lemma 2.10]{groechenig_geometric_2020}}]
There is an equivalence of groupoids
\[I_{\hmu}\cX(\bF_q) \simeq \{(x,\alpha):x\in\cX(\bF_q), \alpha\in\Hom(\hmu(\overline{\bF}_q),\Aut_{\cX(\overline{\bF}_q)}(x)),\alpha\circ\varphi=\varphi\circ\alpha\}\,,\]
where the groupoid structure on the right-hand side is given by the action of $\Aut_{\cX(\bF_q)}(x) = \Aut_{\cX(\overline\bF_q)}(x)^\varphi$, namely $\beta\cdot (x,\alpha) = (y, \beta\cdot\alpha\cdot\beta^{-1})$ for $(x,\alpha)\in I_\hmu\cX(\bF_q), y\in\cX(\bF_q)$ and $\beta\in\Hom_{\cX(\bF_q)}(x,y)$.
If we fix a profinite generator $\zeta\in\hmu(\overline\bF_q)$, we can, via $(x,\alpha)\mapsto (x,\alpha(\zeta))$, rewrite the previous equivalence as:
\[I_{\hmu}\cX(\bF_q) \simeq \{(x,\beta)\in I\cX(\overline\bF_q):x\in\cX(\bF_q), \varphi(\beta) = \beta^q\}\,.\]
\end{lem}

The constructions of \cite{groechenig_geometric_2020} define the specialization map
\[e:M(\cO_F)^\natural\longrightarrow[I_{\hmu}\sfM(k)]\,.\]
In the case of a quotient $\sfM=[U/\Gamma]$ with $\Gamma$ finite étale, its fibres are described in terms of tamely ramified coverings and equivariant morphisms. 

\subsubsection{Weight \texorpdfstring{$w$}{w}}

Fix a profinite generator $(\zeta_d)_{d\in\bN'}$ of $\hmu(\bar k)$. A root of unity $u\in\bar k$ of order prime to $p$ can then be written $u=\zeta_d^{d'}$, and the class $d'/d\in\Z_{(p)}/\Z$ depends only on $u$; we denote by $w(u)\in\,]0,1]$ its representative. For a point $(x,\alpha)$ of the twisted inertia of a smooth tame Deligne--Mumford stack, with eigenvalues $u_1,\dots,u_n$ of $\alpha$ on the tangent space at $x$, we set $w(x,\alpha)=\sum_iw(u_i)$. The weight is intrinsic, locally constant on the twisted inertia, and does not depend on the chosen generator \cite[section 2]{groechenig_mirror_2020}, \cite[section 2.4]{groechenig_geometric_2020}.

\subsubsection{Stacky point count}
\begin{thm}[{\cite[Theorem 2.21]{groechenig_geometric_2020}, \cite[Proposition 3.3.1]{angelinos_padic_2023}}]\label{thm_weil_champ} For $(x,\alpha)\in [I_{\hmu}\sfM(k)]$, we have
\[\Vol_\sfM(e^{-1}(x,\alpha)) = \frac{q^{-w(x,\alpha)}}{|\Aut_{I_{\hmu}\sfM(k)}(x,\alpha)|}\,.\]
\end{thm}

    \begin{proof}
The formula is established in \cite[Theorem 2.21]{groechenig_geometric_2020} for a quotient $[U/\Gamma]$ of a smooth $U$ by a finite étale group of order prime to $p$. We reduce to this case locally, as in \cite[Lemma 2.2.11]{angelinos_padic_2023}. Let $m\in M(k)$ be the image of $x$. There exists an étale morphism $(N,n)\to(M,m)$, with $n\in N(k)$, such that $\sfM\times_M N\simeq[U/\Gamma]$.

Both sides of the formula are unchanged when $\sfM$ is replaced by $\sfM\times_M N$.
\begin{itemize}
\item since $\cO_F$ is henselian and $k(n)=k(m)$, the morphism $N\to M$ induces a bijection between the tubes of $n$ and of $m$. This bijection preserves the measure, by definition of $\Vol_\sfM$ (Proposition~\ref{prop_mesure_champ}~(2)), and it commutes with the specialization maps.
\item the fibre of $\sfM\times_M N$ above $n$ is identified with that of $\sfM$ above $m$, again because $k(n)=k(m)$. This identification preserves automorphism groups and tangent spaces. The points of the twisted inertia, their automorphisms and their weights therefore correspond.
\end{itemize}
\end{proof}

\subsubsection{Stacky Fubini}
Let $\A$ be a smooth $\cO_F$-scheme of dimension $d_\A$, with trivial canonical bundle, and let $\sfM$ be as in \S\ref{ssec_mes_can_champ}, of dimension $d_M$, equipped with a proper morphism $h:\sfM\to\A$. We assume given an open substack $\sfM^\reg$, dense fibrewise, whose complement has codimension at least two, over which $h$ is smooth and $\Omega^{d_M-d_\A}_{\sfM^\reg/\A}$ is trivial, and a dense open subset $\A^\lozenge\subset\A$ such that $\sfM\times_\A\A^\lozenge\subset\sfM^\reg$ and over which $q$ is an isomorphism. We set $\A(\cO_F)^\flat=\A(\cO_F)\cap\A^\lozenge(F)$.

\begin{lem}[{\cite[Lemma 6.13]{groechenig_geometric_2020}}]\label{lem_fubini}
Let $\eta_0,\eta_1$ be trivializations of $\Omega^{d_\A}_{\A/\cO_F}$ and of $\Omega^{d_M-d_\A}_{\sfM^\reg/\A}$. For every integrable function $g$ on $M(\cO_F)$,
\[\int_{M(\cO_F)}g\,d\Vol_\sfM = \int_{b\in\A(\cO_F)^\flat}\Bigl(\int_{M_b(F)}g\,|\eta_1|\Bigr)\,|\eta_0|\,.\]
\end{lem}
\begin{proof}

By Hartogs, $\eta_0\wedge\eta_1$ extends to a trivialization $\omega$ of $\Omega^{d_M}_{\sfM/\cO_F}$, which computes $\Vol_\sfM$. Now let $g:M(\cO_F)\to\bC$ be integrable. Set
\[
M(\cO_F)^\flat=\{x\in M(\cO_F)^\natural:h(x)\in\A(\cO_F)^\flat\}.
\]
The complement of $M(\cO_F)^\flat$ in $M(\cO_F)^\natural$ has measure zero: on the charts where the canonical measure is defined, it is supported on the integral points of a proper Zariski closed subset of the generic fibre. By Fubini's theorem for $p$-adic integration, we then have:
\[\begin{array}{rcl}
\int_{M(\cO_F)}g\,d\Vol_\sfM &=& \int_{M(\cO_F)^\flat}g\,d\Vol_\sfM \\
&=& \int_{M(\cO_F)^\flat}g|\omega| \\
&=& \int_{M(\cO_F)^\flat}g|\eta_0\wedge\eta_1| \\
&=& \int_{b\in\A(\cO_F)^\flat}(\int_{M_b(\cO_F)}g|\eta_1|)|\eta_0| \\
&=& \int_{b\in\A(\cO_F)^\flat}(\int_{M_b(F)}g|\eta_1|)|\eta_0|
\end{array}\]
where we used the properness of $\sfM\to\A$, hence of $M\to\A$, for the last equality.
\end{proof}

\subsection{Stein leaves and the square Picard stack}
\subsubsection{Setting and Stein factorization}\label{sssec_hypotheses}
Let $\A$ be a smooth $k$-scheme, and let $\A^\lozenge\subset\A$ be a dense open subset. We are given the following data.
\begin{enumerate}
\item A smooth, separated, tame Deligne--Mumford stack $\sfM$ over $k$. It is equipped with a proper morphism $h:\sfM\to\A$ and a coarse moduli space $q: \sfM\to M$;
\item a smooth commutative Picard stack $\sfP\to\A$, of constant relative dimension $d$, acting on $\sfM$;
\item a $\sfP$-invariant open substack $\sfM^\reg\subset\sfM$, dense fibrewise and whose complement has codimension at least two, which is an algebraic space smooth over $\A$ and on which the action of $\sfP$ is free;
\item over $\A^\lozenge$, we have $\sfM=\sfM^\reg$, together with a structure of $\sfP$-torsor;
\item a finite constant abelian group $Z$ and an identification 
\[\pi_0(\sfP|_{\A^\lozenge})\simeq Z_{\A^\lozenge}.\]
\item at every point $\eta\in\A$ of codimension at most one, the geometric fibre $\sfM^\reg_{\bar\eta}$ is a $\sfP_{\bar\eta}$-torsor.

\end{enumerate}
\begin{lem}\label{lem_fibres_stein}
Under hypotheses (1) to (4), the morphisms $\sfM\to\A$ and $M\to\A$ are proper, flat, of finite presentation and with geometrically reduced fibres. The fibres of $\sfM\to\A$ are purely of dimension $d$.
\end{lem}
\begin{proof}
The morphism $\sfM^\reg\to\A$ is smooth and its relative dimension, locally constant, equals $d$ over $\A^\lozenge$ by (4). Smoothness and the density of $\A^\lozenge$ ensure that this value holds everywhere. For every $\bar a$, each irreducible component of $\sfM_{\bar a}$ meets $\sfM^\reg_{\bar a}$ by (3), hence has dimension $d$. The miracle flatness criterion \cite[Tag 00R4]{authors_stacks_2024}, applied on étale charts of source and target, gives the flatness of $h$, since $\sfM$ is smooth over $k$ and $\A$ is regular. The geometric fibres are Cohen--Macaulay by \cite[Tag 045J]{authors_stacks_2024}, and generically smooth by (3). They are therefore reduced \cite[Tag 031R]{authors_stacks_2024}.

The morphism $M\to\A$ is proper and of finite presentation. Flatness descends to the tame coarse space by \cite[Corollary 3.3]{abramovich_olsson_vistoli_tame_2008}. The formation of the coarse space commutes with base change, and its local rings on the quotient charts of the geometric fibres are rings of invariants of reduced rings. Its geometric fibres are therefore reduced.
\end{proof}

Recall that Stein factorization also holds for algebraic spaces \cite[Tag 0A1C]{authors_stacks_2024}. We set
\[
E=\Spec_\A(h_*\mathcal O_M),
\]
where $h$ still denotes the morphism $M\to\A$.

\begin{prop}\label{prop_stein_etale}
The morphism $E\to\A$ is finite étale. For every geometric point $\bar a\to\A$, the fibre $E_{\bar a}$ is identified with the set of connected components of $M_{\bar a}$, hence with the set of connected components of $\sfM_{\bar a}$.
\end{prop}

\begin{proof}
Since $h$ is proper, flat, of finite presentation, with geometrically reduced fibres, its Stein factor is finite étale \cite[Tag 0E0D]{authors_stacks_2024}. The geometrically connected fibres of $M\to E$ give the second assertion.
\end{proof}

\begin{dfn}
For a section $j$ of $E$ over a scheme $S\to\A$, the fibre
\[
 \sfM^{(j)}=\sfM_S\times_{E_S,j}S
\]
is called the \emph{Stein leaf} of index $j$.
\end{dfn}

Note that a leaf is not an orbit under the action of $\sfP$. As we shall see, these leaves parametrize the geometrically connected fibres followed in families over $\A$.

\subsubsection{Actions of the Picard stack on the leaves}\label{sssec_feuilles}

Over $\A^\lozenge$, the family $\sfM$ is a $\sfP$-torsor. Its components are therefore permuted simply transitively by
$\pi_0(\sfP)=Z$; in other words,
\begin{equation}\label{eq_E_torseur_generique}
 E|_{\A^\lozenge}\longrightarrow\A^\lozenge
\end{equation}
is a $Z$-torsor.

Since $E\to\A$ is finite étale and $\A$ is normal, $E$ is, component by component over $\A$, the normalization of $\A$ in the covering \eqref{eq_E_torseur_generique}. The action of $Z$ therefore extends uniquely to $E$. The morphism $Z\times E\to E\times_\A E$, given by $(z,e)\mapsto(ze,e)$, is a morphism of finite étale coverings, an isomorphism over the dense open subset $\A^\lozenge$. It is therefore an isomorphism over $\A$.

The action of $\sfP$ on $\sfM$ induces an action on $E$. Indeed, after the flat base change $\sfP\to\A$, the Stein factorization of $\sfP\times_{\A}M\to\sfP$ is $\sfP\times_{\A}E$ by
\cite[Tag 0A19]{authors_stacks_2024}. The action morphism, composed with $M\to E$, therefore factors through a morphism
\[
 \sfP\times_{\A}E\longrightarrow E.
\]
Over $\A^\lozenge$, this action commutes with that of $Z$, since $\sfP$ is commutative. Finally, by density of the lozenge locus, this commutativity extends over $\A$.

For a $Z$-torsor, the sheaf of its $Z$-equivariant automorphisms is canonically $Z$ itself, acting by translations. We thus obtain a canonical morphism
\begin{equation}\label{eq_delta_general}
 \delta:\sfP\longrightarrow \underline{\Aut}_{Z}(E)\simeq Z_{\A}.
\end{equation}

We set $\sfP^\square=\ker(\delta)$. One can check that this definition agrees with the one given in \cite{groechenig_geometric_2020}; here are some of its properties.

\begin{prop}
\label{prop_carre}
The sub-Picard stack $\sfP^\square$ is open and closed in $\sfP$, hence smooth and flat over $\A$. For every $S\to\A$, its sections are exactly the
translations of $\sfM_S$ which preserve each Stein leaf.

Moreover, over the locus $\A^\lozenge$, $\sfP^\square$ is the neutral component of $\sfP$.
\end{prop}

\begin{proof}
The group $Z\to \A$ is finite étale. Its neutral section is therefore open and closed, and so is its preimage $\sfP^\square$. Since $\sfP$ is smooth over $\A$, so is $\sfP^\square$. By construction of $\delta$, a translation lies in its kernel if and only if it acts trivially on $E$, that is, if and only if it preserves each of the fibres of $\sfM\to E$.

Over $\A^\lozenge$, the morphism $\delta$ is the morphism to the group of components of $\sfP$. Its kernel there is therefore the neutral component:
\[
 \sfP^\square|_{\A^\lozenge}=\sfP^0|_{\A^\lozenge}.
\]
\end{proof}

\begin{rmk}\label{rmk_Qa}
The morphism $\delta_a:\sfP_a\to Z$ is not necessarily surjective. The group $Q_a=\mathrm{im}(\delta_a)=\sfP_a/\sfP_a^\square$ measures the permutations of leaves by translations in the special fibre. Over $\A^\lozenge$, on the other hand, we have $Q_b=Z$.
\end{rmk}

\subsubsection{Specialization of leaves and translations}\label{sssec_specialisation}

Fix $a\in\A(k)$ and set
\[
 U_a=\Spec\cO^h_{\A,a},
 \qquad U_a^\lozenge=U_a\times_{\A}\A^\lozenge.
\]
We assume that every geometric connected component of $\sfM_a$ has a rational point of $\sfM^\reg_a$.

\begin{prop}[Specialization of leaves]\label{prop_specialisation_feuilles_ref}
There is a splitting over $U_a$, of the form $E_{U_a}\simeq\coprod_{j\in E_a(k)}U_a$, which induces an open and closed decomposition
\begin{equation}\label{eq_decomposition_feuilles}
 \sfM_{U_a}=\coprod_{j\in E_a(k)}\sfM^{(j)}
\end{equation}
\end{prop}

\begin{proof}
For a henselian local ring, reduction modulo the maximal ideal induces an equivalence between finite étale algebras over the ring and over its residue field; see \cite[Tag 04GK]{authors_stacks_2024}. The finite étale covering $E_{U_a}$ is therefore entirely determined by its special fibre. The latter is the union of the rational points $j\in E_a(k)$, whence the first point. The decomposition \eqref{eq_decomposition_feuilles} is its preimage under $\sfM_{U_a}\to E_{U_a}$.
\end{proof}

\begin{lem}[Regular orbits]\label{lem_orbite_reguliere}
Each leaf $\sfM^{(j)}$ has a section $\sigma\in\sfM^{(j),\reg}(U_a)$. For every such section, the orbit $\sfP^\square\sigma\simeq\sfP^\square_{U_a}$ is an open subset of $\sfM^{(j)}$, which contains $\sfM^{(j)}|_{U_a^\lozenge}$ and whose complement has codimension at least two.
\end{lem}
\begin{proof}
Since $\sfM^\reg$ is smooth over $\A$, the rational regular point of $\sfM^{(j)}_a$ lifts to $\sigma$ by Hensel. The map $p\mapsto p\sigma$ is a monomorphism, the action being free. The spaces $\sfP^\square$ and $\sfM^\reg$ are smooth over $\A$ of the same relative dimension $d$, by Lemma~\ref{lem_fibres_stein}. This monomorphism is therefore étale, and it is an open immersion which contains $\sfM^{(j)}|_{U_a^\lozenge}$ by (4) and Proposition~\ref{prop_carre}.

Let $\eta$ be a point of $U_a$ of codimension at most one. By (6), the orbits of $\sfP^\square_{\bar\eta}$ in $\sfM^\reg_{\bar\eta}$ are indexed by $\delta(\sfP_{\bar\eta})\subset Z$; there are therefore at most $|Z|$ of them. Each of the $|Z|$ leaves meets $\sfM^\reg_{\bar\eta}$, which is dense, and is a union of such orbits (Proposition~\ref{prop_carre}). The regular part of $\sfM^{(j)}_{\bar\eta}$ is therefore the orbit of $\sigma(\bar\eta)$.

Let $C$ be the complement of $\sfP^\square\sigma$. The part $C\smallsetminus\sfM^\reg$ has codimension at least two by (3). By the above, the closure of the image in $U_a$ of each irreducible component of $C\cap\sfM^\reg$ has codimension at least two. Since the fibres of $h$ are purely of dimension $d$ by Lemma~\ref{lem_fibres_stein}, the dimension formula gives the same bound in the leaf.
\end{proof}

\subsubsection{Geometric twists}

The group of geometric twists over $U_a$ is $H^1(U_a,\sfP)$. The morphism $\delta : \sfP \to Z$ defines an obstruction
\begin{equation}\label{eq_obstruction_zeta}
 \zeta:H^1(U_a,\sfP)\longrightarrow H^1(U_a,Z),
 \qquad [\cT]\longmapsto\delta_*[\cT].
\end{equation}

The classes of twists which admit a reduction to $\sfP^\square$ form a group
\[\mathscr T_a^\square(\sfP)=
 \mathrm{im}\bigl(H^1(U_a,\sfP^\square)\longrightarrow H^1(U_a,\sfP)\bigr).\]
We always have $\mathscr T_a^\square(\sfP)\subset\ker(\zeta)$. Equality requires an additional check when $\delta_a$ is not surjective, that is, precisely when $Q_a\neq Z$. Let us look at the effect of a twist on the leaves. 

\begin{prop}\label{prop_twists_feuilles_ref}
Let $\cT$ be a $\sfP$-torsor over $U_a$, and let $\sfM^{\cT}=\cT\times^{\sfP}\sfM_{U_a}$.
\begin{enumerate}
\item The Stein factor of $\sfM^{\cT}$ is the twist of the $Z$-torsor $E_{U_a}$
by the class $\zeta(\cT)$.
\end{enumerate}
Assume that $E_{U_a}$ is the trivial $Z$-torsor over $U_a$.
\begin{enumerate}
\stepcounter{enumi}
\item If $\zeta(\cT)\neq0$, then $\sfM_a^{\cT}(k)=\varnothing$.
\item If $[\cT]\in\mathscr T_a^\square(\sfP)$, the choice of a reduction of
$\cT$ to $\sfP^\square$ gives a leafwise decomposition
\[
 \sfM^{\cT}=
 \coprod_{j\in E_a(k)}
 \cT\times^{\sfP^\square}\sfM^{(j)}.
\]
\end{enumerate}
\end{prop}

\begin{proof}
The morphism $\sfM\to E$ is equivariant for $\delta:\sfP\to Z$. The
formation of the Stein factor commutes with the étale trivialization of the torsor $\cT$, then with descent; it therefore gives the announced twist. If the special fibre of $\sfM^{\cT}$ had a rational point, its image would give a rational point of the twisted $Z$-torsor, which proves (2). Finally, a reduction to $\sfP^\square$ allows one to twist separately each open and closed subfamily $\sfM^{(j)}$; this is exactly the decomposition of (3).
\end{proof}

\subsubsection{Reduction of the count to arcs}
Near $a\in\A(k)$, let $d_\A$ be the dimension of $\A$ and $d_M=d_\A+d$ the dimension of $\sfM$. We set $B_a^\flat=\{b\in\A(\cO_F):\bar b=a,\ b_F\in\A^\lozenge(F)\}$. These arcs factor through $U_a=\Spec\cO^h_{\A,a}$.

\begin{prop}\label{prop_reduction_arcs}
There exists, near $a$, a $\sfP$-invariant trivialization $\eta$ of $\Omega^{d_M-d_\A}_{\sfM^\reg/\A}$ such that the following formula holds for every $\sfP$-torsor $\cT$ over $U_a$ and every function $\varphi$ on $[I_\hmu\sfM^{\cT}_a(k)]$.
The form $\eta$ descends to a trivialization $\eta^{\cT}$ of the relative canonical bundle on the regular locus of $\sfM^{\cT}$, and we have
\[
\sum_{y\in[I_\hmu\sfM^{\cT}_a(k)]}\frac{\varphi(y)\,q^{-w(y)}}{|\Aut(y)|}
=\int_{B_a^\flat}\Bigl(\int_{\sfM^{\cT}_b(F)}\varphi\circ e\,|\eta^{\cT}|\Bigr)\,d\Vol_\A(b).
\]
In particular:
\begin{enumerate}
    \item taking $\cT$ to be the trivial torsor, we obtain this formula for $\sfM$;
\item if $\cT^\square$ is a $\sfP^\square$-torsor, by extension of structure it induces a $\sfP$-torsor to which the formula applies.
\end{enumerate}
\end{prop}
\begin{proof}
On $\sfM^\reg$, the orbit maps are étale. The differential of the action therefore identifies $\Omega^{d_M-d_\A}_{\sfM^\reg/\A}$ with $h^*\det\operatorname{Lie}(\sfP/\A)^\vee$. A trivialization of this line on the base gives $\eta$, and invariance under $\sfP$ allows one to descend it to $\eta^{\cT}$. The torsor and the twist are defined over a pointed étale neighbourhood of $a$. Over this neighbourhood, the twist satisfies the hypotheses of Theorem~\ref{thm_weil_champ} and of Lemma~\ref{lem_fubini}, as one checks after étale trivialization of $\cT$. The pointed neighbourhood induces a bijection on arcs with reduction $a$ by henselianity. We obtain the formula by applying the counting theorem and then Fubini on this tube, analogously to the reductions following \cite[Theorem 6.11]{groechenig_geometric_2020}.
\end{proof}
\subsection{Duality, gerbes and linking}\label{ssec_dualite}

By Proposition~\ref{prop_reduction_arcs}, a weighted count above $a$ reduces to integrals over the generic fibres $M_b(F)$, $b\in B_a^\flat$. To compare two families, we equip their square Picard stacks with a duality over the henselian neighbourhood of $a$.

\subsubsection{The duality datum}

We consider two families $(\sfM_i,\sfP_i)$, $i=1,2$, over the same $\A$, each satisfying the hypotheses of \S\ref{sssec_hypotheses}, with the same $\A^\lozenge$. We denote by $Z_i$, $E_i$, $\sfP_i^\square$ and $\eta_i$ the corresponding objects, and set $m_i=|Z_i|$. We fix $a\in\A(k)$ satisfying, for each $i$, the rational point hypothesis of \S\ref{sssec_specialisation}; by Proposition~\ref{prop_specialisation_feuilles_ref}, the $Z_i$-torsor $E_i$ is then trivial over $U_a$. Over $U_a$, we denote by $\sfM_i^{(j)}$, $j\in E_{i,a}(k)$, the leaves of family $i$. We set
\[
 P=\sfP_1^\square|_{U_a},
 \qquad
 P'=\sfP_2^\square|_{U_a}.
\]
We then make the following hypotheses:
\begin{enumerate}
\item[(D1)] Over $U_a^\lozenge=U_a\times_\A \A^\lozenge$, the restrictions of $P$ and of $P'$ are dual abelian schemes. We denote by $\cW^\lozenge$ their Poincaré biextension, in the sense of Grothendieck \cite{SGA7-1}. It is a line bundle on $P\times_{U_a^\lozenge}P'$.
\item[(D2)] Above every codimension-one point of $U_a$, the geometric fibres of $P$ and of $P'$ are connected.
\end{enumerate}

\medskip\noindent\emph{Extension of the biextension.}\label{par_prolongement_W}
Under (D1) and (D2), the biextension $\cW^\lozenge$ extends, uniquely up to unique isomorphism, to
\[
 \cW\in\Biext^1_{U_a}(P,P';\bG_m).
\]
Indeed, let $\eta\in U_a\smallsetminus U_a^\lozenge$ be a codimension-one point, and $N$, $N'$ the Néron models of the generic fibres of $P$ and $P'$ over the discrete valuation ring $\cO_{U_a,\eta}$. By the Néron property, $P$ and $P'$, which are smooth, map to $N$ and $N'$. Their special fibres are geometrically connected by (D2), so that these morphisms factor through $N^0$ and $N'^0$. The biextension $\cW^\lozenge$ extends uniquely to $N^0\times N'^0$ \cite[Exposé VIII, Theorem 7.1]{SGA7-1}, and we pull this extension back to $P\times P'$. By uniqueness, these extensions glue over an open subset $V\subset U_a$ containing $U_a^\lozenge$ whose complement has codimension at least two. The spaces $P\times_{U_a}P'$, $P\times_{U_a}P\times_{U_a}P'$ and $P\times_{U_a}P'\times_{U_a}P'$ are smooth over $U_a$, hence regular, and the complement of their restriction to $V$ has codimension at least two in them. The Poincaré bundle therefore extends uniquely to $P\times_{U_a}P'$, and its biextension laws extend by Hartogs; their axioms hold by density \cite[Exposé VIII, Remark 7.2]{SGA7-1}. For the second family we take the transpose $\cW^{\mathrm T}$.

\subsubsection{Cohomological conventions}
The biextension $\cW$ corresponds to a pairing $P\otimes^{\mathbf L}P'\to\bG_m[1]$ \cite[Exposé VII, Corollary 3.6.5]{SGA7-1}, whence cup products $H^i(-,P)\times H^j(-,P')\to H^{i+j+1}(-,\bG_m)$.

For a morphism $f:V\to W$ and an abelian sheaf $A$ on $W$, we denote by $H^i(f;A)$ the relative cohomology, which fits into the long exact sequence
\[\cdots\to H^{i-1}(V,f^*A)\xrightarrow{\ \partial\ }H^i(f;A)\to H^i(W,A)\to H^i(V,f^*A)\to\cdots\]
A class in $H^1(f;P)$ is a $P$-torsor on $W$ equipped with a trivialization of its pullback to $V$. The cup products extend to $H^i(f;P)\times H^j(W,P')\to H^{i+j+1}(f;\bG_m)$ and to $H^i(f;P)\times H^j(f;P')\to H^{i+j+1}(f;\bG_m)$, compatibly with forgetting supports and with boundaries: $\partial p\cup v=\partial(p\cup f^*v)$. We denote by $\mathfrak m$ the closed point of $\Spec\cO_F$. For the inclusion $\Spec F\to\Spec\cO_F$, we recover the cohomology $H^i_{\mathfrak m}(\cO_F,-)$ with support in $\mathfrak m$, which is crucial for our definition of linking.

If $S$ is a henselian local scheme with residue field $k$, restriction to the closed point gives $H^n(S,\bG_m)\simeq H^n(k,\bG_m)$ for $n\geqslant1$ \cite[Theorems B.17--B.18]{cesnavicius_topology_2015}; this group vanishes for $n\geqslant 2$, since $k$ is finite. This applies to $U_a$ and to $\Spec\cO_F$.

\subsubsection{Poincaré morphism and gerbe}\label{sssec_gerbe}
Let $\cT$ be a $P$-torsor and $\cS$ a $P'$-torsor over $U_a$, and $\pi:\cT\to U_a$. We fix a twisted leaf $\cX=\sfM_1^{(j),\cT}$, with projection $h:\cX\to U_a$, and a regular section $\sigma_j$, which identifies $\cT$ with the open orbit $i:\cT\hookrightarrow\cX$, $z\mapsto z\sigma_j$, whose complement has codimension at least two (Lemma~\ref{lem_orbite_reguliere}). The leaf is regular, being open and closed in $\sfM_{1,U_a}$, and so are its twists. We write $\mathrm{Pic}_{\cX/U_a}=R^1h_*\bG_m$, a sheaf on the small étale site of $U_a$, and $V^\lozenge=V\times_{U_a}U_a^\lozenge$ for $V\to U_a$ étale.

\begin{lem}\label{lem_h_Gm}
\begin{enumerate}
\item We have $h_*\bG_m=\pi_*\bG_m=\bG_m$, and $i^*:\mathrm{Pic}_{\cX/U_a}\to\mathrm{Pic}_{\cT/U_a}$ is an isomorphism.
\item Under (D2), the restrictions $\mathrm{Pic}_{\cT/U_a}(V)\to\mathrm{Pic}_{\cT/U_a}(V^\lozenge)$ and $\mathrm{Pic}_{\cX/U_a}(V)\to\mathrm{Pic}_{\cX/U_a}(V^\lozenge)$ are injective for every étale $V\to U_a$.
\end{enumerate}
\end{lem}
\begin{proof}
(1) The untwisted leaf is the preimage of a component of $E_{U_a}\simeq\coprod_jU_a$, and $h_*\cO_{\sfM}=\cO_E$, since $q_*\cO_{\sfM}=\cO_M$ for the coarse moduli space \cite{keel_quotients_1997}; we trivialize $\cT$ étale-locally. The rest is Hartogs, regularity and codimension being preserved by étale base change.

(2) We want to show that the morphism of sheaves $\mathrm{Pic}_{\cT/U_a}\to\mathrm{Pic}_{\cT/U_a^\lozenge}$ is injective. This statement is local for the étale topology, so we may assume $\cT=P$. The Leray spectral sequence for $\pi:P\to U_a$ and the sheaf $\bG_m$, over the base $V$, has second page
\[H^p(V,R^q\pi_*\bG_m)\implies H^{p+q}(P_V,\bG_m)\,.\]
Let us look at the beginning of the associated five-term exact sequence, recalling that $\pi_*\bG_m=\bG_m$ by (1). We find:
\begin{equation}\label{eq_suite_exacte_cinq}
0\to H^1(V,\bG_m)\to H^1(P_V,\bG_m)\to \mathrm{Pic}_{P/U_a}(V)\to H^2(V,\bG_m).
\end{equation}
Let $L\in \mathrm{Pic}_{P/U_a}(V)$; after passing to an étale covering of $V$, we may assume that $L$ is trivial in $H^2(V,\bG_m)$, which implies that $L$ in fact comes from $H^1(P_V,\bG_m)$. Assume now that $L$ is trivial in $\mathrm{Pic}_{P/U_a}(V^\lozenge)$, which by the exact sequence \eqref{eq_suite_exacte_cinq} applied to $V^\lozenge$ means that $L_{|P_{V^\lozenge}}$ comes from $L'\in H^1(V^\lozenge,\bG_m)$. We now want to show that $L$ also comes from $H^1(V,\bG_m)$.

Fix a geometric point $x$ of $V$ and let $O$ be the strict henselization of $V$ at this point. Note that $O$ is factorial. To show that $L$ comes from $H^1(V,\bG_m)$, it suffices to check this for $L|_{P_O}$, so we work with this restriction. Now $H^1(O^\lozenge,\bG_m)=H^1(O,\bG_m)$. Indeed, taking closures extends any divisor on $O^\lozenge$ to a divisor on $O$, and since $O$ is factorial, Weil and Cartier divisors coincide. Moreover, $H^1(O,\bG_m)=0$ by strict henselianity, so $L'=0$ and $L_{|P_{O^\lozenge}}$ is trivial. Hence on $P_O$ we can write $L=\cO(\Delta)$ with $\Delta$ a divisor whose support is disjoint from $P_{O^\lozenge}$. Let $E\subset \Delta$ be a component, of codimension $1$ in $P_O$. Its image in $O$ misses $O^\lozenge$, so the generic point of this image has codimension at least $1$. Conversely, since $P\to U_a$ is smooth of constant relative dimension, $E$ lies over a point of codimension at most $1$ in $O$. Thus $\Delta=\pi^*\Delta'$ for some $\Delta'$ which is a $\bQ$-Weil divisor on $O$. By flatness of $O\to U_a$, the generic point of each component of $\Delta'$ maps to a codimension-one point of $U_a$. Over any such point, the fibre of $P$ is smooth and geometrically connected by (D2), hence integral. Thus $\Delta'$ is an integral Weil divisor. Finally, since $O$ is factorial, $\Delta'$ is Cartier and defines a line bundle $L''\in H^1(O,\bG_m)$ such that $L|_{P_O}=\pi^*L''$.
\end{proof}

\begin{lem}[Poincaré morphism]\label{lem_Lw}
There exists a unique morphism of sheaves of groups $\Phi_\cW:P'\to\mathrm{Pic}_{\cX/U_a}$ such that $i^*\Phi_\cW(w)=[\tau_t^*\cW(-,w)]$ for every local origin $t$ of $\cT$, where $\tau_t:z\mapsto z-t, \cT\to P$. Under (D2), it does not depend on $\sigma_j$.
\end{lem}
\begin{proof}
Replacing $t$ by $t+p$ twists $\tau_t^*\cW(-,w)$ by $\pi^*\cW(-p,w)$, which is zero in the relative Picard sheaf $\mathrm{Pic}_{P/U_a}$; the law of $\cW$ in the second variable gives additivity, and Lemma~\ref{lem_h_Gm} (1) provides $\Phi_\cW$. Above $U_a^\lozenge$, we have $\cX=\cT\sigma_j$, and $\Phi_\cW$ is there the Poincaré morphism of the $P$-torsor $\cX|_{U_a^\lozenge}$, which does not involve $\sigma_j$; we conclude by Lemma~\ref{lem_h_Gm} (2).
\end{proof}

The Leray spectral sequence for the morphism $h:\cX\to U_a$ and the sheaf $\bG_m$ gives a spectral sequence with second page
\[H^p(U_a,R^qh_*\bG_m)\implies H^{p+q}(\cX,\bG_m)\,.\]
For $q=0$, we have $h_*\bG_m=\bG_m$ by Lemma \ref{lem_h_Gm} (1), hence $H^p(U_a,R^qh_*\bG_m)=H^p(U_a,\bG_m)=0$ if $p\geqslant 2$. Consider degree $(1,1)$. The term of degree $(3,0)$ vanishes, which shows that $E_2^{1,1}=E_\infty^{1,1}$. On the other hand, since the term of degree $(2,0)$ vanishes, there is an exact sequence
\[0\to H^1(U_a,\mathrm{Pic}_{\cX/U_a}) \to H^2(\cX,\bG_m) \to H^0(U_a,R^2h_*\bG_m)\,.\]
We denote by $\ell_h$ the isomorphism from $H^1(U_a,\mathrm{Pic}_{\cX/U_a})$ onto the kernel of $H^2(\cX,\bG_m)\to H^0(U_a,R^2h_*\bG_m)$.

\begin{dfn}\label{cons_gerbe}\label{cons_gerbe_coh}
The \emph{Poincaré gerbe} is $\cG=\cG(\cT,\cS)=\ell_h(\Phi_{\cW*}[\cS])\in H^2(\cX,\bG_m)$.
\end{dfn}

Let us explain the role of this gerbe. Let $b\in B_a^\flat$ and $x\in \mathcal X_b(F)$. The point $x$ extends over a twisted disc $D_n$ (see \S\ref{sssec_disque}), and its restriction to the closed point is the specialization $e(x)$. We evaluate the gerbe along the two maps
\[
\begin{array}{ccccc}
B_k\mu_n &\lhook\joinrel\longrightarrow&
D_n&\longleftarrow\joinrel\rhook&\operatorname{Spec} F\\
\scriptstyle e(x)\downarrow&&
\downarrow\scriptstyle\widetilde x&&
\downarrow\scriptstyle x\\
\mathcal X_a&\longrightarrow&
\mathcal X&\longleftarrow&\mathcal X_{b_F}
\end{array}
\]

and show that the resulting invariants agree.

\subsubsection{The twisted disc}\label{sssec_disque}\label{sssec_compat}
Let $R=\cO_F$, with uniformizer $\varpi$, and $\iota$ the inclusion of the closed point. For $n\in\bN'$, let $D_n=[\Spec (R[t]/(t^n-\varpi))/\mu_n]$, where $\mu_n$ acts on $R[t]/(t^n-\varpi)$ by $\zeta^*t=\zeta t$, and $g:D_n\to\Spec R$ the coarse moduli space; its generic point is $\eta:\Spec F\to D_n$, which is an open immersion, and its reduced closed point is $B_k\mu_n$. The group $\mu_n^\vee=\Hom(\mu_n,\bG_m)$ is constant; we set $\langle\psi\rangle=m/n\in\Q/\Z$ if $\psi(\zeta)=\zeta^m$.

The twisted disc $D_n$ was introduced in \cite[Construction 2.17]{groechenig_geometric_2020}, where it is denoted $\cX_{\Gamma,Q}$; here, $\Gamma = \mu_n$ and $Q=\Spec(F[t]/(t^n-\varpi))$, which is a $\Gamma$-torsor over $F$ with normalization $Q_R=\Spec (R[t]/(t^n-\varpi))$ over $\Spec R$.

\begin{lem}\label{lem_disque}\label{prop_disque}
\begin{enumerate} The following diagram commutes.
\[
\begin{tikzcd}[column sep=large,row sep=large]
& H^1(k,\mu_n^\vee)
  \arrow[dl,"\ell_B"',"\sim"]
  \arrow[d,"\ell_{D_n}"]
  \arrow[r,"{\psi\mapsto\langle\psi(\Frob)\rangle}"]
& \bQ/\Z \\
H^2(B_k\mu_n,\bG_m)
& H^2(D_n,\bG_m)
  \arrow[l,"j^*"']
  \arrow[r,"\eta^*"]
& \Br(F)
  \arrow[u,"\inv_F"',"\sim"]
\end{tikzcd}
\]
In other words,
\item There are maps $\ell_{D_n}:H^1(k,\mu_n^\vee)\to H^2(D_n,\bG_m)$ and $\ell_B:H^1(k,\mu_n^\vee)\xrightarrow{\sim} H^2(B_k\mu_n,\bG_m)$. Restriction to the closed point carries $\ell_{D_n}$ to $\ell_B$.
\item For every $\psi\in H^1(k,\mu_n^\vee)$, we have $\inv_F\bigl(\eta^*\ell_{D_n}(\psi)\bigr)=\langle\psi(\Frob)\rangle$, with $\inv_F$ the Hasse invariant.
\end{enumerate}
\end{lem}
\begin{proof} (1) We apply the Leray spectral sequence to $g : D_n \to \Spec \, R$ and $B_k\mu_n\to\Spec k$. We first show that $g_*\bG_m=\bG_m$ and $R^1g_*\bG_m=\iota_*\mu_n^\vee$.
\medskip

The assertion for $g_*\bG_m$ follows immediately from \cite{keel_quotients_1997} since $g:D_n\to\Spec R$ is the coarse moduli map. For $R^1g_*\bG_m$, it suffices to check that the map induces an isomorphism on stalks at every geometric point of $\Spec R$.
\medskip

\emph{At the geometric generic point}, the stalk of $R^1g_*\bG_m$ is $H^1(\bar F,\bG_m)=0$, as required.

\emph{At the geometric closed point $\bar s$}, we claim that
\[(R^1g_*\bG_m)_{\bar s}
\simeq \mathrm{Pic}(D_n^{\mathrm{nr}})
\simeq H^1(\mu_n,A^\times)
\simeq H^1(\mu_n,\bar k^\times)
\simeq \mu_n^\vee.
\]

To see this, work over $D_n^{\mathrm{nr}}=D_n\times_R\Spec R^{\mathrm{nr}}$. Set $A=R^{\mathrm{nr}}[t]/(t^n-\varpi)$, so that $\Spec A\to D_n^{\mathrm{nr}}$ is a finite étale Galois cover with group $\mu_n$. The Hochschild--Serre spectral sequence for this cover reads $H^p(\mu_n,H^q(A,\bG_m))\implies H^{p+q}(D_n^{\mathrm{nr}},\bG_m)$. The term in bidegree $(p,q)=(0,1)$ is $H^0(\mu_n,H^1(A,\bG_m))$, which vanishes since $H^1(A,\bG_m) = H^1(\bar k,\bG_m)=0$ by henselianity. Thus $\mathrm{Pic}(D_n^{\mathrm{nr}})=H^1(D_n^{\mathrm{nr}},\bG_m)$ is isomorphic to $H^1(\mu_n,A^\times)$. This group is in turn isomorphic to $H^1(\mu_n,\bar k^\times)$ by henselianity. The action of $\mu_n$ on $\bar k^\times$ is trivial, so $H^1(\mu_n,\bar k^\times)=\Hom(\mu_n,\bar k^\times)=\mu_n^\vee$. Finally, $H^0(R^{\mathrm{nr}},R^1g_*\bG_m) = H^1(D_n^{\mathrm{nr}},\bG_m) = \mu_n^\vee$ by Leray and the strict henselianity of $R^{\mathrm{nr}}$, proving the claim.

Consider now the Leray spectral sequence for $g$. Note that $H^2(R,\bG_m)=H^3(R,\bG_m)=0$ and $H^1(R,\iota_*\mu_n^\vee)=H^1(k,\mu_n^\vee)$. The vanishing of the term in bidegree $(3,0)$ implies that the term in bidegree $(1,1)$ stabilizes on page $2$. The vanishing of the term in bidegree $(2,0)$ then yields a map $H^1(R,R^1g_*\bG_m)\to H^2(D_n,\bG_m)$, giving $\ell_{D_n}$.
\medskip

Similarly, for $g_k:B_k\mu_n\to\Spec k$ we have $H^3(k,\bG_m)=0$, so the term in bidegree $(1,1)$ of the Leray spectral sequence stabilizes on page $2$ and equals $H^1(k, R^1g_{k*}\bG_m) = H^1(k,\mu_n^\vee)$. To obtain the desired isomorphism, it suffices to check that the other terms of total degree $2$ vanish. This is clear for $H^2(k,\bG_m)$. To prove the vanishing of $H^0(k,R^2g_{k*}\bG_m)$, we show that $R^2g_{k*}\bG_m$ vanishes over $\bar k$. Equivalently, we must show that $H^2(B_{\bar k}\mu_n,\bG_m)$ vanishes. But $H^2(B_{\bar k}\mu_n,\bG_m)=\bar k^\times/(\bar k^\times)^n=0$.
\medskip 

Finally, the compatibility between $\ell_{D_n}$ and $\ell_B$ is given by the naturality of the Leray sequence for the closed immersion $B_k\mu_n\to D_n$ over $\Spec k\to\Spec R$.
\medskip 

(2)  This is \cite[Lemma 3.10]{groechenig_geometric_2020}. Note that, in the statement, we have identified $\psi$ with a morphism $\mathrm{Gal}(k)\to\mu_n^\vee$.
\end{proof}

\subsubsection{Evaluation on the special fibre}\label{sssec_lectures_gerbe}
Let $y=(x_0,\alpha):B_k\mu_n\to\cX_a$ be a point of the cyclotomic inertia. By Lemma~\ref{lem_disque} (1), we can write uniquely $y^*\cG=\ell_B(\psi_y)$ with $\psi_y\in H^1(k,\mu_n^\vee)$, and we set
\[f_\cG(y)=\langle\psi_y(\Frob)\rangle\in\tfrac1n\Z/\Z\subset\Q/\Z\,.\]
Let $\Phi_{\cW,a}:P'_a\to\mathrm{Pic}_{\cX_a/k}$ be the special fibre of $\Phi_\cW$. The morphism
\[c_y=y^*\circ\Phi_{\cW,a}:P'_a\longrightarrow\mathrm{Pic}_{B_k\mu_n/k}=\mu_n^\vee\]
takes values in an étale group; it therefore kills $P'^0_a$ and factors through $\pi_0(P'_a)$.

\begin{thm}
\label{thm_gerbe}\label{lem_cy}\label{lem_gerbe_speciale}
\begin{enumerate}
\item For every point $y$ of the cyclotomic inertia of $\cX_a$, we have
\[
 f_\cG(y)=\bigl\langle c_{y*}[\cS_a](\Frob)\bigr\rangle,
 \qquad [\cS_a]\in H^1(k,P'_a).
\]
\item Evaluation of the Poincaré gerbe factors through specialization, i.e. $\inv_F(x^*\cG)=f_\cG(e(x))$.
\end{enumerate}
\end{thm}

\begin{proof}
Let $y:B_k\mu_n\to\cX_a$ be a point of the cyclotomic inertia. Consider the diagram
\[
\begin{tikzcd}[column sep=large,row sep=large]
H^1(U_a,P')
  \arrow[r,"\Phi_{\cW*}"]
  \arrow[d,"\mathrm{res}"']
& H^1(U_a,\mathrm{Pic}_{\cX/U_a})
  \arrow[r,"\ell_h"]
  \arrow[d,"y^*"]
& H^2(\cX,\bG_m)
  \arrow[d,"y^*"] \\
H^1(k,P'_a)
  \arrow[r,"c_{y*}"']
& H^1(k,\mu_n^\vee)
  \arrow[r,"\ell_B"']
& H^2(B_k\mu_n,\bG_m).
\end{tikzcd}
\]
The left square commutes by the definition of $c_y$, and the right square by naturality of the Leray spectral sequence. Applying this diagram to the class $[\cS]$ and using the definition of the Poincaré gerbe, we obtain
\[
 y^*\cG=\ell_B\bigl(c_{y*}[\cS_a]\bigr),
\]
which gives (1) by the definition of $f_\cG$.

Now let $x\in\cX_b(F)$. Since the twisted leaf $\cX$ is proper and tame, $x$ extends to a map $\bar x:D_n\to\cX$ with closed point $y=e(x)$. Applying Lemma~\ref{lem_disque} to the class $\bar x^*\cG$ gives
\[
 \inv_F(x^*\cG)
 =\bigl\langle(\ell_B^{-1}(y^*\cG))(\Frob)\bigr\rangle
 =f_\cG(e(x)),
\]
proving (2).
\end{proof}

\subsubsection{Evaluation on the generic fibre}
Let $b\in B_a^\flat$. The biextension describes how the value of the gerbe changes under the action of $P_b(F)$. This leaves an undetermined constant term, which need not vanish \emph{a priori}. We compute it using cohomology with supports.

Write $u=[b^*\cT]$ and $v=[b^*\cS]$, and set $P_b=b^*P$ and $P'_b=b^*P'$. For $x\in\cT_b(F)$, the pair $(b^*\cT,x)$ defines a lift $\tilde u_x\in H^1_{\mathfrak m}(R,P_b)$ of $u$, namely the torsor $\cT_b$ with a trivialization over the generic fibre. Set $\inv_{\mathfrak m}=\inv_F\circ\partial^{-1}$, where $\partial:\Br(F)\xrightarrow{\simeq} H^3_{\mathfrak m}(R,\bG_m)$. This is an isomorphism by the long exact sequence in relative cohomology for the inclusion of the generic point into $\Spec R$, since $H^2(R,\bG_m)=H^3(R,\bG_m)=0$ by henselianity. For $p\in P_b(F)$, the invariant $\inv_F(p\cup v_F)$ is the Tate pairing \cite[Theorem I.3.4]{milne_arithmetic_2006}.

\begin{prop}\label{prop_gerbe_generique}\label{prop_gerbe_feuille}
The generic fibre of $\cX$ above $b$ is the orbit $\cT_{b_F}$. For $x\in\cX_b(F)$ and $p\in P_b(F)$, we have
\[\inv_F(x^*\cG)=\inv_{\mathfrak m}(\tilde u_x\cup v)\,,\qquad\inv_F((px)^*\cG)-\inv_F(x^*\cG)=\inv_F(p\cup v_F)\,.\]
\end{prop}
\begin{proof}
Since $b_F\in\A^\lozenge(F)$, the generic fibre of $\cX_b$ is the orbit $\cT_{b_F}$, and $x$ factors through $i:\cT\hookrightarrow\cX$. Let $\tilde u_\pi\in H^1(\pi;P)$ denote the class of the torsor $\cT$ with its tautological trivialization over $\cT$. We claim that
\[\tilde u_\pi\cup[\cS]=\partial(i^*\cG).\]

Since $\pi_*\bG_m=\bG_m$, the relative cohomology sheaves of $\pi$ with coefficients in $\bG_m$ vanish in degrees below two, and the boundary map identifies the sheaf in degree two with $R^1\pi_*\bG_m$. Cup product with $\tilde u_\pi$ therefore induces a morphism
\[P'\longrightarrow\mathrm{Pic}_{\cT/U_a}.\]
To identify it, choose a local origin $t$ of $\cT$. Then $\tilde u_\pi=\partial\tau_t$, and compatibility of the cup product with boundary maps shows that this morphism sends $w$ to $[\tau_t^*\cW(-,w)]$. Thus it is precisely $i^*\Phi_\cW$.

Let $\ell_\pi$ denote the Leray map defined in the same way as $\ell_h$. The square in the following diagram commutes by naturality of the Leray spectral sequence.
\[
\begin{tikzcd}[column sep=large,row sep=large]
H^1(U_a,\mathrm{Pic}_{\cX/U_a})\arrow[r,"\ell_h"]\arrow[d,"i^*"'] & H^2(\cX,\bG_m)\arrow[d,"i^*"]\\
H^1(U_a,\mathrm{Pic}_{\cT/U_a})\arrow[r,"\ell_\pi"] & H^2(\cT,\bG_m)\arrow[d,"\partial","\wr"']\\
& H^3(\pi;\bG_m)
\end{tikzcd}
\]
Taking the image of $\Phi_{\cW*}[\cS]$ therefore gives
\[\tilde u_\pi\cup[\cS]=\partial(i^*\cG).\]

Pulling this equality back along $(b,x)$ gives
\[\tilde u_x\cup v=\partial(x^*\cG),\]
proving the first equality. Finally, translating $x$ by $p$ replaces $\tilde u_x$ by $\tilde u_x+\partial p$, and $\partial p\cup v=\partial(p\cup v_F)$, which proves the second equality.
\end{proof}

\subsubsection{Linking and the phase formula}
Assume $u_F=v_F=0$, and let $\tilde u\in H^1_{\mathfrak m}(R,P_b)$ and $\tilde v\in H^1_{\mathfrak m}(R,P'_b)$ be lifts of $u$ and of $v$. Two lifts of $u$ differ by some $\partial p$, and $\partial p\cup\tilde v=\partial(p\cup\tilde v_F)=0$, since the restriction of $\tilde v$ to $F$ vanishes; likewise for $\tilde v$.

\begin{dfn}[Linking]\label{dfn_Lk}
We set $\Lk_b(\cT,\cS)=\inv_{\mathfrak m}(\tilde u\cup\tilde v)$ for any lifts $\tilde u$, $\tilde v$ of $u$, $v$ in $H^1_{\mathfrak m}$, and we denote by $\Lk_b^{\mathrm T}(\cS,\cT)$ the analogous quantity for the transposed biextension $\cW^{\mathrm T}$. By compatibility with forgetting supports, we also have $\Lk_b(\cT,\cS)=\inv_{\mathfrak m}(\tilde u\cup v)$.
\end{dfn}

\begin{lem}\label{lem_Lk}
Linking is biadditive, vanishes if $u=0$ or $v=0$, and we have $\Lk_b^{\mathrm T}(\cS,\cT)=-\Lk_b(\cT,\cS)$.
\end{lem}
\begin{proof}
The linking of a sum is computed with the sum of the lifts, and one takes the zero lift if $u=0$ or $v=0$. Transposition is the graded commutativity of the cup product: in $H^3_{\mathfrak m}(R,\bG_m)$, we have $\tilde u\cup_\cW\tilde v=-\tilde v\cup_{\cW^{\mathrm T}}\tilde u$, the sign being that of the permutation of two classes of degree $1$.
\end{proof}

For the dual leaf, we construct likewise the gerbe $\cG^{\mathrm T}=\cG^{\mathrm T}(\cS,\cT)$ using $\cW^{\mathrm T}$. The functions $f_\cG$ and $f_{\cG^{\mathrm T}}$ are defined leaf by leaf, and we set
\[I_1(b;\cS,\cT)=\int_{\sfM^\cT_{1,b}(F)}e^{2\pi i f_\cG\circ e}\,|\eta_1|\,,\qquad I_2(b;\cT,\cS)=\int_{\sfM^\cS_{2,b}(F)}e^{2\pi i f_{\cG^{\mathrm T}}\circ e}\,|\eta_2|\,,\]
and we denote by $V_{i,b}$ the volume of $\sfP^\square_{i,b_F}(F)$ for $|\eta_i|$.

\begin{thm}[Phase formula]\label{thm_tate_phases}
Both integrals vanish if $u_F\neq0$ or $v_F\neq0$. If $u_F=v_F=0$, we have
\begin{align*}
 I_1(b;\cS,\cT)&=m_1V_{1,b}\exp\bigl(2\pi i\Lk_b(\cT,\cS)\bigr)\,,\\
 I_2(b;\cT,\cS)&=m_2V_{2,b}\exp\bigl(-2\pi i\Lk_b(\cT,\cS)\bigr)\,.
\end{align*}
\end{thm}
\begin{proof}
For $I_1(b;\cS,\cT)$, each of the $m_1$ leaves is empty if $u_F\neq0$; otherwise, it is a torsor under $P_b(F)$, of volume $V_{1,b}$. By Theorem~\ref{thm_gerbe} (2) and Proposition~\ref{prop_gerbe_generique}, the integrand transforms under translation by $p$ according to the character $p\mapsto\exp(2\pi i\inv_F(p\cup v_F))$. This character is nontrivial if $v_F\neq0$, by non-degeneracy of the Tate pairing, and the integral then vanishes by invariance of the Haar measure. If $v_F=0$, the phase is constant, equal to the exponential of the linking. The transposed computation gives $I_2$, with the sign of Lemma~\ref{lem_Lk}.
\end{proof}

\section{Truncated Hitchin fibration}\label{sec_application}

We apply the formalism of Section~\ref{sec_integration_champetre} to the Hitchin fibrations of $G$ and of $\hG$, truncated by parameters $\xi$ and $\hxi$ in general position. We first recall their construction, following \cite{halleck-dube_weighted_2026}.

\subsection{Construction of the truncated family}

\subsubsection{Hitchin base}\label{sssec_co_compatible}

Fix a trivialization of $\mathcal O_X(D)_\infty$, which identifies $T_\infty$ with $\bT_\infty$. Write $\fc_G=(\bt/\bW)\times^{\Out(\bG)}\rho$ for the Chevalley base of $G$ and $\fc_{G,D}$ for its twist by $D$. The Hitchin base and the marked Hitchin base are respectively
\[
    \cA_G=H^0(X,\fc_{G,D}),\qquad \widetilde\cA_G=\cA_G\times_{\bt/\bW}\bt^{\rs},
\]
where the fibre product is taken with respect to evaluation at $\infty$.

A semi-standard parabolic subgroup of $G$ is a parabolic subgroup defined over $X$ and containing $T$; its unique Levi factor containing $T$ is called semi-standard. For every semi-standard Levi subgroup $M$ of $G$, we define $\widetilde\cA_M$ in the same way and, for $w\in\bW$, we denote by $\iota_w:\widetilde\cA_M\to\widetilde\cA_G$ the morphism $(a_M,t_\infty)\mapsto(\chi(a_M),w^{-1}t_\infty)$. The elliptic locus $\widetilde\cA_{M,\elliptique}$ is the complement of the images of the marked bases of the proper Levi subgroups of $M$, for all markings. We set $\A_{M-\elliptique}=\iota_e(\widetilde\cA_{M,\elliptique})$. The compatible locus is the open subset
\[
    \A=\bigsqcup_M\A_{M-\elliptique}\subset\widetilde\cA_G
\]
of \cite[Definitions 3.7 and 3.9, Proposition 3.8]{halleck-dube_weighted_2026}.

We identify the compatible bases of $G$ and of $\hG$ as in Convention~\ref{conv_hyp}. From now on, we work over $\A$.

\subsubsection{Truncation}\label{ssec_co_convexes}

Let $\cM_G\to\A$ be the marked Hitchin stack, restricted to the compatible locus. We denote by $\cP_G(M)$ the set of semi-standard parabolic subgroups with Levi factor $M$, and set $\fa_M=\Hom(X^*(M)_X,\bR)$, where $X^*(M)_X$ denotes the group of global characters of $M$. We fix a positive definite form $b$ on $X_*(\bT)_\bR$, invariant under $\bW\rtimes\Gamma$, with respect to which Arthur's projections are orthogonal. We set
\[
    \fa_T^M=\ker(\fa_T\longrightarrow\fa_M),\qquad \fa_M^G=\fa_M/\fa_G=\fa_M.
\]

Every parabolic reduction has a relative position with respect to the marking at $\infty$ \cite[Definition 4.7]{halleck-dube_weighted_2026}. Unless otherwise stated, we consider reductions in position $e$. If $m$ lies above an $M$-elliptic point, then for every $P\in\cP_G(M)$ it admits a unique reduction $m_P$ compatible with the marking, called the $(e,P)$-reduction \cite[Proposition 4.10]{halleck-dube_weighted_2026}.

The degree of this reduction, with underlying $P$-torsor $E_P$, is the element of $\fa_M$ defined by
\[
    \deg_X(m_P)(\chi)=\deg_X(E_P\times^{P,\chi}\bG_m),\qquad \chi\in X^*(M)_X,
\]
where $\chi$ is viewed as a character of $P$ via $P\to M$. The family $(\deg_X(m_P))_P$ is $(G,M)$-positive. The closed convex set associated with $m$ is
\[
    \overline{\mathscr C}_m=K_m+\fa_T^M,\qquad K_m=\mathrm{conv}\{-\deg_X(m_P):P\in\cP_G(M)\}
\]
\cite[Propositions 5.13 and 5.14]{halleck-dube_weighted_2026}.

We say that $m$ is $\xi$-stable (resp. $\xi$-semistable) if $\xi$ belongs to the strict convex set $\mathscr C_m$ (resp. to the closed convex set $\overline{\mathscr C}_m$) of \cite[Definition 5.8]{halleck-dube_weighted_2026}. These two notions coincide when $\xi$ is in general position. We denote by
\[
    h_G^\xi:\cM_G^\xi\longrightarrow\A
\]
the restriction of the Hitchin morphism to the open substack of $\xi$-stable points \cite[Definition 5.10]{halleck-dube_weighted_2026}.

\subsubsection{Action of the Picard stack}

Let $\cP_G\to\A$ be the Picard stack associated with the universal regular centralizer. Its fibre at $a\in\A$ is the stack of $J_a$-torsors on $X$. It acts naturally on $\cM_G$.

Over the $M$-elliptic locus, we have a degree morphism
\[
    \deg_M:\cP_{G,a}\longrightarrow\Hom(X^*(M)_X,\Z).
\]
We denote by $\cP_G^1$ the kernel of the relative degree morphism of \cite[Definition 12.13]{halleck-dube_weighted_2026}.

For $p\in\cP_{G,a}$ and $m\in\cM_{G,a}$, we have
\[
    \mathscr C_{p\cdot m}=\mathscr C_m-\deg_M(p)
\]
\cite[Proposition 12.15]{halleck-dube_weighted_2026}. In particular, the action of $\cP_G^1$ preserves $\cM_G^\xi$.

\begin{rmk}\label{rmk_G_elliptique}
On the $G$-elliptic locus, no reduction to a proper parabolic subgroup is compatible with the marking: the truncation is trivial and, since the centre of $G$ is anisotropic, we have
\[
    \cM_G^\xi=\cM_G,\qquad \cP_G^1=\cP_G.
\]
\end{rmk}

\subsubsection{Rigidification}\label{sssec_rigidification}

We denote by $Z(X,G)=H^0(X,Z(G))$ the group of global sections of the centre of $G$. Evaluation at $\infty$ identifies this group with $Z_\bG^\Gamma$, which is finite étale of order prime to $p$ under our hypotheses (see \S\ref{sssec_co_centres} and Lemma~\ref{lem_racines} (3)). The same holds for $\hG$.

The group $Z(X,G)$ embeds centrally into the automorphism groups of the objects of $\cM_G$ and of $\cP_G^1$. We denote by $\sfM_G$ the rigidification of $\cM_G$, and by
\[
    \sfM_G^\xi=\cM_G^\xi\mathbin{/\mkern-6mu/} Z(X,G),\qquad \sfP_G^1=\cP_G^1\mathbin{/\mkern-6mu/} Z(X,G)
\]
the corresponding rigidifications \cite{abramovich_twisted_2003}.

The action of the Picard stack descends to the rigidification. We thus obtain a family $\sfM_G^\xi\to\A$ equipped with an action of the Picard stack $\sfP_G^1$. Likewise, we construct over $\A$ the family $\sfM_\hG^{\hxi}$ equipped with the action of $\sfP_\hG^1$.

\subsection{Application of the formalism of Section~\texorpdfstring{\ref{sec_integration_champetre}}{2}}\label{ssec_hitchin}
We work on the compatible locus $\A$ of the marked base, a smooth open subset stratified by the $M$-elliptic loci. The statements are formulated for $G$ and also hold for $\hG$.

\subsubsection{Truncated stacks}
The stack $\cM_G^\xi$ is Deligne--Mumford, of finite type and proper over $\A$ \cite[Theorem 1.2]{halleck-dube_weighted_2026}. It is an open substack of $\cM_G\times_{\cA_G}\A$, which is étale over the Hitchin stack $\cM_G$ since $\A\to\cA_G$ is; it is therefore smooth over $k$ \cite[Theorem 4.14.1]{ngo_lemme_2010}.

The degree-zero Picard stack $\cP^1_G$ is an open substack of $\cP_G$, since the sheaf of degrees is étale over $\A$; it is therefore smooth, of constant relative dimension \cite[Proposition 4.3.5 and Corollary 4.13.3]{ngo_lemme_2010}.

\subsubsection{Regular locus}
Let $\A^\lozenge$ be the preimage in $\A$ of the open subset $\cA^\lozenge$ of \cite[\S 4.7]{ngo_lemme_2010}. It is contained in the $G$-elliptic locus \cite[Remark 14.12]{halleck-dube_weighted_2026}.

We set $\cM^{\xi,\reg}_G=\cM^\xi_G\cap\cM_G^\reg$. For $a\in\A(\bar k)$, the Kostant section makes $\cM^\reg_{G,a}$ a trivial $\cP_{G,a}$-torsor. Stability being constant on the $\cP^1_{G,a}$-orbits, $\cM^{\xi,\reg}_{G,a}$ is the union of the $\cP^1_{G,a}$-orbits of $\cM^\reg_{G,a}$ with $\xi$-admissible degree. It is dense in $\cM^\xi_{G,a}$ \cite[Proposition 4.16.1]{ngo_lemme_2010}.

Above $\A^\lozenge$, the whole fibre is regular and $\pi_0(\cP_G)$ is constant, with value $(Z_\hG^\Gamma)^\vee$ \cite[Proposition 4.7.7 and Corollary 4.10.4]{ngo_lemme_2010}; by Remark \ref{rmk_G_elliptique}, $\cM^\xi_G$ is therefore a $\cP^1_G$-torsor there. The complement of $\cM^{\xi,\reg}_G$ lies above $\A\smallsetminus\A^\lozenge$, which has codimension at least one, and it has codimension at least one in each fibre. The fibres being equidimensional of the same dimension \cite[Corollary 4.16.3]{ngo_lemme_2010}, it has codimension at least two in $\cM^\xi_G$.

\subsubsection{Rigidification}
Rigidification preserves smoothness, properness, dimensions and geometric connected components.

Evaluation at the marked point embeds the stabilizers of $\cM_G^\xi$ into $\bT$ \cite[Corollary 4.11.3]{ngo_lemme_2010}. They are finite étale subgroups of $\bT(\bar k)$, hence of order prime to $p$: $\sfM^\xi_G$ is tame. The objects of $\cP_G$ have automorphism group $Z(X,G)$ \cite[Proposition 4.5.5]{ngo_lemme_2010}, and hence so do the regular points. Thus $\sfM^{\xi,\reg}_G$ is an algebraic space smooth over $\A$, on which $\sfP_G^1$ acts freely, and the locus with nontrivial stabilizers is contained in its complement.

\subsubsection{Rational points}
Let $a\in\A(k)$. The Abel--Jacobi modifications at the marked point are rational points of $\cP_{G,a}$. They reach all degrees \cite[Proposition 12.20 and Lemma 12.23]{halleck-dube_weighted_2026}, and those of degree zero generate $\pi_0(\cP^1_{G,a})$ \cite[Proposition 12.18]{halleck-dube_weighted_2026}. They therefore meet all the components of $\cP_{G,a}$. Translating the Kostant section, we obtain a rational point in each geometric component of $\cM^\reg_{G,a}$, in particular of $\cM^{\xi,\reg}_{G,a}$. By density, each geometric connected component of $\sfM^\xi_{G,a}$ contains a rational regular point.

\medskip
Hypotheses (1)--(5) of \S\ref{sssec_hypotheses} are therefore satisfied.

\subsubsection{Codimension one}
\begin{lem}\label{lem_codim_un}
Let $\eta$ be a point of $\A$ of codimension at most one. Then:
\begin{enumerate}
\item $\eta$ is $G$-elliptic, and $\sfM^{\xi,\reg}_{G,\eta}$ is a trivial $\sfP_{G,\eta}^1$-torsor;
\item the square Picard stack $\sfP_{G,\eta}^{1,\square}$ is geometrically connected.
\end{enumerate}
The same holds for $\hG$.
\end{lem}
\begin{proof}
(1) For a proper Levi subgroup $M$, the $M$-elliptic stratum is contained in the image of the marked base of $M$. The latter has codimension at least $\deg D\geqslant2$ (Convention \ref{conv_hyp} (5)) \cite[Lemma 4.13.1 and Corollary 6.3.6]{ngo_lemme_2010}. The point $\eta$ is therefore $G$-elliptic; then $\cP^1_G=\cP_G$ and the whole regular fibre is stable, and the assertion follows from the Kostant section. This is hypothesis (6) of \S\ref{sssec_hypotheses}.

(2) Let $\bar\eta$ be a geometric point above $\eta$. By \cite[Proposition 4.10.3]{ngo_lemme_2010} and the anisotropy of $\hG$, the dual of $\pi_0(\sfP_{G,\bar\eta}^1)$ is $\widehat\bT(I_{\bar\eta},W_{\bar\eta})$, which contains $Z_\hG^\Gamma$. Let us show equality. An element $\kappa\in\widehat\bT(I_{\bar\eta},W_{\bar\eta})$ outside $Z_\hG^\Gamma$ defines a proper endoscopic group $H$ of $G$, of the same rank, and $\bar\eta$ lies in the image of the Hitchin base of $H$ \cite[Propositions 6.3.2 and 6.3.3]{ngo_lemme_2010}. This image has codimension $\deg D\cdot(|R_G^+|-|R_H^+|)\geqslant\deg D\geqslant2$ \cite[Lemma 4.13.1 and \S4.17.1]{ngo_lemme_2010}, and this bound passes to $\A$, which is étale over an open subset of the Hitchin base. Thus $|\pi_0(\sfP_{G,\bar\eta}^1)|=|Z_\hG^\Gamma|$.

The regular locus, which is a single orbit by (1), meets all the Stein leaves by density. The morphism $\pi_0(\sfP_{G,\bar\eta}^1)\to(Z_\hG^\Gamma)^\vee$ through which $\sfP_G^1$ acts on the leaves is therefore surjective, hence bijective by equality of orders. Its kernel, the group of components of the square, is trivial. In particular, hypothesis (D2) of \S\ref{ssec_dualite} is satisfied.
\end{proof}

\subsubsection{The square Picard stack and the Abel--Jacobi map}\label{ssec_carre}
Let $K/k$ be a field and $a\in\A(K)$, $M$-elliptic. Let $\bbX^1_{*,M}\subset\bbX_*(\bT)$ be the dual of $\widehat\bT/Z_\hM^{\Gamma,0}$ \cite[Proposition 12.25]{halleck-dube_weighted_2026}. The Abel--Jacobi map $\bbX^1_{*,M}\to\sfP_{G,a}^1$ induces a surjection $\bbX^1_{*,M}\to\pi_0(\sfP_{G,a}^1)$ \cite[Proposition 12.18 and Definition 12.24]{halleck-dube_weighted_2026}. Let $\Lambda_G\subset\bbX_*(\bT)$ be the dual of $\widehat\bT/Z_\hG^\Gamma$. We shall use three properties of the Abel--Jacobi modifications: their action on the leaves (Lemma~\ref{lem_carre_AJ}), their rationality (Lemma~\ref{lem_invariance_hensel}) and their compatibility with duality (Lemma~\ref{lem_tate_AJ}).

\begin{lem}\label{lem_carre_AJ}
Let $\delta_G:\sfP_G^1\to Z_G=(Z_\hG^\Gamma)^\vee$ be the morphism \eqref{eq_delta_general}. For $\lambda\in\bbX^1_{*,M}$, we have $\delta_G(\mathrm{AJ}(\lambda))=\lambda\bmod\Lambda_G$. In particular, the kernel of $\pi_0(\sfP_{G,a}^1)\to Z_G$ is $\pi_0(\sfP_{G,a}^{1,\square})$.
\end{lem}
\begin{proof}
Let $U=\Spec\cO^h_{\A,a}$; it factors through $\bigcup_{L\supset M}\A_{L-\elliptique}$. For $L\supset M$, we have $Z_{\widehat L}^{\Gamma,0}\subset Z_\hM^{\Gamma,0}$, hence $\bbX^1_{*,M}\subset\bbX^1_{*,L}$. The Abel--Jacobi modification $\mathrm{AJ}(\lambda)$, defined in families since $J\simeq T$ on $D_\infty$, is therefore a section of $\sfP_G^1$ over $U$. Since $U$ is connected and $Z_G$ constant, $\delta_G(\mathrm{AJ}(\lambda))$ can be computed at the generic point, in $U^\lozenge$. There, $\delta_G$ is the morphism to the group of components (Proposition \ref{prop_carre}), and the identification $\pi_0(\sfP_G^1)\simeq(Z_\hG^\Gamma)^\vee$ \cite[Corollary 4.10.4]{ngo_lemme_2010} sends $\mathrm{AJ}(\lambda)$ to $\lambda\bmod\Lambda_G$. Surjectivity of Abel--Jacobi then gives $\ker(\pi_0(\sfP_{G,a}^1)\to Z_G)=\pi_0(\sfP_{G,a}^{1,\square})$.
\end{proof}

\subsubsection{Torsors on the henselian neighbourhood}
Fix a semi-standard Levi subgroup $M$ and $a\in\A_{M-\elliptique}(k)$, and set $U=U_a$. The statements hold likewise for $\hG$.
\begin{lem}\label{lem_invariance_hensel}
Restriction induces isomorphisms $H^n(U,\sfP_G^1)\simeq H^n(k,\sfP_{G,a}^1)$ for $n\geqslant1$. Frobenius acts trivially on the components of $\sfP_{G,a}^1$ and of $\sfP_{G,a}^{1,\square}$, and we have
\[H^1(U,\sfP_G^1)\simeq\pi_0(\sfP_{G,a}^1),\qquad H^1(U,\sfP_G^{1,\square})\simeq\pi_0(\sfP_{G,a}^{1,\square}).\]
\end{lem}
\begin{proof}
The objects of $\cP_G$ have automorphism group $Z(X,G)$ \cite[Proposition 4.5.5]{ngo_lemme_2010}, so that $\sfP_{G,U}^1$ is a group algebraic space. The restriction isomorphisms are \cite[Theorems B.17--B.18]{cesnavicius_topology_2015}. The group $\pi_0(\sfP_{G,a}^1)$ is generated by Abel--Jacobi classes, which are rational, and Frobenius acts trivially on it. Lang's theorem gives $H^1(k,\sfP_{G,a}^1)=\pi_0(\sfP_{G,a}^1)$, and likewise for the square, with group of components $\pi_0(\sfP_{G,a}^{1,\square})$ (Lemma \ref{lem_carre_AJ}). These identifications send a class to the value of its cocycle at the arithmetic Frobenius $\Frob$, as in \S\ref{sssec_lectures_gerbe}; the class of $\cT_t$ is thus the cocycle $\Frob\mapsto\bar t$.
\end{proof}

For $t\in\bbX^1_{*,M}$, we denote by $\bar t\in\pi_0(\sfP_{G,a}^1)$ its Abel--Jacobi class, by $\cT_t$ a $\sfP_{G,U}^1$-torsor of class $\bar t$, and set $\sfM^{\xi,t}_{G,U}=\sfM^\xi_{G,U}\times^{\sfP_{G,U}^1}\cT_t$. We proceed likewise for $\hG$ and $s\in\bbX^1_{*,\hM}$, with torsors $\cS_s$.

\subsection{Duality and comparison}

\subsubsection{Data at \texorpdfstring{$\infty$}{infinity}}\label{sssec_infini}
The marked point identifies the fibre at $\infty$ of the regular centralizer with $\bT$. We recall below the objects attached to it on the non-rigidified stack $\cM^\xi_G$ and on $\cP_G$.
\begin{enumerate}
\item The $\bT$-torsor $\cE^T_\infty$ over $\cM^\xi_G$ of trivializations of $(E_\infty,\theta_\infty)$ sending $\theta_\infty$ to $t_\infty$. The action of $\cP_G$ modifies this torsor by evaluation at $\infty$ and induces a morphism $\mathrm{ev}_\infty:\cP_G\to B\bT$.
\item The \emph{type}. Let $y=(x_0,\alpha)$ be a point of $I_\hmu\sfM^\xi_G(k)$ and let $\tilde x_0$ be a lift of $x_0$ to $\cM^\xi_G$, which exists over $k$ since $H^2(k,Z(X,G))=0$. The group $\Aut(\tilde x_0)$ acts on the fibre $(\cE^T_\infty)_{\tilde x_0}$ through a morphism $\Aut(\tilde x_0)\to\bT$ given by evaluation at the marked point $\tilde\infty$. Composing with $\alpha$ gives the type \[\kappa_y:\hmu\to\bT^{W_a}/Z(X,G),\] which is independent of the lift (Lemma~\ref{lem_co_type}). For $s\in X^*(\bT)$ trivial on $Z(X,G)$, we write $\langle\kappa_y,s\rangle\in\bC^\times$ for the root of unity $\exp(2\pi i c)$, where $c\in\Z_{(p)}/\Z$ is the class of $s\circ\kappa_y\in\Hom(\hmu,\bG_m)$.
\item For $s\in X^*(\bT)$, the line bundle $L_s=\cE^T_\infty\times^{\bT,s}\bG_m$. On a twisted leaf, we still denote by $[L_s]$ the class in $\mathrm{Pic}_{\cX/U_a}$ obtained by gluing: a change of trivialization of the twist modifies $L_s$ by $s_*\mathrm{ev}_\infty(p)$, which comes from the base.
\item The twists $\cT_t$ and $\cS_s$ of \S\ref{ssec_carre}, with Abel--Jacobi classes $\bar t$ and $\bar s$.
\end{enumerate}
Thus the same $s\in X^*(\bT)=X_*(\widehat\bT)$ serves as a twist on the $\hG$ side and as a character on the $G$ side. For clarity, we note that for $s\in \bbX^1_{*,\hM}\subset X^*(\bT)$ the following conditions are equivalent.
\begin{enumerate}[label=(\alph*)]
\item $s$ is trivial on $Z(X,G)$;
\item $L_s$ descends to the rigidified stack $\sfM^\xi_G$, the group $Z(X,G)$ acting on $\cE^T_\infty$ through $Z(X,G)\subset\bT$;
\item $\AJ_\hG(s)$ is a section of $\sfP^{1,\square}_\hG$ (Lemma~\ref{lem_carre_AJ}, on the $\hG$ side).
\end{enumerate}
For $s\in\Sigma_a^\hG$ (\S\ref{ssec_torsion}), they are also equivalent to $s\in\Sigma_a^{\hG,\square}$, since $s$ is already trivial on $(Z_M^0)^\Gamma$ and $Z_M^\Gamma=Z(X,G)(Z_M^0)^\Gamma$ (Lemma~\ref{lem_racines} (4)). We proceed likewise on the $\hG$ side.

\subsubsection{Square Picard stacks and generic duality}
Fix $a\in\A(k)$ and set
\[
 P=\sfP_G^{1,\square}|_{U_a},
 \qquad P'=\sfP_\hG^{1,\square}|_{U_a}.
\]
Above $U_a^\lozenge$, these squares are the neutral components of the rigidified Picard stacks (Proposition~\ref{prop_carre}), hence abelian schemes. Chen--Zhu duality, in the quasi-split form of \cite[Theorem 4.28]{groechenig_geometric_2020}, makes them dual; we denote by $\cW^\lozenge$ the Poincaré biextension of $P|_{U_a^\lozenge}\times P'|_{U_a^\lozenge}$. This is hypothesis (D1). Hypothesis (D2) is Lemma~\ref{lem_codim_un} (2). By \S\ref{ssec_dualite}, $\cW^\lozenge$ therefore extends to a biextension $\cW$ over $U_a$.\label{ssec_tate}

\subsubsection{Compatibility of Poincaré with Abel--Jacobi}\label{sssec_pont}
\begin{lem}\label{lem_tate_AJ}
Let $s\in\bbX^1_{*,\hM}$ be trivial on $Z(X,G)$ and $\cX$ a leaf, twisted or not, of $\sfM^\xi_{G,U_a}$. We have
\[\Phi_\cW(\AJ_\hG(s))=[L_s]\quad\text{in }\mathrm{Pic}_{\cX/U_a}.\]
Likewise, for $t\in\bbX^1_{*,M}$ trivial on $Z_\hG^\Gamma$ and a leaf $\cY$ of $\sfM^{\hxi}_{\hG,U_a}$, we have $\Phi_{\cW^{\mathrm T}}(\AJ_G(t))=[L^\hG_t]$ in $\mathrm{Pic}_{\cY/U_a}$.
\end{lem}
\begin{proof}
The statement is local for the étale topology on $U_a$; we may therefore assume $\cX$ untwisted. By point (1) of \S\ref{sssec_infini}, we have $(z\sigma_j)^T_\infty=\mathrm{ev}_\infty(z)\cdot(\sigma_j)^T_\infty$ for $z\in P$, hence $i^*[L_s]=[s_*\mathrm{ev}_\infty]$ in $\mathrm{Pic}_{P/U_a}$, the second factor coming from the base. On the other hand, $i^*\Phi_\cW(\AJ_\hG(s))=[\cW(-,\AJ_\hG(s))]$. Above $U_a^\lozenge$, these two classes coincide by compatibility of Chen--Zhu duality with Abel--Jacobi \cite[\S 6.5]{groechenig_geometric_2020}, which exchanges the modification at $\infty$ by $s$ and evaluation at $\infty$ followed by $s$. They therefore coincide over $U_a$ by Lemma~\ref{lem_h_Gm} (2) applied to $\cT=P$, then on $\cX$ by Lemma~\ref{lem_h_Gm} (1). The $\hG$ side is identical, with $\cW^{\mathrm T}$.
\end{proof}

\begin{cor}\label{cor_type}\label{cor_gamma_type}
Let $t\in\Sigma_a^{G,\square}$, $s\in\Sigma_a^{\hG,\square}$, $\cX$ a leaf of $\sfM^{\xi,t}_{G,U_a}$ and $\cG=\cG(\cT_t,\cS_s)$. For every point $y$ of the cyclotomic inertia of $\cX_a$, we have
\[\exp\bigl(2\pi i f_\cG(y)\bigr)=\langle\kappa_y,s\rangle\,.\]
Likewise on the $\hG$ side.
\end{cor}
\begin{proof}
By Theorem~\ref{thm_gerbe} (1), $f_\cG(y)=\langle c_{y*}[\cS_{s,a}](\Frob)\rangle$. By Lemma~\ref{lem_invariance_hensel}, the class $[\cS_{s,a}]$ is the cocycle $\Frob\mapsto\bar s\in\pi_0(P'_a)$; since $c_y$ factors through $\pi_0(P'_a)$, we have $c_{y*}[\cS_{s,a}](\Frob)=c_y(\AJ_\hG(s))$. This character can be computed over $\bar k$, where we may assume $\cX$ untwisted. By Lemma~\ref{lem_tate_AJ}, $\Phi_\cW(\AJ_\hG(s))$ and $[L_s]$ coincide in the relative Picard sheaf. Inertia acting trivially on the fibres of the line bundles coming from the base, $c_y(\AJ_\hG(s))$ is the character by which $\alpha$ acts on the fibre of $L_s$ at $x_0$, that is, $s\circ\kappa_y$ by definition of the type.
\end{proof}

\subsubsection{Volumes}
The homomorphism $\rho$ of \cite[Construction 4.30]{groechenig_geometric_2020} induces an isomorphism between the relative Lie algebras of the two Picard stacks. In Proposition~\ref{prop_reduction_arcs}, we choose invariant forms which correspond under $\rho$. For $b\in B_a^\flat$, $\rho$ induces on the generic fibre $b_F$ an isogeny of degree prime to $p$ between neutral components. The volumes $V_{G,b}$ and $V_{\hG,b}$ are therefore equal \cite[Proposition 2.2]{groechenig_geometric_2020}.

\subsubsection{Comparison}\label{ssec_comptage}
\begin{thm}\label{thm_hitchin_pondere}
For $t\in\Sigma_a^{G,\square}$ and $s\in\Sigma_a^{\hG,\square}$, we have
\[
 \frac{1}{m_G}
 \sum_{y\in[I_\hmu\sfM^{\xi,t}_{G,a}(k)]}
       \frac{\langle\kappa_y,s\rangle\,q^{-w(y)}}{|\Aut(y)|}
 =
 \frac{1}{m_\hG}
 \sum_{z\in[I_\hmu\sfM^{\hxi,s}_{\hG,a}(k)]}
       \frac{\langle\kappa_z,-t\rangle\,q^{-w(z)}}{|\Aut(z)|},
\]
where $m_G=|Z_\hG^\Gamma|$ and $m_\hG=|Z_G^\Gamma|$ are the numbers of leaves.
\end{thm}
\begin{proof}
The torsors $\cT_t$ and $\cS_s$ reduce to the squares (\S\ref{ssec_torsion}), and $\cT_{-t}=-\cT_t$. By Corollary~\ref{cor_type}, the left-hand side is the sum of Proposition~\ref{prop_reduction_arcs} for the function $\exp(2\pi i f_\cG)$, with $\cG=\cG(\cT_t,\cS_s)$ leaf by leaf, and the right-hand side is the one for $\exp(2\pi i f_{\cG^{\mathrm T}})$, with $\cG^{\mathrm T}=\cG^{\mathrm T}(\cS_s,-\cT_t)$. By Proposition~\ref{prop_reduction_arcs}, each side is an integral over the arcs $b\in B_a^\flat$, and it suffices to compare the contributions of each $b$. Each one is a sum over the leaves, whose terms are equal, $m_G$ (resp. $m_\hG$) in number; normalizing by $1/m_G$ (resp. $1/m_\hG$) reduces them to a single leaf.

By Theorem~\ref{thm_tate_phases}, the contribution of a leaf on the $G$ side equals $V_{G,b}$ times a phase given by the linking of $(\cT_t,\cS_s)$, under a generic triviality condition; on the $\hG$ side, it is $V_{\hG,b}$ times the phase associated with $(\cS_s,-\cT_t)$, for the transposed biextension. Replacing $\cT_t$ by $-\cT_t$ compensates the change of sign of linking due to transposition (Lemma~\ref{lem_Lk}), and preserves the generic triviality condition. The phases therefore coincide, and we conclude by the equality of volumes.
\end{proof}

\section{Coendoscopic data and monodromy}\label{sec_levis}

We compare the Hitchin characteristics $a_H$ and $a$ related by a pointed coendoscopic transfer. The key point is that their cameral monodromies coincide and determine the same torus. The centralizer of this torus will give the common Levi subgroup used to compare the parabolic reductions.

\subsection{Pointed coendoscopic data and transfer of bases}\label{ssec_co_donnees}

We denote by $\Phi^G$ the root system of $(\bG,\bT)$ and by $\Delta$ the base defined by $\bB$. We work in $K=\bG\rtimes\Gamma$, where $\Gamma$ is the group of the pointed covering $X'\to X$. For a type $\kappa:\hmu\to\bT$, we set $K_\kappa=\Cent_K(\kappa)$, $\bH_\kappa=K_\kappa^0$ and $\pi_0(\kappa)=\pi_0(K_\kappa)$. The group $\bH_\kappa$ is split reductive, with maximal torus $\bT$ and roots $\Phi_\kappa=\{\beta\in\Phi^G:\beta\circ\kappa=1\}$.

\begin{convention}\label{conv_co_epinglage}
We pin $\bH_\kappa$ with respect to $\bT$ and $B_\bH=\bB\cap\bH_\kappa$, keeping the pinning vectors of $\bG$ for the roots in $\Delta\cap\Phi_\kappa$.
\end{convention}

The stabilizer $\widetilde\pi_0(\kappa)\subset K_\kappa$ of this pinning is an extension of $\pi_0(\kappa)$ by $Z_{\bH_\kappa}$ \cite[Definition 2.18]{groechenig_twisted_2026}. We denote by $\mathbf o_H(\pi)$ the pinned automorphism induced by a representative $s(\pi)\in\widetilde\pi_0(\kappa)$ of $\pi$, and by $\mathbf o_G:\pi_0(\kappa)\to\Gamma$ the morphism induced by the projection of $K$ onto $\Gamma$.

\begin{dfn}\label{dfn_co_donnee}
A pointed coendoscopic datum is a triple $\cE=(\kappa,\rho_\kappa,f_\cE)$, where $\rho_\kappa$ is a $\pi_0(\kappa)$-torsor on $X$ pointed at $\infty$ and $f_\cE:\rho_\kappa\to X'$ is pointed and $\mathbf o_G$-equivariant. We denote by $Y$ the pointed component of $\rho_\kappa$ and by $\Gamma_\cE$ its stabilizer. We set
\[
D_\cE=K_\kappa\times_{\pi_0(\kappa)}\Gamma_\cE,\qquad
\widetilde\Gamma_\cE=\widetilde\pi_0(\kappa)\times_{\pi_0(\kappa)}\Gamma_\cE,\qquad
H_\cE=\bH_\kappa\times^{\Gamma_\cE,\mathbf o_H}Y.
\]
\end{dfn}

This presentation is that of \cite[\S2.3]{groechenig_twisted_2026}, relative to the pointed covering $X'\to X$. The covering $Y\to X$ is geometrically connected, since it is connected and pointed. The morphism $Y\to X'$ is surjective, its image being open and closed in $X'$ and containing the marked point. It follows that $\mathbf o_G:\Gamma_\cE\to\Gamma$ is surjective. The group $H_\cE$ is quasi-split by descent of the pinning along $Y\to X$.

\begin{lem}\label{lem_co_normalisateur}
Via its inclusion into $\bW\rtimes\Gamma$, the group $W_\cE=N_{D_\cE}(\bT)/\bT$ fits into the split exact sequence
\[
1\longrightarrow W_{\bH_\kappa}\longrightarrow W_\cE\longrightarrow\Gamma_\cE\longrightarrow1.
\]
\end{lem}
\begin{proof}
Let $W_\kappa$ be the stabilizer of $\kappa$ in $\bW\rtimes\Gamma$. Every lift of an element of $W_\kappa$ to $N_K(\bT)$ lies in $K_\kappa$. Its component defines a morphism $q_\kappa:W_\kappa\to\pi_0(\kappa)$, with kernel $W_{\bH_\kappa}$ since $\bT\subset\bH_\kappa$. On $W_\cE$, this morphism is the projection onto the components of $D_\cE$. The pinned representatives of the elements of $\Gamma_\cE$ lie in $D_\cE$ and normalize $\bT$. Their classes give a section, since two representatives of the same component differ by an element of $Z_{\bH_\kappa}\subset\bT$.
\end{proof}

In particular, $p$ divides neither $|W_{\bH_\kappa}|$ nor $|\Gamma_\cE|$. We denote by $\widetilde\cA^{G-\infty}_{H_\cE}$ the open subset of the marked base of $H_\cE$ where $t_\infty$ is regular semisimple for $\bG$.

\begin{lem}[Transfer of bases]\label{lem_co_nu}
The quotient $\bt/W_{\bH_\kappa}\to\bt/\bW$ descends to a morphism $\fc_{H_\cE,D}\to\fc_{G,D}$, which induces a finite morphism $\nu_\cE:\cA_{H_\cE}\to\cA_G$. On the marked bases, the morphism
\[
\widetilde\nu_\cE:\widetilde\cA^{G-\infty}_{H_\cE}\longrightarrow\widetilde\cA_G,\qquad
(a_H,t_\infty)\longmapsto(\nu_\cE(a_H),t_\infty)
\]
is a closed immersion.
\end{lem}
\begin{proof}
The inclusion $W_\cE\subset\bW\rtimes\Gamma$ makes the quotient morphism equivariant for the actions of $\Gamma_\cE$ induced by $\mathbf o_H$ on the source and by $\mathbf o_G$ on the target. We descend it along $Y\to X$, using $Y\to X'$ on the side of $G$, and then twist it by $D$. The pointing makes the evaluations at $\infty$ compatible.

The scaling actions on the two bases have strictly positive weights, and $\nu_\cE$ is equivariant. Indeed, the Chevalley invariant algebras are polynomial, and one can choose a space of homogeneous generators stable under the splitting actions by splitting the augmentation ideal modulo its square. The geometric fibre over $0$ of the morphism between the Chevalley quotients consists of the single point $0$. Hence every section lying over the zero characteristic vanishes at each geometric point of $X$, and is therefore zero. Finiteness of $\nu_\cE$ follows by graded Nakayama.

The marked morphism is finite. Indeed, in the finite base change $\cA_{H_\cE}\times_{\cA_G}\widetilde\cA_G$, the condition $a_H(\infty)=\chi_H(t_\infty)$ defining $\widetilde\cA^{G-\infty}_{H_\cE}$ is closed by separatedness of $\bt/W_{\bH_\kappa}$, where $\chi_H$ denotes the quotient by $W_{\bH_\kappa}$.

To check that $\widetilde\nu_\cE$ is a monomorphism, let $(a_H,t_\infty)$ and $(a'_H,t_\infty)$ be two points with values in a $k$-algebra $R$ with the same image $(a,t_\infty)$. They give two sections of $X_R\times_{a,\fc_{G,D}}\fc_{H_\cE,D}\to X_R$ which coincide at $\infty_R$. On the open subset $U\subset X_R$ where $a$ is regular semisimple, this morphism is finite étale. The locus where the two sections agree is therefore open and closed there. It contains $\infty_R$, and each geometric fibre of $U\to\Spec R$ is connected, whence equality on $U$. Since the discriminant is invertible at $\infty_R$, it is a non-zero-divisor on each fibre, which is integral. By flatness of $X_R$ over $R$, $U$ is schematically dense in $X_R$ \cite[Tag 062Y]{authors_stacks_2024}. Separatedness therefore gives equality on $X_R$. A finite monomorphism is a closed immersion \cite[Tag 04XV]{authors_stacks_2024}.
\end{proof}

We thus obtain, for pointed coendoscopic data, the analogue of Ngô's closed immersion for endoscopic data \cite[Proposition 6.3.2]{ngo_lemme_2010}. See also \cite[Proposition 3.28]{halleck-dube_weighted_2026} for the formulation in the endoscopic setting.

\subsection{Preservation of monodromy and the common Levi subgroup}\label{ssec_co_levi_nc}

\subsubsection{The torus associated with the compatible locus}\label{ssec_co_levis}
Recall that for $\tilde a\in\cA_G$ we write $\bW_{\tilde a}\subset \bW\rtimes\Gamma$ for the pointed cameral monodromy of $\tilde a$ \cite[\S 4.10]{ngo_lemme_2010}.
\begin{prop}\label{prop_co_monodromie}
Let $\tilde a_H\in\widetilde\cA^{G-\infty}_{H_\cE}$ and $\tilde a=\widetilde\nu_\cE(\tilde a_H)$. Via the inclusion $W_\cE\subset\bW\rtimes\Gamma$, the pointed cameral monodromies of $\tilde a_H$ and $\tilde a$ coincide. In particular,
\[
\bW_{\tilde a_H}=\bW_{\tilde a},\qquad S_{\tilde a_H}=S_{\tilde a},\qquad \bW_{\tilde a_H}\twoheadrightarrow\Gamma_\cE,
\]
where $S_{\tilde a}=(\bT^{\bW_{\tilde a}})^0$, and likewise for $\tilde a_H$.
\end{prop}
\begin{proof}
Let $U\subset X$ be the locus where the characteristic of $\tilde a$ is regular semisimple. Over $U$, the cameral cover $Q_H$ on $Y_U$ is a $W_\cE$-torsor on $U$, and the cameral cover $Q$ on $X'_U$ is a $(\bW\rtimes\Gamma)$-torsor on $U$. The action of $\eta\in W_\cE$ on the coordinates $(y,t)$ of $Q_H$ is given by $q_\kappa(\eta)$ on $y$ and by $\eta$ on $t$.

The morphism $Y_U\to X'_U$ and the identity on the cameral coordinate induce a pointed morphism $Q_H\to Q$, equivariant for the inclusion $W_\cE\subset\bW\rtimes\Gamma$. Indeed, the action on the splitting coverings is compatible with $\mathbf o_G$, and the action on the cameral coordinate is the same. By extension of the structure group, we obtain $Q_H\times^{W_\cE}(\bW\rtimes\Gamma)\simeq Q$, whence the equality of the monodromies in $\bW\rtimes\Gamma$ and that of the tori. Finally, the projection onto $\Gamma_\cE$ is the monodromy of $Y_U\to U$, which is surjective since $Y_U$ is connected.
\end{proof}
\medskip

For a semi-standard Levi subgroup $M$ of $G$, we denote by $A_M$ its maximal split central torus, identified with a subtorus of $\bT^\Gamma$ via the pointing at $\infty$.

\begin{prop}\label{prop_co_compatible}
A point $\tilde a\in\widetilde\cA_G$ is compatible if and only if $S_{\tilde a}\subset\bT^\Gamma$. In this case, it is $M$-elliptic for $M=\Cent_G(S_{\tilde a})$, and $A_M=S_{\tilde a}$.
\end{prop}

\begin{proof}
If $\tilde a$ is compatible and $M$-elliptic, then $S_{\tilde a}=A_M$ by \cite[Lemma 3.26(c)]{halleck-dube_weighted_2026}.

Conversely, assume $S=S_{\tilde a}\subset\bT^\Gamma$ and set $M=\Cent_G(S)$. A generic cocharacter $\lambda$ of $S$ defines over $X$ a semi-standard parabolic subgroup with Levi factor $M$. Since $\Gamma$ fixes $S$ pointwise, the Weyl component of every element of $\bW_{\tilde a}$ also fixes $S$ pointwise, hence belongs to the stabilizer of $\lambda$ in $\bW$, which is $W_M$. Thus $\bW_{\tilde a}\subset W_M\rtimes\Gamma$.

By \cite[Proposition 3.23]{halleck-dube_weighted_2026}, the point $\tilde a$ lifts to the marked base of $M$, with the same monodromy. We have $S\subset A_M$ by construction, and $A_M\subset S$ since $W_M\rtimes\Gamma$ fixes $A_M$. If the lift came, up to a change of marking, from a proper Levi subgroup $L$ of $M$, then $S$ would contain a conjugate of $A_L$, contradicting $\dim A_L>\dim A_M$. The lift is therefore $M$-elliptic.
\end{proof}

\subsubsection{The Levi subgroup of the sector}\label{sssec_co_levi_secteur}

We denote by $\bM$ the marked fibre of the Levi subgroup $M$.

\begin{lem}[Standardization]\label{lem_co_standardisation}
Every semi-standard Levi subgroup $M$ is conjugate to a standard Levi subgroup by an element $w\in\bW^\Gamma$ that lifts to $N_G(T)(X)$. The same element standardizes the dual Levi subgroup $\hM$.
\end{lem}

\begin{proof}
Choose $\mu\in X_*(A_M)$ such that $\Cent_\bG(\mu)=\bM$. The unique element of minimal length sending $\mu$ into the closed dominant chamber is fixed by $\Gamma$, since $\Gamma$ fixes $\mu$ and preserves the dominant chamber and the length. Its Tits lift descends to $X$. The correspondence between roots and coroots gives the dual assertion.
\end{proof}

We may therefore assume from now on that $M$ is standard.

Fix $\tilde a\in\A_{M-\elliptique}$ and a pair $(\cE,\tilde a_H)$ above $\tilde a$. Set $S=S_{\tilde a}=A_M$. Since $S\subset\bT^\Gamma$, we have $\Cent_K(S)=\bM\rtimes\Gamma$. For a possibly non-connected group $B$, we denote by $A(B)$ the largest subtorus of its centre. In particular, $A(D_\cE)=A_{H_\cE}$, since the elements of $Z_{\bH_\kappa}$ centralizing $D_\cE$ are the fixed points of $\mathbf o_H(\Gamma_\cE)$.

\begin{dfn}\label{dfn_co_elliptique}
The datum $\cE$ is elliptic if $A_{H_\cE}=1$ or, equivalently, if $Z(X,H_\cE)$ is finite. By the description of the centre of $D_\cE$, this is equivalent to $A(D_\cE)=1$.
\end{dfn}

\begin{prop}\label{prop_co_levi_non_connexe}
Let $C_\cE=\Cent_{D_\cE}(S)=D_\cE\cap(\bM\rtimes\Gamma)$ and $\bM_\cE=\Cent_{\bH_\kappa}(S)=\bM\cap\bH_\kappa$. Then $C_\cE^0=\bM_\cE$, the inclusion $C_\cE\subset D_\cE$ induces an isomorphism on component groups, and $A(C_\cE)=S$.
\end{prop}
\begin{proof}
The intersection $C_\cE\cap\bH_\kappa=\bM_\cE$ is connected, since it is the centralizer of a torus in $\bH_\kappa$. For each $\pi\in\Gamma_\cE$, choose an element of $\bW_{\tilde a_H}$ projecting onto $\pi$, by Proposition~\ref{prop_co_monodromie}. This element fixes $S$ pointwise, so its lift to $D_\cE$ normalizing $\bT$ belongs to $C_\cE$ and lies in the component $\pi$. This gives the isomorphism on components.

The torus $S$ is central in $C_\cE$. Conversely, the torus $A(C_\cE)$ is central in $\bM_\cE$ and contained in $\bT$. The lifts of all elements of $\bW_{\tilde a_H}$ centralize $A(C_\cE)$, hence $A(C_\cE)\subset S_{\tilde a_H}=S$.
\end{proof}

\begin{lem}\label{lem_co_epinglage_levi}
We have $\widetilde\Gamma_\cE\subset C_\cE$. In particular, $\mathbf o_H(\Gamma_\cE)$ fixes $S$ pointwise and preserves $\bM_\cE$, which is a standard Levi subgroup of $\bH_\kappa$.
\end{lem}
\begin{proof}
Let $\pi\in\Gamma_\cE$. By Proposition~\ref{prop_co_monodromie}, an element of $\bW_{\tilde a_H}$ above $\pi$ can be written as the product of an element of $W_{\bH_\kappa}$ and the class of the pinned representative $s(\pi)$. It fixes every cocharacter of $S$. If $\mu\in X_*(S)$ is dominant for $\bB$, then $\mu$ and $\mathbf o_H(\pi)\mu$ therefore lie in the same $W_{\bH_\kappa}$-orbit and are both dominant for $B_\bH$. Hence they are equal. Since $M$ is standard, the cone of dominant cocharacters in $X_*(S)_\bR$ spans this space. It follows that $s(\pi)$ centralizes $S$.

For a generic dominant cocharacter of $S$, the centralizer in $\bH_\kappa$ is $\bM_\cE$ and the associated parabolic subgroup contains $B_\bH$. Thus $\bM_\cE$ is standard.
\end{proof}

\begin{cor}\label{cor_co_compatible_H}
The point $\tilde a_H$ is compatible for $H_\cE$, and $\tilde a_H\in\A^{H_\cE}_{M_\cE-\elliptique}$, where $M_\cE$ is the standard Levi subgroup of $H_\cE$ with fibre $\bM_\cE$. We have $A_{M_\cE}=S=A_M$.
\end{cor}
\begin{proof}
We have $S_{\tilde a_H}=S$ (Proposition \ref{prop_co_monodromie}) and $S\subset\bT^{\mathbf o_H(\Gamma_\cE)}$ (Lemma \ref{lem_co_epinglage_levi}). Proposition~\ref{prop_co_compatible}, applied to $H_\cE$ with the pinned action of $\Gamma_\cE$, gives compatibility, $M_\cE$-ellipticity with $M_\cE=\Cent_{H_\cE}(S)$, with fibre $\bM_\cE$, and $A_{M_\cE}=S$.
\end{proof}

\subsubsection{Centres}\label{sssec_co_centres}\label{lem_co_sections}

Evaluation at $\infty$ identifies $Z(X,M)$ with $Z_\bM^\Gamma$ and $H^0(X,Z(M)^0)$ with $(Z_\bM^0)^\Gamma$. Indeed, for every $k$-algebra $R$, a section of the centre corresponds to a $\Gamma$-equivariant morphism $X'_R\to (Z_\bM)_R$. This morphism is constant, since $X'$ is proper and geometrically connected and $Z_\bM$ is affine. The same argument applies to $H_\cE$ with the covering $Y\to X$.

We set $A_M=(Z_\bM^\Gamma)^0$ and write $Z_M^\Gamma$ and $(Z_M^0)^\Gamma$ for the groups of fixed points on the marked fibre.

For $M$ semi-standard, we write $\Phi_M=\Phi(\bM,\bT)$, $\Phi_M^+=\Phi_M\cap\Phi(\bB,\bT)$ and $\Delta_M$ for the corresponding base, permuted by $\Gamma$; if $M$ is standard, $\Delta_M=\Delta\cap\Phi_M$. We denote by $\hM\supset\widehat\bT$ the Levi subgroup of $\hG$ with roots $\Phi_M^\vee$; it is semi-standard by Lemma \ref{lem_co_standardisation}. We set $Z_\bM^{\Gamma,0}=(Z_\bM^\Gamma)^0=A_M$, and likewise $Z_\hM^{\Gamma,0}=A_\hM$.

\begin{lem}\label{lem_co_lisse}
Let $\Pi$ be a finite group of order prime to $p$, acting on a diagonalizable $k$-group $D$ whose character group has torsion of order prime to $p$. Then $D^\Pi$ is smooth: $(D^\Pi)^0$ is a torus and $\pi_0(D^\Pi)$ has order prime to $p$.
\end{lem}
\begin{proof}
We have $D^\Pi=\Spec k[X^*(D)_\Pi]$. For a lattice $L$ with an action of $\Pi$, the torsion of $L_\Pi$ is killed by $|\Pi|$: it is contained in the kernel of the norm $L_\Pi\to L^\Pi$, whose target is torsion-free, and the composite $L_\Pi\to L^\Pi\to L_\Pi$ is multiplication by $|\Pi|$. Now, for a finitely generated abelian group $L'$, there is an exact sequence $(L'_{\mathrm{tor}})_\Pi\to L'_\Pi\to(L'/L'_{\mathrm{tor}})_\Pi\to0$. Applying it to $L'=X^*(D)$, we find that there is no $p$-torsion in the first term, since $X^*(D)_{\mathrm{tor}}$ is finite without $p$-torsion by smoothness of $D$, nor in the last, since this quotient is a lattice. But a diagonalizable group without $p$-torsion in its characters is smooth, which concludes.
\end{proof}

\begin{lem}[Centres]\label{lem_racines}
Let $M$ be a semi-standard Levi subgroup of $G$.
\begin{enumerate}
\item We have $Z_\bM=\bigcap_{\alpha\in\Phi_M}\ker\alpha$, hence \[X^*(Z_\bM)=X^*(\bT)/\bZ\Delta_M\qquad\text{and}\qquad X^*(Z_\bM^\Gamma)=(X^*(\bT)/\bZ\Delta_M)_\Gamma.\]
\item The groups $Z_\bM^{\Gamma,0}\subset(Z_\bM^0)^\Gamma\subset Z_\bM^\Gamma$ are smooth, with neutral component $A_M$, and the inclusions have finite index.
\item We have $\dim A_M=\dim A_\hM$. In particular, $G$ has anisotropic centre if and only if $\hG$ does, and $Z(X,G)$, $Z(X,\hG)$ are then finite of order prime to $p$.
\item We have
\[Z_\bM^\Gamma=Z_\bM^{\Gamma,0}\cdot Z_\bG^\Gamma=(Z_\bM^0)^\Gamma\cdot Z_\bG^\Gamma\,,\qquad Z_\hM^\Gamma=Z_\hM^{\Gamma,0}\cdot Z_\hG^\Gamma=(Z_\hM^0)^\Gamma\cdot Z_\hG^\Gamma\,.\]
Equivalently, $Z_\hM^\Gamma/Z_\hM^{\Gamma,0}\simeq Z_\hG^\Gamma/(Z_\hM^{\Gamma,0}\cap Z_\hG^\Gamma)$, and, in $X^*(\widehat\bT)=X_*(\bT)$,
\[X^*(\widehat\bT/Z_\hM^\Gamma)=X^*(\widehat\bT/Z_\hM^{\Gamma,0})\cap X^*(\widehat\bT/Z_\hG^\Gamma)\,.\]
\end{enumerate}
Points (1) and (2) hold for $\hM$, with $(X_*(\bT),\Delta_M^\vee)$.
\end{lem}
\begin{proof}
\begin{enumerate}
\item Let $\alpha\in\Phi_M$. By definition of the pinning, there is a subgroup $U_\alpha\subset\bM$ on which $\bT$ acts by $\alpha$. Now $\bM$ is generated by $\bT$ and the $U_\alpha$, $\alpha\in\Phi_M$. The rest follows by duality.

\item By (1), the torsion of $X^*(Z_\bM)$ is $(\Q\Phi_M\cap X^*(\bT))/\Z\Phi_M$. It is contained in the quotient of the weight lattice of $\Phi_M$ by the root lattice, which is killed by $|W_M|$: indeed, $W_M$ acts trivially on this quotient, while $\sum_{w\in W_M}w$ vanishes on the rational space spanned by the roots of $M$. Lemma \ref{lem_co_lisse} therefore applies to $Z_\bM$ and to $Z_\bM^0$, since $p\nmid|\Gamma|$. The torus $Z_{\bM}^{\Gamma,0}$ is connected, contained in $Z_{\bM}$ and fixed by $\Gamma$; it is therefore contained in $(Z_{\bM}^0)^\Gamma$. The three groups are smooth with the same neutral component, and the quotients are therefore finite.

\item By (1) and exactness of coinvariants over $\bQ$, $\dim A_M=\dim(X^*(\bT)_\bQ)_\Gamma-|\Delta_M/\Gamma|$. The first term does not change under duality, since for every representation $V$ of $\Gamma$ over $\Q$ we have $V_\Gamma\simeq V^\Gamma$ (by averaging) and $(V^*)^\Gamma=(V_\Gamma)^*$; nor does the second, the bijection $\alpha\mapsto\alpha^\vee$ being $\Gamma$-equivariant. If $A_G=1$, the group $Z(X,G)=Z_\bG^\Gamma$ is finite, and of order prime to $p$ by (2); likewise for $\hG$.

\item By Lemma \ref{lem_co_standardisation}, whose $w$ commutes with $\Gamma$ and acts trivially on $Z_\bG$, we may assume $M$ standard, so that $\Delta_M\subset\Delta$. Set $L=X^*(\bT)$, $B=(L/\bZ\Delta_M)_\Gamma=X^*(Z_\bM^\Gamma)$ and $P=\bZ\Delta/\bZ\Delta_M$, free with basis $\Delta\smallsetminus\Delta_M$. The sequence $0\to P\to L/\bZ\Delta_M\to L/\bZ\Delta\to0$ is exact, and passing to $\Gamma$-coinvariants gives, by right exactness, a sequence $P_\Gamma\to B\to X^*(Z_\bG^\Gamma)\to0$.
Since $\Gamma$ acts on $\Delta\smallsetminus\Delta_M$ by permutations, the module $P$ is itself a permutation module, and $P_\Gamma$ is free, with basis the orbits. The map $P_\Gamma\to B$ is injective after tensoring with $\bQ$, by exactness of coinvariants over $\bQ$. Its kernel is therefore a torsion subgroup of $P_\Gamma$, that is, zero. Its image $\overline P$ is free, whence $\overline P\cap B_{\mathrm{tor}}=0$.
Since $X^*(Z_\bM^{\Gamma,0})=B/B_{\mathrm{tor}}$ and $X^*(Z_\bG^\Gamma)=B/\overline P$, the morphism $Z_\bM^{\Gamma,0}\times Z_\bG^\Gamma\to Z_\bM^\Gamma$ is dual to an injection, hence faithfully flat. The case of $\hM$ is identical, $\bZ\Delta^\vee/\bZ\Delta_M^\vee$ also being a permutation module. 
\end{enumerate}
\end{proof}

\begin{rmk}\label{rmk_racines}
\begin{enumerate}
\item The inclusions of (2) are strict in general: for $G=\mathrm U_{X'/X}(1)$, $Z_\bG^{\Gamma,0}=1\subsetneq(Z_\bG^0)^\Gamma=\mu_2$ \cite[Remark 12.30]{halleck-dube_weighted_2026}; for $G=\mathrm{SL}_2$, $(Z_\bG^0)^\Gamma=1\subsetneq Z_\bG^\Gamma=\mu_2$. The group $(Z_\bM^0)^\Gamma$ appears in the count, and $Z_\bM^{\Gamma,0}$ in the connected components of the Picard stack.
\item The proof of (3) only uses the fact that $\Gamma$ permutes a base of $\Phi_M$. It therefore applies to $\bH_\kappa$, with $\Gamma_\cE$ acting through $\mathbf o_H$.
\end{enumerate}
\end{rmk}

\section{Decomposition of the twisted inertia}\label{sec_hitchin_inertie}

We describe the sectors of the inertia of the truncated Hitchin stack. Evaluating an automorphism at $\infty$ gives its type $\kappa$. We first construct the sector of type $\kappa$ before truncation, and then compare the stability of Higgs bundles on both sides of the transfer.

\subsection{Sectors before truncation}\label{ssec_co_transfert}

Above $\tilde a$, we decompose the inertia according to the type $\kappa$ of the automorphism at the marked point, defined in \S\ref{sssec_infini}.

\begin{lem}\label{lem_co_type}
The type $\kappa_\gamma$ factors through $\bT^{\bW_{\tilde a}}$, and it is defined over $k$. For a point of $I_\hmu\sfM_G$, the type takes values in $\bT^{\bW_{\tilde a}}/Z(X,G)$.
\end{lem}
\begin{proof}
Since $t_\infty$ is regular semisimple, $a\in\cA^\heartsuit$, and $\Aut(m)$ is identified with a subgroup of $H^0(X,J_a^\flat)=\bT^{\bW_{\tilde a}}$ by evaluation at $\tilde\infty$ \cite[Corollary 4.11.3]{ngo_lemme_2010}. The groups $\hmu$ and $\bT$ being split, $\Hom_k(\hmu,\bT)=\Hom_{\bar k}(\hmu,\bT)$. Finally, rigidification quotients the automorphism groups by $Z(X,G)$, which gives the last point.
\end{proof}

We recall the notion of a central gerbe and the decomposition theorem of Groechenig, Li, Wyss and Ziegler \cite[Definition 2.18 and Theorem 2.22]{groechenig_twisted_2026} over $\A^\text{ani}$. Their construction applies whenever the marking at $\infty$ is regular semisimple, so the decomposition holds over the entire compatible locus $\A$.

\begin{dfn}\label{dfn_co_beta}
We denote by $\beta_\cE\in H^2(X,Z(H_\cE))$ the gerbe of lifts of the $\Gamma_\cE$-torsor $Y$ to $\widetilde\Gamma_\cE$, whose kernel is $Z_{\bH_\kappa}$.
\end{dfn}

\begin{convention}\label{conv_co_champs}
For a pointed coendoscopic datum $\cE$, we denote by $\cM_\cE=\cM^{\beta_\cE,G-\infty}_{H_\cE}$ the stack of $H_\cE$-Higgs bundles twisted by $\beta_\cE$, marked at $\infty$ by a $G$-regular point.
\end{convention}

\begin{thm}\label{prop_co_GLWZ}
Over $\A_{\bar k}$, the morphisms $\widetilde\mu_\cE$, lying over the morphisms $\widetilde\nu_\cE$, induce an equivalence
\[
\bigsqcup_\cE\cM_{\cE,\bar k}\xrightarrow{\;\sim\;} I_\hmu\cM_{G,\bar k}.
\]
The union runs over the isomorphism classes of pointed coendoscopic data over $\bar k$, the bases of the sectors being restricted to $\widetilde\nu_\cE^{-1}(\A_{\bar k})$. The sector associated with $\cE$ is of type $\kappa_\cE$.
\end{thm}
Finally, we establish the existence criterion and the uniqueness of the coendoscopic pair of type $\kappa$ above $\tilde a$.

\begin{lem}\label{lem_co_unicite}
Let $\tilde a\in\widetilde\cA_G$ and $\kappa:\hmu\to\bT$, and denote by $I_{\tilde a}\subset\bW_{\tilde a}$ the subgroup generated by the images of the inertias at the points of $X\smallsetminus U$ \cite[4.10]{ngo_lemme_2010}. There exists a pair $(\cE,\tilde a_H)$ of type $\kappa$ with $\widetilde\nu_\cE(\tilde a_H)=\tilde a$ if and only if $\bW_{\tilde a}$ fixes $\kappa$ and $I_{\tilde a}\subset W_{\bH_\kappa}$. This pair is then unique up to unique pointed isomorphism.
\end{lem}
\begin{proof}
We follow the argument of \cite[Proposition 6.3.3]{ngo_lemme_2010}, reformulated in terms of pointed coendoscopic data.
Let $U\subset X$ be the regular semisimple locus of $a$, with pointed monodromy $\mu_a$. If $\bW_{\tilde a}$ fixes $\kappa$, the morphism $q_\kappa$ of Lemma~\ref{lem_co_normalisateur} applies to this monodromy.

If a pair exists, Proposition \ref{prop_co_monodromie} shows that $\bW_{\tilde a}$ fixes $\kappa$ and that the monodromy of $\rho_\kappa|_U$ is $q_\kappa\mu_a$. The latter kills the inertias since $\rho_\kappa$ is étale over $X$, whence $I_{\tilde a}\subset\ker q_\kappa=W_{\bH_\kappa}$.

Conversely, under these conditions, $q_\kappa\mu_a$ defines a pointed torsor over $U$ which extends uniquely to $X$. Its projection under $\mathbf o_G$ gives the torsor $X'$ and provides $f_\cE$. The cameral values modulo $W_{\bH_\kappa}$ descend over $U$ to a section of $\mathfrak c_{H_\cE,D}$ above $a$. Finiteness of the Chevalley morphism and normality of $X$ extend this section uniquely to $X$, with marking $t_\infty$.

Finally, every sought pair has this pointed monodromy and this section over $U$: uniqueness of the extensions concludes.
\end{proof}

\begin{rmk}\label{rmk_co_TIW}
By Theorem \ref{prop_co_GLWZ} and Lemma \ref{lem_co_unicite}, the type $\kappa$ of every point of $I_\hmu\cM_G$ above $\tilde a$ satisfies $I_{\tilde a}\subset W_{\bH_\kappa}$, that is, $\kappa\in\bT(I_{\tilde a},\bW_{\tilde a})$. The inclusion $\Aut(m)\subset\bT(I_{\tilde a},\bW_{\tilde a})$, expected by Ngô after \cite[Corollary 4.11.3]{ngo_lemme_2010}, therefore holds for elements of finite order.
\end{rmk}

\subsection{Transfer of stability}\label{ssec_co_convexes_tordus}

We shall show that the objects of an elliptic sector are $\xi$-stable on the side of $G$ exactly when their ordinary images on the side of $H_\cE/Z(H_\cE)$ are stable for the projected parameter. The point is to compare in $X_*(S)_\bR$ the degrees of parabolic reductions arising from the same reduction over the regular open subset.

We work in the setting of \S\ref{sssec_co_levi_secteur} and set $S=A_M=A_{M_\cE}$. For $\lambda\in X_*(S)$, we denote by $P_\lambda$ and $P_{\cE,\lambda}$ the parabolic subgroups of $G$ and of $H_\cE$ defined by $\lambda$. They descend from the split fibres since both monodromy actions fix $S$.

For a semi-standard Levi subgroup $L$, we have $L=\Cent_G(A_L)$, and the semi-standard parabolic subgroups with Levi factor $L$ correspond to the chambers of the relative roots in $X_*(A_L)_\bR$. If $L\supset M$, then $A_L\subset S$. Thus every semi-standard parabolic subgroup containing $M$ is of the form $P_\lambda$. The same holds for $H_\cE$.

For $B=K$ or $D_\cE$, we denote by $P_B(\lambda)$ the subgroup of those $g\in B$ for which $\lim_{t\to0}\lambda(t)g\lambda(t)^{-1}$ exists. This limit defines the retraction onto $\Cent_B(\lambda)$, and we have $P_{D_\cE}(\lambda)=D_\cE\cap P_K(\lambda)$.

We write $\cX_*(L)=\Hom(X^*(L)_X,\Z)$ for every Levi subgroup $L$.

\begin{lem}\label{lem_co_comparaison}
\begin{enumerate}
\item The map $r:\cP_G(M)\to\cP_{H_\cE}(M_\cE)$, $P_\lambda\mapsto P_{\cE,\lambda}$, is well defined and surjective, and sends the chamber of $P$ to the unique chamber of $\Phi(H_\cE,S)$ containing it;
\item for $\chi\in X^*(M)_X=X^*(\bM)^\Gamma$, the map $\tilde\chi:\bM\rtimes\Gamma\to\bG_m$, $(m,\sigma)\mapsto\chi(m)$, is a character; restriction $\chi\mapsto\tilde\chi|_{\bM_\cE}$ induces an injection with finite cokernel $X^*(M)_X\hookrightarrow X^*(M_\cE)_X$, whence an inclusion of finite index $\iota:\cX_*(M_\cE)\hookrightarrow\cX_*(M)$, equal to the identity on $X_*(S)_\bR$;
\item let $L_\cE\supset M_\cE$ be a semi-standard Levi subgroup of $H_\cE$; set $S'=A_{L_\cE}$ and $L=\Cent_G(S')$. Then $S'\subset S$, $L\supset M$ and $A_L=S'$; the group $\Cent_{D_\cE}(S')$ contains $C_\cE$, and its neutral component is the fibre $\mathbf L_\cE$ of $L_\cE$. In particular $\fa_L=\fa_{L_\cE}$; for $L_\cE=M_\cE$, we have $L=M$ and $\fa_M=\fa_{M_\cE}=X_*(S)_\bR$. Finally, there is an inclusion of finite index $\iota_L:\cX_*(L_\cE)\hookrightarrow\cX_*(L)$.
\end{enumerate}
\end{lem}
\begin{proof}
(1) For $\lambda\in X_*(S)$ outside the walls of $\Phi(G,S)$, we have $P_\lambda\in\cP_G(M)$; since the walls of $\Phi(H_\cE,S)\subset\Phi(G,S)$ are walls of $G$, the parabolic subgroup $P_{\cE,\lambda}$, with Levi factor $\Cent_{H_\cE}(\lambda)=M_\cE$, depends only on the chamber of $\Phi(H_\cE,S)$ containing that of $P_\lambda$. Surjectivity comes from the fact that an open chamber is not covered by finitely many walls.

(2) By descent, the global characters of a Levi subgroup $L$ are the characters of its marked fibre that are invariant under the monodromy. Their restriction to $A_L$ is an isomorphism over $\bQ$, by the isogeny from the neutral centre to the abelianization and the duality between invariants and coinvariants over $\bQ$. Restriction is therefore injective with finite cokernel and identifies $\fa_L$ with $X_*(A_L)_\bR$.

Since $\chi$ is $\Gamma$-invariant, $\tilde\chi$ is a homomorphism. Its restriction to $\bM_\cE$ is invariant under conjugation by $C_\cE\subset\bM\rtimes\Gamma$, that is, by $\mathbf o_H(\Gamma_\cE)$ (Lemma \ref{lem_co_epinglage_levi}): it belongs to $X^*(\bM_\cE)^{\Gamma_\cE}=X^*(M_\cE)_X$. Both groups inject with finite cokernel into $X^*(S)$ by restriction, compatibly. The assertion follows.

(3) We have $S'=A_{L_\cE}\subset A_{M_\cE}=S$, hence $S'\subset\bT^\Gamma$, and $L_\cE=\Cent_{H_\cE}(S')$. Since $S'$ is a split subtorus of $T$, its centralizer $L$ is a semi-standard Levi subgroup containing $\Cent_G(S)=M$, and $S'\subset A_L$. The group $C'=\Cent_{D_\cE}(S')$ contains $C_\cE$, hence $\widetilde\Gamma_\cE$, and $C'^0=\Cent_{\bH_\kappa}(S')=\mathbf L_\cE$; as for $D_\cE$, we deduce $A(C')=A_{L_\cE}=S'$. The torus $A_L\subset\bT^\Gamma$ is central in $\mathbf L\rtimes\Gamma=\Cent_K(S')\supset C'$ and contained in $\bT\subset C'^0$; it is therefore contained in $A(C')=S'$. Finally, $\fa_L=X_*(S')_\bR=\fa_{L_\cE}$, and the argument of (2), applied to $C'$, provides $\iota_L$.
\end{proof}

\subsubsection{Parabolic reductions}
We write $\fa_{T_\cE}=(X_*(\bT)_\bR)^{\mathbf o_H(\Gamma_\cE)}$. The form $b$ of \S\ref{ssec_co_convexes} is invariant under $W_\cE$.

An $H_\cE$-Higgs bundle twisted by $\beta_\cE$ is a pair $m_\cE=(F,\theta)$, where $F$ is a $K_\kappa$-torsor lifting $\rho_\kappa$ and $\theta$ an equivariant section of $\mathfrak h_D$ \cite[Proposition 2.19]{groechenig_twisted_2026}; the component $Y$ reduces $F$ to a $D_\cE$-torsor $F_Y$ (\S\ref{ssec_co_donnees}).

\medskip

Over the regular semisimple locus, the torus $S$ provides a reduction of the twisted Higgs bundle, from which we deduce, by extension of structure group, a reduction of the transferred bundle.

\begin{lem}\label{lem_co_reduction_generique}
Let $m_\cE=(F,\theta)$ lie above $\tilde a_H$, let $m_G=\mu_\cE(m_\cE)$, and let $E=F_Y\times^{D_\cE}K$ be the $K$-torsor underlying $m_G$ \cite[Construction 2.21]{groechenig_twisted_2026}. We denote by $U\subset X$ the regular semisimple locus of $a$.
\begin{enumerate}
\item The connected centralizer $I_U=\Cent_{\Aut(F_Y)}(\theta)^0$ is a torus, and the marking defines a canonical embedding $j_S:S_U\hookrightarrow I_U$.
\item The embedding $j_S$ defines a reduction $F_{C,U}$ of $F_Y|_U$ to $C_\cE$ for which $\theta|_U$ takes values in the Lie algebra associated with $\bM_\cE$.
\item The extension of structure group $F_{C,U}\times^{C_\cE}(\bM\rtimes\Gamma)$ is a reduction of $E|_U$ to $\Cent_K(S)=\bM\rtimes\Gamma$.
\end{enumerate}
\end{lem}
\begin{proof}
Over $U$, the connected centralizer $I_U$ is a torus, trivialized on the pointed component of the cameral cover. The monodromy fixes $S$ by Proposition~\ref{prop_co_monodromie}, so that the inclusion $S\subset\bT$ descends to $j_S$.

We take for $F_{C,U}$ the transporter in $F_Y|_U$ from the inclusion $S\hookrightarrow D_\cE$ to $j_S$. The cameral trivializations give étale-local sections of this transporter, which is therefore a torsor under $C_\cE=\Cent_{D_\cE}(S)$. It contains the trivializations marked at $\infty$. Since $\theta|_U$ centralizes $j_S$, the Higgs field reduces to the Lie algebra of $\bM_\cE$.

The inclusion $C_\cE\subset\bM\rtimes\Gamma$ gives the asserted reduction, since the extension of $F_{C,U}$ to $K$ gives back $E|_U$.
\end{proof}

\begin{rmk}\label{rmk_co_reduction_generique}
The torus $S$ is contained in $H^0(X,J^\flat_a)=\bT^{\bW_{\tilde a}}$, but not in general in $H^0(X,J_a)$: the components of the normalization of the cameral curve are glued at the points where roots outside $M$ vanish, and the constant sections of $S$ do not extend there. The reduction $F_{C,U}$ therefore does not extend to $X$ in general. The discrepancy between $F_{C,U}$ and the global parabolic reductions of the following Proposition is precisely what carries the weights.
\end{rmk}

\begin{prop}[Parabolic reductions]\label{prop_co_reductions}
Let $m_\cE$ and $m_G$ be as in Lemma~\ref{lem_co_reduction_generique}, and let $\lambda\in X_*(S)$. The reduction $F_{C,U}$ induces over $U$ a reduction to $P_{D_\cE}(\lambda)$, which extends uniquely to $X$. We denote this extension by $F_\lambda$. It is compatible with $\theta$, in position $e$ at $\infty$, and depends only on $P_{\cE,\lambda}$.

The extension of $F_\lambda$ to $P_K(\lambda)$ gives the $(e,P_\lambda)$-reduction of $m_G$. Its quotient by $Z(\bH_\kappa)$ gives the reduction in position $e$ of the ordinary image $\overline m_\cE$ to the image of $P_{\cE,\lambda}$ in $H_\cE/Z(H_\cE)$.
\end{prop}

\begin{proof}
The group $C_\cE$ centralizes $\lambda$ and meets every component of $D_\cE$. We therefore have
\[
P_{D_\cE}(\lambda)=P_{\bH_\kappa}(\lambda)C_\cE,
\qquad
D_\cE/P_{D_\cE}(\lambda)\simeq\bH_\kappa/P_{\bH_\kappa}(\lambda).
\]
The first equality gives the reduction over $U$ and shows that it depends only on $P_{\cE,\lambda}$. The second gives the properness of the flag bundle $F_Y/P_{D_\cE}(\lambda)$, whence the unique extension to $X$. Compatibility with $\theta$ is a closed condition, satisfied on $U$. The position at $\infty$ is $e$ since $F_{C,U}$ contains the marked trivializations.

Extension to $P_K(\lambda)$ and the quotient by $Z(\bH_\kappa)$ preserve this compatibility and the position at $\infty$. By uniqueness, we obtain the reductions in position $e$ of $m_G$ and of $\overline m_\cE$.
\end{proof}

Let $L_\cE\supset M_\cE$ be the Levi factor of $P_{\cE,\lambda}$, and assume that $P_\lambda$ has Levi factor $L=\Cent_G(A_{L_\cE})$. We identify $\fa_L$ and $\fa_{L_\cE}$ by Lemma~\ref{lem_co_comparaison}. To compare the degrees, take a global character of $L_\cE/Z(H_\cE)$. Some power of this character lifts to $L$. The line bundles associated with the two reductions for these characters have the same pullback to $Y$, where they both come from the $P_{\bH_\kappa}(\lambda)$-torsor $F_\lambda\to Y$. Their degrees on $X$ therefore coincide. Dividing by the chosen exponent, we obtain
\begin{equation}\label{eq_co_degres}
\deg_X(\overline m_{\cE,P_{\cE,\lambda}})
=
\operatorname{pr}\bigl(\deg_X(m_{G,P_\lambda})\bigr)
\quad\text{in }\fa_{L_\cE}/\fa_{H_\cE}.
\end{equation}
If $\cE$ is elliptic, the degrees coincide in $\fa_{L_\cE}=\fa_L$, and their common value lies in $\cX_*(L)$.

\subsubsection{Comparison of convex sets}

For $\xi'\in\fa_{T_\cE}$, we say that $m_\cE$ is $\xi'$-stable (resp. semistable) if $\overline m_\cE$ is so for the image of $\xi'$ modulo $\fa_{H_\cE}$. The stable locus $\cM^{\xi'}_\cE$ is thus the preimage of an open substack of the ordinary Hitchin stack. We denote by $\mathscr C_{m_\cE}$ and $\overline{\mathscr C}_{m_\cE}$ the preimages in $\fa_{T_\cE}$ of the strict and closed convex sets of $\overline m_\cE$. With
\[
K_{m_\cE}=\mathrm{conv}\{-\deg_X(\overline m_{\cE,P_\cE}):P_\cE\in\cP_{H_\cE}(M_\cE)\},
\]
viewed in the orthogonal complement of $\fa_{H_\cE}$ in $\fa_{M_\cE}$, the formula of \S\ref{ssec_co_convexes}, applied to the quotient by the centre, gives
\[
\overline{\mathscr C}_{m_\cE}=K_{m_\cE}+\fa_{T_\cE}^{M_\cE}+\fa_{H_\cE}.
\]
The comparison of degrees \eqref{eq_co_degres}, applied to cocharacters in the chambers of $G$ with Levi factor $M$, together with the surjectivity of $r$ (Lemma \ref{lem_co_comparaison} (1)), identifies $K_{m_\cE}$ with the image of $K_{m_G}$ in $\fa_M/\fa_{H_\cE}$.

\begin{cor}\label{cor_co_ell_convexes}
If $\cE$ is elliptic, then $\overline{\mathscr C}_{m_G}=K+\fa_T^M$ and $\overline{\mathscr C}_{m_\cE}=K+\fa_{T_\cE}^{M_\cE}$, where $K=K_{m_G}=K_{m_\cE}$ in $\fa_M=\fa_{M_\cE}$.
\end{cor}

\subsubsection{Stability criterion}
\begin{dfn}\label{dfn_co_xiE}
For $\xi\in\fa_T$, we set $\xi_\cE=\frac1{|\Gamma_\cE|}\sum_{\pi\in\Gamma_\cE}\mathbf o_H(\pi)\cdot\xi\in\fa_{T_\cE}$. Since $b$ is invariant under $\mathbf o_H(\Gamma_\cE)$, this average is a self-adjoint projector with image $\fa_{T_\cE}$: the vector $\xi_\cE$ is the orthogonal projection of $\xi$ to $\fa_{T_\cE}$. In particular, $\xi$ and $\xi_\cE$ have the same projection to every subspace of $\fa_T\cap\fa_{T_\cE}$.
\end{dfn}

\begin{prop}\label{prop_co_stabilite}
Let $\tilde a_H$ be such that $\tilde a=\widetilde\nu_\cE(\tilde a_H)\in\A_{M-\elliptique}$, let $m_\cE$ lie above $\tilde a_H$, let $m_G=\mu_\cE(m_\cE)$, and let $\xi$ be in general position.
\begin{enumerate}
\item If $\cE$ is not elliptic, then $\mathscr C_{m_G}=\emptyset$ and $\xi\notin\overline{\mathscr C}_{m_G}$; in particular, $m_G$ is not $\xi$-stable.
\item If $\cE$ is elliptic, $m_\cE$ is $\xi_\cE$-stable if and only if $m_G$ is $\xi$-stable.
\end{enumerate}
\end{prop}
\begin{proof}
(1) The torus $A=A_{H_\cE}=A(D_\cE)$ (\S\ref{ssec_co_levi_nc}) is central in $D_\cE$, hence fixed by $W_\cE\supset\bW_{\tilde a_H}$, and $A\subset S_{\tilde a}=A_M\subset\bT^\Gamma$. Since $\fa_{H_\cE}\neq0$ (Definition \ref{dfn_co_elliptique}), we choose $\lambda\in X_*(A)\smallsetminus\{0\}$; the parabolic subgroups $Q=P(\lambda)$ and $\overline Q=P(-\lambda)$ are semi-standard, proper and opposite, with Levi factor $L=\Cent_G(\lambda)$, whose fibre is $\mathbf L\supset\bH_\kappa$.

Since $\lambda$ is central in $D_\cE$, we have $D_\cE\subset\Cent_K(\lambda)=\mathbf L\rtimes\Gamma$; the bundle $F_Y\times^{D_\cE}(\mathbf L\rtimes\Gamma)$ is an $(e,L)$-reduction $m_L$ of $m_G$ \cite[Construction 2.21]{groechenig_twisted_2026}, whence reductions $m_Q$ and $m_{\overline Q}$ of the same degree $y=\deg_X(m_L)$.

In $\fa_L^G$, the open cones issued from $-y$ for $Q$ and $\overline Q$ are opposite: $\mathscr C_{m_G}\subset\mathscr C_{m_Q}\cap\mathscr C_{m_{\overline Q}}=\emptyset$, and their closures meet only at $-y$, the simple coroots being linearly independent. If $\xi\in\overline{\mathscr C}_{m_G}$, its projection to $\fa_L^G$ would be that of $-y\in\cX_*(L)$, which general position forbids \cite[Definition 5.11]{halleck-dube_weighted_2026}.

(2) By Corollary \ref{cor_co_ell_convexes}, the two closed convex sets are the preimages of the same convex set $K$ under the projections to $\fa_M^G=\fa_{M_\cE}^{H_\cE}$. These linear projections are open and surjective, so the strict convex sets are the preimages of the interior of $K$. Finally, $\xi$ and $\xi_\cE$ have the same projection to this space (Definition \ref{dfn_co_xiE}).
\end{proof}

\subsubsection{General position of the projected parameter}

\begin{prop}[General position]\label{prop_co_position_generale}
Assume $\cE$ elliptic and $\xi$ in general position for $G$. After perturbing $\xi_\cE$, we may assume it is in general position for $H_\cE$, without changing the $\xi_\cE$-stability of the points above those $\tilde a_H$ whose image is $M$-elliptic for a standard Levi subgroup $M$. The stack $\sfM^{\xi_\cE}_\cE$ is then Deligne--Mumford.
\end{prop}
\begin{proof}
Let $M$ and $\tilde a_H$ be as in the statement, so that we are in the situation of \S\ref{ssec_co_levi_nc}, and let $L_\cE\supset M_\cE$ be a proper semi-standard Levi subgroup of $H_\cE$. By Lemma \ref{lem_co_comparaison} (3), $\fa_{L_\cE}=\fa_L$ with $L=\Cent_G(A_{L_\cE})$, and $\fa_{H_\cE}=\fa_G=0$ by ellipticity, whence $\fa_{L_\cE}^{H_\cE}=\fa_L^G$. Since $L_\cE$ is proper, $\fa_{L_\cE}\neq0$, so $L$ is a proper Levi subgroup of $G$. Denoting by $q_{L_\cE}$ and $q_L$ the projections to this space, we have $q_{L_\cE}(\xi_\cE)=q_L(\xi)$ (Definition \ref{dfn_co_xiE}).

When a parameter $\zeta$ lies on the boundary of such a convex set, one of the inequalities for a proper parabolic subgroup containing $M_\cE$ becomes an equality. This parabolic subgroup may be taken maximal, with Levi factor $L_\cE$, and the projection $q_{L_\cE}(\zeta)$ to $\fa_{L_\cE}$ is then the negative of the degree of the corresponding reduction \cite[Remark 5.12]{halleck-dube_weighted_2026}. Since $\cE$ is elliptic, the comparison of degrees \eqref{eq_co_degres} places it in $\cX_*(L)$ for $L=\Cent_G(A_{L_\cE})$. Thus all the boundaries under consideration are contained in the union
\[
\mathcal W'=\bigcup_{L_\cE}q_{L_\cE}^{-1}\bigl(\cX_*(L)\bigr),
\]
where $L_\cE$ runs over the proper semi-standard Levi subgroups containing one of the $M_\cE$ involved. This union is closed, since there are only finitely many Levi subgroups. Since $q_{L_\cE}(\xi_\cE)=q_L(\xi)$, general position of $\xi$ gives $\xi_\cE\notin\mathcal W'$. We choose a parameter in general position for $H_\cE$ in a ball centred at $\xi_\cE$ avoiding $\mathcal W'$. The segment joining the two parameters meets no boundary, so the stability conditions coincide.
\end{proof}

\subsection{Decomposition over the truncated fibre}\label{sec_co_hitchin}

\begin{lem}\label{lem_co_centres}
The inclusion $Z_\bG\hookrightarrow Z_{\bH_\kappa}$ descends to $Z(G)\hookrightarrow Z(H_\cE)$.
\end{lem}
\begin{proof}
Conjugation by a pinned representative acts on $Z_\bG$ through its projection to $\Gamma$, and on $Z_{\bH_\kappa}$ through $\mathbf o_H$. The inclusion is therefore equivariant \cite[Construction 2.28]{groechenig_twisted_2026}.
\end{proof}

\begin{convention}\label{conv_co_rigidification}
The centre $Z(X,G)$ acts by automorphisms on every point of $\cM_G$ and, via $Z(X,G)\subset Z(X,H_\cE)$ (Lemma \ref{lem_co_centres}), of $\cM_\cE$ \cite[Construction 2.28]{groechenig_twisted_2026}. The morphism $\widetilde\mu_\cE$ is equivariant and induces $\bar\mu_\cE:\sfM_\cE\to I_\hmu\sfM_G$ between rigidifications (\S\ref{sssec_rigidification}).

By Lemma \ref{lem_racines} (3), $Z(X,G)$ is finite of order prime to $p$. If $\cE$ is elliptic, then $Z(X,H_\cE)^0=Z(X,G)^0=1$ (Definition \ref{dfn_co_elliptique}); the stack $\sfM^{\xi_\cE}_\cE$ therefore has as generic stabilizer the finite group $Z(X,H_\cE)/Z(X,G)$, of order $|Z_{\bH_\kappa}^{\Gamma_\cE}|/|Z_\bG^\Gamma|$. Rigidifying it in turn does not change the stacky count: for the finite étale central quotient $K_0=Z(X,H_\cE)/Z(X,G)$, we have $\#BK_0(k)=|H^1(k,K_0)|/|K_0(k)|=1$.
\end{convention}

\begin{rmk}[Change of type by the centre]\label{rmk_co_kappa_centre}
For $\lambda\in\Hom(\hmu,Z(X,G))$, we have $H_{\lambda\kappa}=\bH_\kappa$, and $\lambda\cdot\cE=(\lambda\kappa,\rho_\kappa,f_\cE)$ is a pointed datum with $H_{\lambda\cdot\cE}=H_\cE$ and $\cM_{\lambda\cdot\cE}=\cM_\cE$; this action is free \cite[Construction 5.20 and Remark 5.22]{groechenig_geometric_2020}. Since $\mu_{\lambda\cdot\cE}(m)=(x_m,\lambda\gamma_m)$, the morphisms $\bar\mu_\cE$ and $\bar\mu_{\lambda\cdot\cE}$ have the same image: the twisted inertia of the rigidification decomposes according to the orbits of pointed data. The type of one of its points is an element of $\Hom(\hmu,\bT/Z(X,G))$.
\end{rmk}

We use the Picard stack $\sfP_G^1$, the rigidification of the degree-zero substack $\cP^1_G\subset\cP_G$ of \cite[Definition 12.13]{halleck-dube_weighted_2026}, and likewise for $H_\cE$.

\begin{thm}\label{thm_co_decomposition}
Let $\xi$ be in general position, $M$ standard, $\tilde a\in\A_{M-\elliptique}(k)$ and let $\bar\kappa\in\Hom(\hmu,\bT^{\bW_{\tilde a}}/Z(X,G))$.
\begin{enumerate}
\item There is at most one orbit under $\Hom(\hmu,Z(X,G))$ of pairs $(\cE,\tilde a_H)$ with type lifting $\bar\kappa$ and $\widetilde\nu_\cE(\tilde a_H)=\tilde a$. If there is none, or if $\cE$ is not elliptic, then $(I_\hmu\sfM^\xi_{G,\tilde a})_{\bar\kappa}=\emptyset$.
\item Otherwise, for every representative $\cE$, the datum $\cE$ and the point $\tilde a_H$ are defined over $k$, and $\bar\mu_\cE$ induces an isomorphism of $k$-stacks
\[\sfM^{\xi_\cE}_{\cE,\tilde a_H}\xrightarrow{\ \sim\ }(I_\hmu\sfM^\xi_{G,\tilde a})_{\bar\kappa},\]
equivariant for $\sfP_{G,a}^1$, which acts on the source through $\sfP_{G,a}^1\to\sfP_{H_\cE,a_H}^1$.
\item For every $\sfP_{G,a}^1$-torsor $\tau$ over $k$, the isomorphism (2) induces an equivalence between the twists by $\tau$ and by its image in $\sfP_{H_\cE,a_H}^1$.
\end{enumerate}
\end{thm}
\begin{proof}
Choose a lift $\kappa$ of $\bar\kappa$, defined over $k$ (Lemma \ref{lem_co_type}). Since $\cM^\xi_G\subset\cM_G$ is open, $I_\hmu\cM^\xi_G=I_\hmu\cM_G\times_{\cM_G}\cM^\xi_G$. By Theorem \ref{prop_co_GLWZ} and Lemma \ref{lem_co_unicite}, $(I_\hmu\cM^\xi_{G,\tilde a})_\kappa$ therefore consists of the points of $\cM_{\cE,\tilde a_H}$ with stable image, for the unique pair $(\cE,\tilde a_H)$, if any. The point $\tilde a_H$ is then $M_\cE$-elliptic (Corollary \ref{cor_co_compatible_H}), and Proposition \ref{prop_co_stabilite} identifies these points with $\cM^{\xi_\cE}_{\cE,\tilde a_H}$ if $\cE$ is elliptic, and with $\emptyset$ otherwise.

\emph{Rationality.} Frobenius fixes the class of $(\cE,\tilde a_H)$ by uniqueness. Since $\infty\in X(k)$ splits $\pi_1(X,\infty)\to\Gal(\bar k/k)$, the pointed torsor $\rho_\kappa$ descends to $k$ together with its point; $\widetilde\nu_\cE$ is then a closed immersion defined over $k$ (Lemma \ref{lem_co_nu}), so that $\tilde a_H$ is rational.

\emph{Rigidification.} Stability is insensitive to $Z(X,G)$, and passing to the inertia of the rigidification identifies the sectors whose types differ by $\Hom(\hmu,Z(X,G))$ \cite[Corollary 2.29]{groechenig_twisted_2026} (Remark \ref{rmk_co_kappa_centre}). Equivariance follows from \emph{loc.~cit.}, and (3) from (2).
\end{proof}

For the untwisting, we isolate the case where the type is central in the ambient Levi subgroup.

\begin{lem}[Central case]\label{lem_co_neutralite}
Assume moreover that $\cE$ has type $\kappa$ with $\kappa(\hmu)\subset Z_\bM$.
\begin{enumerate}
\item We have $\bM\subset\bH_\kappa$, $\bM_\cE=\bM$ and $C_\cE=\bM\rtimes\Gamma$ in $K$. The morphism $\mathbf o_G$ induces $\Gamma_\cE\simeq\Gamma$, we have $Y\simeq X'$, and $\iota:\cX_*(M_\cE)\to\cX_*(M)$ is an isomorphism.
\item For $\pi\in\Gamma_\cE$, we can write $s(\pi)=(t_\pi,\mathbf o_G(\pi))$ with $t_\pi\in Z_\bM$. In particular $\widetilde\Gamma_\cE\subset Z_\bM\rtimes\Gamma$, $\mathbf o_H(\pi)|_\bM=\mathbf o_G(\pi)|_\bM$, and $M_\cE\simeq M$.
\item The image of $\beta_\cE\in H^2(X,Z(H_\cE))$ in $H^2(X,Z(M_\cE))$ vanishes.
\end{enumerate}
\end{lem}
\begin{proof}
(1) Since $\kappa(\hmu)\subset Z_\bM$, the connected group $\bM$ centralizes $\kappa$, hence $\bM\subset\bH_\kappa$ and $\bM_\cE=\bM\cap\bH_\kappa=\bM$. Thus $C_\cE^0=\bM$, and $\pi_0(C_\cE)$ injects into $(\bM\rtimes\Gamma)/\bM=\Gamma$; the composite $\Gamma_\cE\simeq\pi_0(C_\cE)\to\Gamma$ (Proposition \ref{prop_co_levi_non_connexe}) is $\mathbf o_G$, which is surjective by \S\ref{ssec_co_donnees}. It is therefore an isomorphism, and $C_\cE=\bM\rtimes\Gamma$. The covering $Y\to X'$ then has degree one. Finally, $\Gamma_\cE$ acts on $X^*(\bM_\cE)=X^*(\bM)$ by conjugation in $\bM\rtimes\Gamma$, that is, through $\mathbf o_G$, and
\[X^*(M_\cE)_X=X^*(\bM)^{\Gamma_\cE}=X^*(\bM)^\Gamma=X^*(M)_X\,;\]
$\iota$ is therefore an isomorphism (Lemma \ref{lem_co_comparaison} (2)).

(2) By Lemma \ref{lem_co_epinglage_levi} and (1), $s(\pi)\in\bM\rtimes\Gamma$; write $s(\pi)=(m,\sigma)$, with $\sigma=\mathbf o_G(\pi)$. Since $\bM$ is a standard Levi subgroup of $\bH_\kappa$ (Lemma \ref{lem_co_epinglage_levi}), $\Delta_M$ consists of simple roots of $\bH_\kappa$, whose pinning vectors are those of $\bG$ (Convention \ref{conv_co_epinglage}); $\sigma$ and $s(\pi)$ preserve these data. Hence $\mathrm{Ad}(m)$ preserves $\bT$, $\bB\cap\bM$ and the pinning vectors $X_\beta$, $\beta\in\Delta_M$: we have $m\in\bT$ and $\beta(m)=1$ for $\beta\in\Delta_M$, whence $m\in Z_\bM$ (Lemma \ref{lem_racines} (1)). We set $t_\pi=m$; then $\mathbf o_H(\pi)|_\bM=\mathrm{Ad}(t_\pi)\circ\sigma|_\bM=\sigma|_\bM$.

(3) The gerbe $\beta_\cE$ is the gerbe of lifts of $Y$ to $\widetilde\Gamma_\cE$ (Definition \ref{dfn_co_beta}). By (2), applied to points with values in any $k$-algebra, there is a closed immersion $\widetilde\Gamma_\cE\hookrightarrow Z_\bM\rtimes\Gamma$, equal to $Z_{\bH_\kappa}\subset Z_\bM$ on the kernel. The image of $\beta_\cE$ is therefore the gerbe of lifts of $Y$ to $Z_\bM\rtimes\Gamma$, neutralized over $k$ by the splitting $\sigma\mapsto(1,\sigma)$.
\end{proof}

\section{Geometric stabilization}\label{sec_stabilisation}
We rewrite the identity of Corollary \ref{cor_hitchin_pondere_Sigma} using the decomposition of the twisted inertia established in Theorem \ref{thm_co_decomposition}. Extracting the Fourier coefficients determines which counts must be compared with those of the untwisted Hitchin fibres.

\subsection{Coarse twists and inertia characters}\label{ssec_torsion}
Fix $a\in\A_{M-\elliptique}(k)$ and a semi-standard Levi subgroup $M$. The following definitions and constructions also hold for $\hG$.

\subsubsection{The groups \texorpdfstring{$\Sigma_a$}{Sigma\_a} and \texorpdfstring{$\Sigma_a^\square$}{Sigma\_a square}}
The relevant twists come from the lattice $\bbX_*(\bT\cap M_\der)=X^*(\widehat\bT/Z^0_\hM)\subset\bbX^1_{*,M}$; this identity is geometric and involves $Z^0_\hM$, not $(Z^0_\hM)^\Gamma$. Their action on the cohomology of the fibres above $a$ factors through the finite group
\[\Sigma_a^G=\mathrm{im}\big(\bbX_*(\bT\cap M_\der)_{W_a}\to(\bbX_*)_{W_a}\big),\qquad(\Sigma_a^G)^\vee=\widehat\bT^{W_a}/(Z^0_\hM)^\Gamma\]
\cite[Definition 12.28 and Proposition 12.29]{halleck-dube_weighted_2026}. The map $\Sigma_a^G\to\pi_0(\sfP_{G,a}^1)$ is not injective in general. We set
\[\Sigma_a^{G,\square}=\{t\in\Sigma_a^G:\ \zeta(\cT_t)=0\},\qquad(\Sigma_a^{G,\square})^\vee=\widehat\bT^{W_a}/Z^\Gamma_\hM,\]
so that $|\Sigma_a^G/\Sigma_a^{G,\square}|=|Z^\Gamma_\hM/(Z^0_\hM)^\Gamma|$ (Lemma \ref{lem_carre_AJ}, Lemma \ref{lem_racines} (4) and \cite[Proposition 12.29]{halleck-dube_weighted_2026}). On the $\hG$ side, $(\Sigma_a^\hG)^\vee=\bT^{W_a}/(Z^0_M)^\Gamma$ and $(\Sigma_a^{\hG,\square})^\vee=\bT^{W_a}/Z^\Gamma_M$.

By Lemma \ref{lem_carre_AJ} and henselian cohomology (Lemma \ref{lem_invariance_hensel}), for $t\in\Sigma_a^G$, the condition $t\in\Sigma_a^{G,\square}$ is equivalent to the torsor reducing to $\sfP_{G,a}^\square$. If $t\notin \Sigma_a^{G,\square}$, then $\sfM^{\xi,t}_{G,a}(k)=\emptyset$ (Proposition \ref{prop_twists_feuilles_ref} (2)); if $t\in \Sigma_a^{G,\square}$, the torsor $\cT_t$ comes from a $\sfP_{G,U_a}^{1,\square}$-torsor, still denoted $\cT_t$ (Lemma \ref{lem_invariance_hensel}). Likewise for $\cS_s$, $s\in \Sigma_a^{\hG,\square}$.

\subsubsection{Inertia characters}\label{sssec_caracteres_inertie}
For $s\in\Sigma_a^\hG$ and $y\in[I_\hmu\sfM^{\xi,t}_{G,a}(k)]$, we set $\gamma'_s(y)=m_\hG\,\langle\kappa_y,s\rangle$ if $s\in\Sigma_a^{\hG,\square}$, and $\gamma'_s(y)=0$ otherwise; the type $\kappa_y$ and the root of unity $\langle\kappa_y,s\rangle$, defined only for $s\in\Sigma_a^{\hG,\square}$, are those of \S\ref{sssec_infini}. We define likewise $\gamma'_t=m_G\langle\kappa,t\rangle$ on the square and $0$ outside the square on the twisted inertia of the fibres $\sfM^{\hxi,s}_{\hG,a}$.

\subsubsection{The counting identity}\label{sssec_comptage_Sigma}
\begin{cor}\label{cor_hitchin_pondere_Sigma}
For all $t\in\Sigma_a^G$ and $s\in\Sigma_a^\hG$, we have
\[\sum_{y\in[I_{\hmu}\sfM^{\xi,t}_{G,a}(k)]}\frac{\gamma'_s(y)\,q^{-w(y)}}{|\Aut(y)|}
=\sum_{z\in[I_{\hmu}\sfM^{\hxi,s}_{\hG,a}(k)]}\frac{\gamma'_{-t}(z)\,q^{-w(z)}}{|\Aut(z)|}\,.\]
\end{cor}
\begin{proof}
If $t\notin \Sigma_a^{G,\square}$, the fibre on the left has no rational point, and $\gamma'_{-t}=0$; both sides vanish. Likewise if $s\notin \Sigma_a^{\hG,\square}$. Otherwise, we multiply the identity of Theorem \ref{thm_hitchin_pondere} by $m_Gm_\hG$. The sign of $-t$ comes from Lemma~\ref{lem_Lk}.
\end{proof}

\subsection{Decomposition of the count}\label{ssec_decomposition}

\subsubsection{Sectors of the twisted inertia and weights}
Fix $a\in\A_{M-\elliptique}(k)$. For a coendoscopic datum $\cE$, $\xi_\cE$ denotes the projection of Definition \ref{dfn_co_xiE}, perturbed by Proposition \ref{prop_co_position_generale}.

Denote by $\mathscr E_G(a)$ the set of isomorphism classes of elliptic pointed coendoscopic pairs $(\cE,a_H)$ above $a$, and by $\mathscr E_\hG(a)$ the analogous set on the dual side. For such a pair, denote by $\kappa_\cE$ its rigidified type and by $t_\cE$ the image of the twist $t$ in the Picard stack of $H_\cE$. By Theorem \ref{thm_co_decomposition}, the sector of type $\kappa_\cE$ of the fibre twisted by $t$ is identified with $\sfM^{\xi_\cE,t_\cE}_{\cE,a_H}$.

We write $d_G=\dim \sfM_G, d_{H_\cE}=\dim \sfM_{H_\cE}$.

\begin{prop}\label{prop_co_poids_constant}
Let $y=(x_0,\alpha)\in I_\hmu\sfM^\xi_G(\bar k)$ be of type $\kappa$. Then
\[
w(y)=d_G-\tfrac12\,|\Phi^G\smallsetminus\Phi_\kappa|\deg D .
\]
In particular $w(x_0,\alpha)=w(x_0,\alpha^{-1})$, and if $\kappa$ is the type of an elliptic pointed coendoscopic datum $\cE$, we have $w(y)=\cF(\cE)=\frac12(d_G+d_{H_\cE})$.
\end{prop}

\begin{proof}
Let $(E,\theta)$ be a lift of $x_0$ to $\cM^\xi_G$. Since $\cM^\xi_G\to\sfM^\xi_G$ is étale, its tangent space $T_{x_0}\sfM^\xi_G$ has dimension $d_G$ and equals

\[T = \mathbb H^1(C), \qquad C= [\mathrm{ad}\,E\to\mathrm{ad}\,E\otimes D].\]

The centre acts trivially on $\mathrm{ad}\,E$; $\alpha$ therefore defines an action of $\hmu$ on $C$, which factors through some $\mu_r$ with $p\nmid r$. We obtain $C=\bigoplus_\chi C_\chi$, with $C_\chi=[\mathfrak g_\chi\to\mathfrak g_\chi\otimes D]$, and we set $T_\chi=\mathbb H^1(C_\chi)$.

Since $X$ is connected, the rank of $\mathfrak g_\chi$ can be read at $\infty$. At this point, the action goes through $\kappa$ and $\theta_\infty=t_\infty$ is regular semisimple. For $\chi\neq1$, we have $\mathfrak g_{\chi,\infty}=\bigoplus_{\beta\circ\kappa=\chi}\mathfrak g_\beta$, and $\mathrm{ad}\,\theta_\infty$ is invertible on it. The determinant of $\mathrm{ad}\,\theta|_{\mathfrak g_\chi}$ is therefore a nonzero section of $D^{\otimes n_\chi}$, with $n_\chi=|\{\beta\mid\beta\circ\kappa=\chi\}|$. Thus $C_\chi$ is quasi-isomorphic to a torsion sheaf of length $n_\chi\deg D$ placed in degree $1$, and $\dim T_\chi=n_\chi\deg D$.

By \cite[Definition 2.20]{groechenig_geometric_2020}, $w(y)=\sum_\chi c_\chi\dim T_\chi$, with $c_1=1$ and, for $\chi\neq1$, $c_\chi\in\,]0,1[$ the representative of $\chi$. The involution $\beta\mapsto-\beta$ gives $n_\chi=n_{\chi^{-1}}$, and we have $c_\chi+c_{\chi^{-1}}=1$. Hence
\[
w(y)=d_G-\sum_{\chi\neq1}(1-c_\chi)\dim T_\chi=d_G-\tfrac12\deg D\sum_{\chi\neq1}n_\chi ,
\]
whence the formula. Finally, $T_1$ is the tangent space of the sector of type $\kappa$, which has dimension $d_{H_\cE}$ by Theorem~\ref{thm_co_decomposition}. It follows that $d_{H_\cE}=d_G-|\Phi^G\smallsetminus\Phi_\kappa|\, \deg D$, whence the last assertion.
\end{proof}

On the sector of type $\kappa_\cE$, the function $\gamma'_s$ of \S\ref{sssec_caracteres_inertie} is constant, equal to
\[\gamma'_{G,s}(\kappa_\cE)=m_\hG\,\langle\kappa_\cE,s\rangle\,\mathbf 1_{\Sigma_a^{\hG,\square}}(s),\]
and likewise $\gamma'_{\hG,t}(\kappa_{\widehat\cE})=m_G\langle\kappa_{\widehat\cE},t\rangle\mathbf 1_{\Sigma_a^{G,\square}}(t)$. Grouping the terms of Corollary \ref{cor_hitchin_pondere_Sigma} by sector, we sum over the orbits of the central types. Each orbit contains $|Z_G^\Gamma|$ pairs on the side of $G$, with the same contribution, and likewise on the dual side. Summing over $s$, we therefore obtain, for $t\in\Sigma_a^G$,
\begin{equation}\label{eq_hitchin_pondere_reecrit}\begin{multlined}
|Z_G^\Gamma|^{-1}\sum_{s\in\Sigma_a^{\hG}}\sum_{\cE\in\mathscr E_G(a)}
 \gamma'_{G,s}(\kappa_\cE)\,q^{-\cF(\cE)}\,
 \#\sfM^{\xi_\cE,t_\cE}_{\cE,a_H}(k)\\
=|Z_\hG^\Gamma|^{-1}\sum_{s\in\Sigma_a^{\hG}}\sum_{\widehat{\cE}\in\mathscr E_{\hG}(a)}
 \gamma'_{\hG,-t}(\kappa_{\widehat{\cE}})\,q^{-\cF(\widehat{\cE})}\,
 \#\sfM^{\hxi_{\widehat{\cE}},s_{\widehat{\cE}}}_{\widehat{\cE},a_{\widehat H}}(k),
\end{multlined}\end{equation}
where we use the stacky point count.

\subsubsection{Extracting the Fourier coefficients}
\begin{lem}[{\cite[Lemma 6.6]{groechenig_geometric_2020}}]\label{lem_fourier}
Let $\ell\neq p$ be a prime, $\mathscr P/k$ a smooth Deligne--Mumford stack in abelian groups, with finite constant group of components $\pi_0(\mathscr P)$, acting on a proper Deligne--Mumford stack $\mathscr X/k$. For $t\in\pi_0(\mathscr P)=H^1(k,\mathscr P)$, let $\mathscr X^t$ be the corresponding twist and $\#\mathscr X^t=\Tr(\Frob^{-1},H^*_c(\mathscr X^t_{\bar k},\overline{\bQ}_\ell))$. For $\chi\in\pi_0(\mathscr P)^\vee$, let $\#^\chi \mathscr X$ be the trace on the $\chi$-isotypic part. Then $\#\mathscr X^t=\sum_\chi\chi(t)\,\#^\chi\mathscr X$.
\end{lem}

We apply this lemma to $(\sfP_{G,a}^1,\sfM^{\xi}_{G,a})$: the group $\pi_0(\sfP_{G,a}^1)$ is finite and constant \cite[Proposition 12.18]{halleck-dube_weighted_2026}, and we obtain the fine decomposition of \cite[Theorem 12.34]{halleck-dube_weighted_2026}. For the count, we use the coarse decomposition \cite[Theorem 12.34 and Proposition 12.35]{halleck-dube_weighted_2026}, obtained by restricting characters along $\Sigma_a^G\to\pi_0(\sfP_{G,a}^1)$: for $\lambda\in(\Sigma_a^G)^\vee=\Hom(\hmu,\widehat\bT^{W_a}/(Z^0_\hM)^\Gamma)$,
\[\#^\lambda\sfM=\frac1{|\Sigma_a^G|}\sum_{t\in\Sigma_a^G}\lambda(t)^{-1}\#\sfM^{\bar t}=\sum_{\chi\circ(\Sigma_a^G\to\pi_0(\sfP_{G,a}^1))=\lambda}\#^\chi\sfM\,,\qquad\#^\stab=\#^1.\]
Likewise on the $\hG$ side, with $\Sigma_a^\hG$. Set
\[
c_G(M)=m_\hG\,|Z_G^\Gamma|^{-1}\,\frac{|\Sigma_a^{\hG,\square}|}{|\Sigma_a^\hG|},
\qquad
c_\hG(\hM)=m_G\,|Z_\hG^\Gamma|^{-1}\,\frac{|\Sigma_a^{G,\square}|}{|\Sigma_a^G|}.
\]

\begin{cor}\label{cor_LFP_v1}
For every $\lambda\in(\Sigma_a^G)^\vee$, we have
\[
c_G(M)
\sum_{\substack{\cE\in\mathscr E_G(a)\\
                  \langle\kappa_\cE,-\rangle|_{\Sigma_a^{\hG,\square}}=1}}
q^{-\cF(\cE)}\,\#^\lambda\sfM^{\xi_\cE}_{\cE,a_H}(k)
=
c_\hG(\hM)
\sum_{\substack{\widehat{\cE}\in\mathscr E_\hG(a)\\
          \langle\kappa_{\widehat{\cE}},-\rangle|_{\Sigma_a^{G,\square}}=\lambda^{-1}|_{\Sigma_a^{G,\square}}}}
q^{-\cF(\widehat{\cE})}\,\#^\stab\sfM^{\hxi_{\widehat{\cE}}}_{\widehat{\cE},a_{\widehat H}}(k),
\]
the count $\#^\lambda$ being taken over $\Sigma_a^G$ via the twists $t_\cE$, and the stable count over $\Sigma_a^\hG$ via the twists $s_{\widehat{\cE}}$.
\end{cor}
\begin{proof}
We divide \eqref{eq_hitchin_pondere_reecrit} by $|\Sigma_a^{\hG}|$ and take the Fourier coefficient $\lambda$ in $t$. On the left, the average over $s$ of $\gamma'_{G,s}(\kappa_\cE)$ equals $c_G(M)$ if $\langle\kappa_\cE,-\rangle|_{\Sigma_a^{\hG,\square}}=1$ and zero otherwise, and the average over $t$ gives $\#^\lambda$. On the right, the average over $s$ gives the stable count, and orthogonality in $t$ retains the data with character $\lambda^{-1}|_{\Sigma_a^{G,\square}}$, with the factor $c_\hG(\hM)$.
\end{proof}

The equalities $m_\hG=|Z_G^\Gamma|$ and $m_G=|Z_\hG^\Gamma|$, together with the indices of \S\ref{ssec_torsion}, give
\begin{equation}\label{eq_cGM}
c_G(M)=|Z_M^\Gamma/(Z_M^0)^\Gamma|^{-1},
\qquad
c_\hG(\hM)=|Z_\hM^\Gamma/(Z_\hM^0)^\Gamma|^{-1}.
\end{equation}

\begin{prop}\label{prop_levi_dual_fourier}
Let $\lambda\in(\Sigma_a^G)^\vee$, and let $\hM_\lambda$ be the connected centralizer in $\hM$ of a lift of $\lambda$ to $\hT^{W_a}$. For every datum $\widehat{\cE}$ in the right-hand sum of Corollary \ref{cor_LFP_v1}, the Levi subgroup of $H=H_{\widehat{\cE}}$ relative to which $a_{H}$ is elliptic is $\hM_\lambda$, and the type of $\widehat{\cE}$ is central in it. If $Z_{\hM_\lambda}^0=Z_\hM^0$, the group of coarse twists of $(H,\hM_\lambda)$ is identified with $\Sigma_a^\hG$.
\end{prop}
\begin{proof}
The centralizer does not depend on the lift, $(Z_\hM^0)^\Gamma$ being central in $\hM$. The Fourier condition says that the type of $\widehat{\cE}$ and $\lambda^{-1}$ have the same image in $(\Sigma_a^{G,\square})^\vee=\hT^{W_a}/Z_\hM^\Gamma$: their lifts differ by an element of $Z_\hM^\Gamma$; an element and its inverse having the same centralizer, we obtain the centralizer of $\lambda$ in $\hM$. By $M$-ellipticity, the Levi subgroup associated with $a_{H}$ is $Z_{H}(A_\hM)=H\cap\hM$ (Corollary \ref{cor_co_compatible_H}), the connected centralizer of the type in $\hM$, hence $\hM_\lambda$. Finally, if $Z_{\hM_\lambda}^0=Z_\hM^0$, the spaces spanned by the coroots of $\hM_\lambda$ and of $\hM$ coincide, hence so do the saturated lattices of cocharacters of the derived groups; Proposition \ref{prop_co_monodromie} identifies the monodromies, whence the coinvariants.
\end{proof}

We say that $\lambda$ is $M$-elliptic if $Z_{\hM_\lambda}^0=Z_\hM^0$.

\subsection{Untwisting the count}\label{ssec_detorsion}

The Fourier identity of Corollary \ref{cor_LFP_v1} involves the counts of the twisted stacks $\sfM^{\xi_\cE}_{\cE,a_H}$. To compare them with the counts of the untwisted fibres, we choose a geometric neutralization of the gerbe $\beta_J$, correct it at $\infty$ so as to preserve the truncation, and then measure its rationality defect. The two cases are distinguished by the vanishings in the square
\[
\begin{tikzcd}[column sep=large]
H^2(X,Z(H))\arrow[r]\arrow[d] & H^2(X,J)\arrow[d,"p_*"]\\
H^2(X,Z_L)\arrow[r] & H^2(X,L^{\mathrm{ab}}).
\end{tikzcd}
\]
In both cases under consideration, the gerbe dies after abelianization; in the central case, it already dies in $Z_L$, and then in $J$.

\begin{convention}\label{conv_detorsion}
We work under the hypotheses of Section \ref{sec_stabilisation}. We denote by $G$ the ambient group, which is $G$ or $\hG$ depending on the case, by $M$ a standard Levi subgroup of $G$, and we fix $a\in\A_{M-\elliptique}(k)$ and an elliptic coendoscopic datum $\cE$ above $a$. We set $H=H_\cE$, and denote by $a_H$ the corresponding characteristic and by $L\subset H$ the Levi subgroup relative to which $a_H$ is elliptic; we have $L=\Cent_H(A_M)$, with fibre $\bM_\cE=C_\cE^0=\bH_\kappa\cap\bM$ (Proposition \ref{prop_co_levi_non_connexe} and Corollary \ref{cor_co_compatible_H}). We distinguish two cases.
\begin{itemize}
\item \emph{Central case.} The type $\kappa$ is central in $M$. Then $L=M$ and $W_{a_H}=W_a$ (Lemma \ref{lem_co_neutralite} and Proposition \ref{prop_co_monodromie}).
\item \emph{$\lambda$-case.} We are on the dual side, with $\lambda$ an $M$-elliptic character and $\langle\widehat\kappa,-\rangle|_{\Sigma_a^{\square}}=\lambda^{-1}|_{\Sigma_a^{\square}}$. Then $L=M_\lambda$ (Proposition \ref{prop_levi_dual_fourier}).
\end{itemize}
In both cases, $Z^0_L=Z^0_M$.

We write $J=J_{H,a_H}$, $A=L^{\mathrm{ab}}$, $p:J\to A$ for the canonical morphism, $\beta_J$ and $\beta_A=p_*\beta_J$ for the pushforwards of $\beta_\cE$, and $\sfP^1$ for the rigidified Picard stack of degree zero relative to $L$. We denote by $\Sigma_a$ the group of coarse twists (Proposition \ref{prop_levi_dual_fourier}) and by $\bar t_\cE$ the image in $\pi_0(\sfP^1)$ of an element $t\in\Sigma_a$. The stable count is the average over $\Sigma_a$.
\end{convention}

\begin{fact}\label{fact_detorsion}
We have the following four facts.
\begin{enumerate}
\item We have $J|_{D_\infty}\simeq T|_{D_\infty}$, and this torus is split. The Abel--Jacobi modifications $\mathrm{AJ}_J(\nu)$ at $\infty$, for $\nu\in\bbX_*(\bT)$, are defined over $k$; their component class in $\mathrm{Bun}_J$ factors through $\bbX_*(\bT)_{W_{a_H}}$. Those of degree zero generate $\pi_0(\sfP^1)$, as in \S\ref{ssec_carre}.
\item The Abel--Jacobi map at $\infty$ induces an isomorphism $\bbX_*(\mathbf L^{\mathrm{ab}})_{W_{a_H}}\simeq\pi_0(\mathrm{Bun}_A)$.
\item The canonical morphism $p:J\to L^{\mathrm{ab}}$ is the projection $T\to L^{\mathrm{ab}}$ on $D_\infty$. Its composite with $Z(H)\to J$ is $Z(H)\to Z_L\to L^{\mathrm{ab}}$.
\item We have $H^2(X_{\bar k},J)=0$.
\end{enumerate}
\end{fact}
Point (1) is \cite[4.10]{ngo_lemme_2010} and \cite[Proposition 12.18 and Lemma 12.23]{halleck-dube_weighted_2026}. For point (2), the components of $\mathrm{Bun}$ of a torus are the coinvariants of its cocharacters under the geometric monodromy, here the image of $W_{a_H}$, since $W_{\mathbf L}$ acts trivially on $\mathbf L^{\mathrm{ab}}$. Point (3) is \cite[Proposition 12.4]{halleck-dube_weighted_2026}; the equality of the two morphisms out of $Z(H)$ can be checked generically, since $Z(H)$ is flat and $L^{\mathrm{ab}}$ is separated. Point (4) is \cite[Lemma 2.8]{groechenig_twisted_2026}.

\subsubsection{Neutralizations}\label{ssec_neutralisation}

A neutralization of an abelian gerbe is an equivalence with the trivial gerbe; two neutralizations differ by a torsor under the coefficient group. By Fact \ref{fact_detorsion} (4), $\beta_J$ admits a neutralization over $X_{\bar k}$. We first fix a rational neutralization of $\beta_A$, and then show that, in the central case, that of $\beta_J$ can also be chosen over $X$.

\begin{lem}\label{lem_abelianise}
Let $\mathbf L\subset\mathbf M$ be two connected reductive subgroups containing $\bT$, with $Z^0_\mathbf L=Z^0_\mathbf M$. Then $\mathbf L^{\mathrm{ab}}\to\mathbf M^{\mathrm{ab}}$ is an isomorphism.
\end{lem}
\begin{proof}
We have $X^*(\mathbf L^{\mathrm{ab}})=\{\chi\in X^*(\bT):\langle\chi,\Phi_\mathbf L^\vee\rangle=0\}$, and likewise for $\mathbf M$. Now $Z^0_\mathbf L=Z^0_\mathbf M$ is equivalent to $\mathbf Q\Phi_\mathbf L=\mathbf Q\Phi_\mathbf M$, and a Weyl-invariant form then identifies the spaces spanned by the coroots.
\end{proof}

\begin{lem}[Abelian splitting]\label{lem_scindage_ab}
\begin{enumerate}
\item The image of $\beta_\cE\in H^2(X,Z(H))$ in $H^2(X,L^{\mathrm{ab}})$ vanishes. More precisely, the splitting in the proof defines a neutralization $N_A^0$, defined over $k$, of the pushforward $\beta_A$ of $\beta_\cE$ to $L^{\mathrm{ab}}$.
\item Set $\bar L=L/Z(H)$ and $\bar A=\bar L^{\mathrm{ab}}$. The pushforward of $\beta_A$ to $\bar A$ is canonically neutral, since $Z(H)\to\bar A$ is trivial; denote by $\bar N_A^0$ the $\bar A$-torsor measuring the difference between the pushforward of $N_A^0$ and this canonical neutralization. Its pullback to $Y$ is trivial.
\end{enumerate}
\end{lem}
\begin{proof}
\emph{The non-connected Levi subgroup.} Here $\mathbf L=\bM_\cE=C_\cE^0$, where $C_\cE=\Cent_{D_\cE}(A_M)$ is the non-connected Levi subgroup of \S\ref{ssec_co_levi_nc}. Lemma \ref{lem_abelianise} gives $\mathbf L^{\mathrm{ab}}\simeq\mathbf M^{\mathrm{ab}}=:A$. The inclusion $C_\cE\subset\bM\rtimes\Gamma$ (Proposition \ref{prop_co_levi_non_connexe}), followed by abelianization, defines
\[\theta_C:C_\cE\longrightarrow A\rtimes\Gamma_\cE\,,\qquad c=(m,\sigma)\longmapsto\bigl(\mathrm{ab}(m),[c]\bigr)\,,\]
where $\Gamma_\cE$ acts on $A$ through $\mathbf o_G$; it is a homomorphism, since $\sigma=\mathbf o_G([c])$. It induces an isomorphism on component groups (Proposition \ref{prop_co_levi_non_connexe}), and its restriction to $C_\cE^0=\mathbf L$ is the abelianization; hence $C_\cE/\mathbf L_\der\simeq A\rtimes\Gamma_\cE$. The action of $\Gamma_\cE$ on $\mathbf L$ through $\mathbf o_H$ is conjugation by elements of $\widetilde\Gamma_\cE\subset C_\cE$ (Lemma \ref{lem_co_epinglage_levi}); the induced action on $\mathbf L^{\mathrm{ab}}=A$ is therefore conjugation in $A\rtimes\Gamma_\cE$, which takes place through $\mathbf o_G$. Thus $L^{\mathrm{ab}}=Y\times^{\Gamma_\cE}A$.

\emph{The lifts.} By Lemma \ref{lem_co_epinglage_levi}, we have $\widetilde\Gamma_\cE\subset C_\cE$; denote by $\theta:\widetilde\Gamma_\cE\to A\rtimes\Gamma_\cE$ the restriction of $\theta_C$. It is a homomorphism lifting the identity of $\Gamma_\cE$; on the kernel $Z_{\bH_\kappa}$, it is the composite $Z_{\bH_\kappa}\to Z_\mathbf L\to\mathbf L^{\mathrm{ab}}\simeq A$.

\emph{Conclusion for (1).} The gerbe $\beta_\cE$ is the gerbe of lifts of $Y$ to $\widetilde\Gamma_\cE$ (Definition \ref{dfn_co_beta}). Its pushforward to $L^{\mathrm{ab}}$ is the gerbe of lifts of $Y$ to the pushed-out extension $\widetilde\Gamma_\cE\times^{Z_{\bH_\kappa}}A$, which $(s,x)\mapsto x\,\theta(s)$ identifies with $A\rtimes\Gamma_\cE$. The latter is split by $\pi\mapsto(1,\pi)$; the lift $Y\times^{\Gamma_\cE}(A\rtimes\Gamma_\cE)$ defined by this splitting neutralizes the pushed-out gerbe over $X$. This is $N_A^0$; it is defined over $k$, as are $Y$, $\theta$ and the splitting.

\emph{The difference on $Y$.} A neutralization of the gerbe of lifts of $Y$ to an extension split by $\sigma$ is the lift $Y\times^{\Gamma_\cE,\sigma}(-)$. The canonical neutralization of the pushforward to $\bar A$ corresponds to the canonical splitting of $\widetilde\Gamma_\cE\times^{Z_{\bH_\kappa}}\bar A$, which sends $\pi$ to the image of any lift of $\pi$ to $\widetilde\Gamma_\cE$; this image does not depend on the lift, since $Z_{\bH_\kappa}\to\bar A$ is trivial. This splitting and the one deduced from $\pi\mapsto(1,\pi)$ differ by a $1$-cocycle $c:\Gamma_\cE\to\bar A$, and $\bar N_A^0\simeq Y\times^{\Gamma_\cE,c}\bar A$. This torsor is trivialized over $Y$ by the tautological point of $Y\times_XY$.
\end{proof}

In the central case, the gerbe already vanishes in $Z_L$ (Lemma \ref{lem_co_neutralite} (3)). The following lemma transfers this information from $Z_L$ to $J$.
\begin{lem}\label{lem_co_levi_J}
Let $H$ be a quasi-split group over $X$ and $L\subset H$ a Levi subgroup defined over $X$. Let $a_L\in\A_L(k)$, with image $a_H$ generically $H$-regular semisimple. Assume $p\nmid|W_H|$, and set $J_H=J_{H,a_H}$ and $J_L=J_{L,a_L}$.
\begin{enumerate}
\item There is a canonical homomorphism $f:J_H\to J_L$. It is an isomorphism over the open subset $U$ where $a_H$ is $H$-regular semisimple, and it is compatible with the inclusion $Z_H\subset Z_L$.
\item Let $\beta$ be a $Z_H$-gerbe on $X$ whose pushforward to $Z_L$ is neutral. Then the pushforward of $\beta$ to $J_H$ is neutral.
\end{enumerate}
\end{lem}
\begin{proof}
(1) The proof of \cite[Proposition 2.5.1]{ngo_lemme_2010} applies to the pair $(H,L)$, since it only uses $W_L\subset W_H$ and $\Phi_L\subset\Phi_H$. Compatibility with the centres can be read off the Galois description $J^1=(\pi_*T)^W$, where the centres are constant sections.

(2) The quotient $C=Z_L/Z_H$ is a torus: its character group is $\Z\Phi_H/\Z\Phi_L$, which is free, since $\Phi_L$ is generated by a subset of the simple roots of $\Phi_H$. We compute in the fppf topology, which gives étale cohomology for the smooth coefficients $J_H$, $C$ and $E$ below. We denote by $j:U\hookrightarrow X$ and $i:X\smallsetminus U\hookrightarrow X$ the inclusions.

Since $[\beta]$ dies in $Z_L$, there exists $c\in H^1(X,C)$ such that $[\beta]=\delta(c)$, where $\delta$ is the boundary map of $0\to Z_H\to Z_L\to C\to0$. Let $E=(J_H\times Z_L)/Z_H$, where $Z_H$ is embedded antidiagonally; there is an exact sequence $0\to J_H\to E\to C\to0$, whence $[\beta]_{J_H}=\delta_E(c)$ by naturality of the boundary.

The map $J_H\to j_*j^*J_H$ is injective, since $J_H$ is separated and $U$ is dense in every étale $X$-scheme; its cokernel $Q$ is supported on $X\smallsetminus U$, so $Q=i_*i^*Q$. By (1) and adjunction, $f^{-1}$ defines $Z_L\to j_*j^*J_H$, extending $Z_H\to J_H$; we deduce $E\to j_*j^*J_H$, $(x,z)\mapsto x\,f^{-1}(z)$, equal to the identity on $J_H$, and an induced map $\psi:C\to Q$. By naturality of the boundary, $\delta_E(c)=\delta_Q(\psi_*c)$. Finally, $\psi$ factors through $i_*i^*C$, and $i_*$ is exact; we therefore read off the commutative diagram
\[
\begin{tikzcd}[row sep=large,column sep=large]
 & H^1(X,C)\arrow[r,"\delta"]\arrow[d,equal]\arrow[dl] & H^2(X,Z_H)\arrow[d]\\
\bigoplus_vH^1(k(v),C)\arrow[d] & H^1(X,C)\arrow[r,"\delta_E"]\arrow[d,"\psi_*"] & H^2(X,J_H)\arrow[d,equal]\\
\bigoplus_vH^1(k(v),i_v^*Q)\arrow[r,equal] & H^1(X,Q)\arrow[r,"\delta_Q"] & H^2(X,J_H)
\end{tikzcd}
\]
where $v$ runs over $|X\smallsetminus U|$, that $[\beta]_{J_H}$ comes from $\bigoplus_vH^1(k(v),C)$, which vanishes by Lang's theorem, $C$ being smooth and connected.
\end{proof}

\subsubsection{Correcting at \texorpdfstring{$\infty$}{infinity}}

\begin{prop}[Untwisting at a fixed parameter]\label{prop_detorsion_comparaison}
There is a canonical class $\tau_a\in\operatorname{im}(\Sigma_a\to\pi_0(\sfP^1))$, zero in the central case, such that, for every $t\in\Sigma_a$,
\[
\#\sfM^{\xi_\cE,\bar t_\cE}_{\cE,a_H}(k)
=\#\sfM^{\xi_\cE,\bar t_\cE+\tau_a}_{H,a_H}(k).
\]
More precisely, over $\bar k$ the comparison is induced by a neutralization of $\beta_J$ that preserves all parabolic degrees, and hence the parameter $\xi_\cE$.
\end{prop}
\begin{proof}
\emph{Choice and correction of the neutralization.}
Choose a neutralization $S$ of $\beta_J$ over $X_{\bar k}$; in the central case, we choose it over $X$, by Lemma \ref{lem_co_levi_J} (2) and Lemma \ref{lem_co_neutralite} (3).
Let $N_A^0$ be the rational neutralization of $\beta_A$ provided by Lemma \ref{lem_scindage_ab}. The difference between $p_*S$ and $N_A^0$ is an $A$-torsor $V$. The projection $\bbX_*(\bT)\to\bbX_*(\mathbf L^{\mathrm{ab}})$ is surjective; by Fact \ref{fact_detorsion} (1)--(3), we can therefore choose a $J$-torsor $U$ defined over $k$, obtained by an Abel--Jacobi modification at $\infty$, such that $[p_*U]=-[V]$ in $\pi_0(\mathrm{Bun}_A)$. Replace $S$ by $S\otimes U$. From now on
\[
p_*S\simeq N_A^0\otimes V,\qquad [V]=0\ \text{in }\pi_0(\mathrm{Bun}_A).
\]
In the central case, this correction preserves the rationality of $S$.

\emph{Preservation of degrees.}
Set $\bar J=J/Z(H)$, $\bar L=L/Z(H)$ and $\bar A=\bar L^{\mathrm{ab}}$. The pushforward of $S$ to $\bar J$ is, relative to the canonical neutralization, a $\bar J$-torsor $\bar S$. The contraction $m\mapsto m\times^JS$ gives the geometric isomorphism of the untruncated Hitchin fibres \cite[Definition 3.6 (i)]{groechenig_twisted_2026}. After taking the quotient by the centre, it becomes $\bar m\mapsto\bar m\times^{\bar J}\bar S$.

The degrees are read off the ordinary reductions of these images (Proposition~\ref{prop_co_reductions}). For every $P\in\cP_H(L)$, the group $\bar J$ preserves the unique reduction $\bar m_P$. The resulting morphism to $\bar A$ is the projection at $\infty$, hence the morphism $\bar p:\bar J\to\bar A$ induced by $p$, by rigidity on the connected regular semisimple open subset and by density. Thus
\[
\deg_X((m\times^JS)_P)-\deg_X(m_P)
=\deg(\bar p_*\bar S)\quad\text{in }\fa_L^H,
\]
independently of $P$ and of $m$.

By compatibility of the canonical neutralizations with $\bar p$, we have $\bar p_*\bar S\simeq\bar N_A^0\otimes\bar V$, where $\bar V$ is the pushforward of $V$ to $\bar A$. Now $\deg\bar V=0$, since $V$ lies in the neutral component, and $\deg\bar N_A^0=0$: by Lemma \ref{lem_scindage_ab} (2), $\bar N_A^0$ becomes trivial on the finite étale covering $Y$, on which the degrees of the bundles associated with characters defined over $X$ are multiplied by $|\Gamma_\cE|$. All degrees are therefore preserved. In particular, contraction by $S$ identifies the two $\xi_\cE$-stable (and semistable) fibres, without translating $\xi_\cE$.

\emph{Descent defect and count.}
Write $\Frob(S)\simeq S\otimes U_F$, where $U_F$ is a $J$-torsor. Since $N_A^0$ is rational and $[V]=0$, we have $[p_*U_F]=[\Frob(V)]-[V]=0$ in $\pi_0(\mathrm{Bun}_A)$. In particular, $U_F$ has degree zero relative to $L$. Choose a degree-zero Abel--Jacobi modification $\mathrm{AJ}_J(\nu)$ representing the component of $U_F$ in $\sfP^1$. Since $p_*\circ\mathrm{AJ}_J=\mathrm{AJ}_A\circ\mathrm{pr}$, the class of $\nu$ in $\bbX_*(\bT)_{W_{a_H}}$ has zero image in $\bbX_*(\mathbf L^{\mathrm{ab}})_{W_{a_H}}$. By right exactness of coinvariants, the sequence
\[
\bbX_*(\bT\cap\mathbf L_\der)_{W_{a_H}}
\longrightarrow \bbX_*(\bT)_{W_{a_H}}
\longrightarrow \bbX_*(\mathbf L^{\mathrm{ab}})_{W_{a_H}}
\longrightarrow0
\]
is exact. The class of $\nu$ therefore comes from the lattice on the left, whose image is $\Sigma_a$ (Proposition \ref{prop_levi_dual_fourier} in the $\lambda$-case). The corresponding modifications have degree zero; since this locus is a union of connected components of $\mathrm{Bun}_J$, the equality of their classes in $\mathrm{Bun}_J$ also holds in $\pi_0(\sfP^1)$. We thus obtain
\[
\tau_a=-[U_F]\in\operatorname{im}(\Sigma_a\to\pi_0(\sfP^1)).
\]
Two neutralizations that preserve degrees differ by a degree-zero $J$-torsor $U'$: the difference of the degree translations is the degree of $U'$ relative to $L$. Replacing $S$ by such a neutralization changes $[U_F]$ by $\Frob[U']-[U']=0$, since Frobenius acts trivially on $\pi_0(\sfP^1)$ (Lemma \ref{lem_invariance_hensel}). The class $\tau_a$ is therefore independent of the choice of corrected neutralization. In the central case, the latter is rational, hence $\tau_a=0$.

The geometric comparison carries the descent of the twisted stack to that of the untwisted stack, modified by the inverse of translation by $U_F$, since $\Frob(m\times^JS)\simeq(\Frob(m)\times^JU_F)\times^JS$. With the convention of \S\ref{sssec_lectures_gerbe} for the arithmetic Frobenius, the class of this translation is $\tau_a$ (Lemma \ref{lem_invariance_hensel}). The additional twist by $t$ adds $\bar t_\cE$ to this class, whence the asserted equality.
\end{proof}

\subsubsection{Consequences for the count}

\begin{cor}[Untwisting the $\lambda$-parts, central types]\label{cor_co_detorsion_central}
In the central case, for every character $\lambda$ of $\Sigma_a$,
\[\#^\lambda\sfM^{\xi_\cE}_{\cE,a_H}(k)=\#^\lambda\sfM^{\xi_\cE}_{H,a_H}(k)\,.\]
\end{cor}
\begin{proof}
In the central case, Proposition \ref{prop_detorsion_comparaison} gives, with $\tau_a=0$, the equality of the counts twisted by each $t\in\Sigma_a$, and we conclude by Lemma \ref{lem_fourier}.
\end{proof}

\begin{prop}[Untwisting the stable count]\label{prop_detorsion_dual}
In the $\lambda$-case, we have
\[\#^\stab\sfM^{\xi_\cE}_{\cE,a_H}(k)=\#^\stab\sfM^{\xi_\cE}_{H,a_H}(k)\,.\]
\end{prop}
\begin{proof}
Let $t_0\in\Sigma_a$ be a lift of $\tau_a$ (Proposition \ref{prop_detorsion_comparaison}). We conclude by Proposition \ref{prop_detorsion_comparaison} and the change of variable $t\mapsto t-t_0$ in the average over $\Sigma_a$.
\end{proof}

\subsection{Geometric stabilization identities}\label{ssec_stab_fermee}

In the following statements, the Hitchin fibres of $H_\cE$ are untwisted and rigidified by $Z(X,G)$, and likewise on the dual side.

\begin{thm}[Standard stabilization]\label{thm_stab_lambda}
Let $a\in\A_{M-\elliptique}(k)$ and $\lambda\in(\Sigma_a^G)^\vee$ an $M$-elliptic character. We have
\[
\begin{aligned}
c_G(M)
\sum_{\substack{\cE\in\mathscr E_G(a)\\
                  \langle\kappa_\cE,-\rangle|_{\Sigma_a^{\hG,\square}}=1}}
q^{-\cF(\cE)}\,\#^\lambda\sfM^{\xi_\cE}_{H_\cE,a_H}(k) =
c_\hG(\hM)
\sum_{\substack{\widehat{\cE}\in\mathscr E_\hG(a)\\
          \langle\kappa_{\widehat{\cE}},-\rangle|_{\Sigma_a^{G,\square}}=\lambda^{-1}|_{\Sigma_a^{G,\square}}}}
q^{-\cF(\widehat{\cE})}\,\#^\stab\sfM^{\hxi_{\widehat{\cE}}}_{H_{\widehat{\cE}},a_{\widehat H}}(k).
\end{aligned}
\]
\end{thm}

\begin{proof}
In the identity of Corollary \ref{cor_LFP_v1}, we replace the counts $\#^\lambda$ on the left by those of the untwisted fibres thanks to Corollary \ref{cor_co_detorsion_central}. On the right, Proposition \ref{prop_detorsion_dual} gives the same replacement for the stable counts.
\end{proof}

\begin{thm}[Non-standard stabilization]\label{thm_stab_NS}
Let $a\in\A_{M-\elliptique}(k)$, with $M$ a standard Levi subgroup of $G$. We have
\[
\begin{aligned}
c_G(M)
\sum_{\substack{\cE\in\mathscr E_G(a)\\
          \langle\kappa_\cE,-\rangle|_{\Sigma_a^{\hG,\square}}=1}}
q^{-\cF(\cE)}\,\#^\stab\sfM^{\xi_\cE}_{H_\cE,a_H}(k) =
c_\hG(\hM)
\sum_{\substack{\widehat{\cE}\in\mathscr E_\hG(a)\\
          \langle\kappa_{\widehat{\cE}},-\rangle|_{\Sigma_a^{G,\square}}=1}}
q^{-\cF(\widehat{\cE})}\,\#^\stab\sfM^{\hxi_{\widehat{\cE}}}_{H_{\widehat{\cE}},a_{\widehat H}}(k).
\end{aligned}
\]
\end{thm}
\begin{proof}
This is the case $\lambda=1$ of Theorem \ref{thm_stab_lambda}, since $\#^1=\#^\stab$.
\end{proof}

\section{Stabilization of weighted orbital integrals}\label{sec_stabilisation_orbitale}
As in Section \ref{sec_stabilisation}, fix $a\in\A_{M-\elliptique}(k)$.

\subsection{Normalized counts and normalized stable counts}
\begin{dfn}[Normalized count]\label{def_comptage_norm}
Let $H$ be a quasi-split group over $X$, let $M\subset H$ be a Levi subgroup, and let $a_H\in \A_H(k)$ be an $M$-elliptic point. We define the normalized $\lambda$-isotypic count of the truncated Hitchin fibre for $H$ at $a_H$ by
\[N^\lambda_{a_H}(H) = C_M q^{-\dim(\cM_H)/2}\#^\lambda\sfM^{\xi_H}_{H,a_H}(k)\,,\]
where
\[C_M = \Vol(\fa_M/\cX_*(M))|(Z_\hM^0)^\Gamma/(Z_\hM^\Gamma)^0|^{-1}\,.\]
If $H=H_\cE$ for a pointed coendoscopic datum $\cE$ for $G$, if $\nu_\cE(a_H)=a$, and if $\cE$ has type $\kappa$, we also write $N^\lambda_{a_H}(H_\cE)=N^\lambda_a(\cE)=N^\lambda_a(\kappa)$. This notation is unambiguous by Lemma \ref{lem_co_unicite}.
\end{dfn}
The volume on $\fa_\hM$ is defined by an invariant inner product, which induces an inner product on $\fa_M$ by duality. Since we are concerned only with equalities between normalized counts, rescaling the inner product has no effect.

Recall that $\mathscr E_G(a)$ denotes the set of elliptic coendoscopic data at $a$ for $G$. Thus $\mathscr E_\hG(a)$ denotes the set of elliptic endoscopic data at $a$ for $G$. For $\cE\in\mathscr E_\hG(a)$, we write $H_\cE$ for the associated endoscopic group, namely the Langlands dual of $\hH_\cE$, the coendoscopic group of $\hG$ attached to $\cE$.

\begin{dfn}[Normalized stable count]\label{def_comptage_st}
We define the normalized stable count $N^\stab_a(G)$ by induction on the dimension of the group, setting
\[
\begin{aligned}& N^1_a(G) = \sum_{\substack{\cE\in\mathscr E_\hG(a) \\ \langle\kappa_\cE,-\rangle|_{\Sigma_a^{G,\square}} = 1}}|Z_{\widehat H_\cE}^\Gamma|^{-1}N^\stab_a(H_\cE)\,.
\end{aligned}
\]
We use the same conventions as in Definition \ref{def_comptage_norm}.
\end{dfn}

For $\lambda\in(\Sigma_a^{\hG})^\vee$, let $\mathscr E_{G,\lambda}(a)$ denote the set of data $\cE\in\mathscr E_G(a)$ such that $\langle\kappa_\cE,-\rangle|_{\Sigma_a^{\hG,\square}}=\lambda^{-1}|_{\Sigma_a^{\hG,\square}}$. We define $\mathscr E_{\hG,\lambda}(a)$ similarly for $\lambda\in(\Sigma_a^G)^\vee$.

\begin{rmk}
By Proposition \ref{prop_co_poids_constant}, we have $q^{-\cF(\cE)} = q^{-\dim(\cM_{H_\cE})/2}\cdot q^{-\dim(\cM_G)/2}$. In particular, when we rewrite the geometric stabilization theorems \ref{thm_stab_lambda} and \ref{thm_stab_NS} in terms of normalized counts, the powers of $q$ cancel.
\end{rmk}

\subsection{Double descent and induction}\label{ssec_double_descente}

\subsubsection{Construction of the double descent}
For $\kappa\in\Hom(\hmu,\bT)$ and $\lambda\in\Hom(\hmu,\widehat \bT)$, we consider:
\begin{enumerate}
\item $\bH_\kappa$, the connected centralizer of $\kappa$ in $\bG$, and $H_{\cE_\kappa}$ the associated coendoscopic group above $a_M$, if it exists;
\item $\widehat \bH_\lambda$, the connected centralizer of $\lambda$ in $\widehat \bG$, and $\hH_{\cE_\lambda}$ the associated coendoscopic group, if it exists;
\item $\widehat H_{\cE_\kappa}$ and $H_{\cE_\lambda}$, the Langlands duals of $H_{\cE_\kappa}$ and of $\hH_{\cE_\lambda}$, and their split versions $\widehat \bH_\kappa$, $\bH_\lambda$;
\item $\widehat \bH_{\kappa,\lambda}$, the connected centralizer of $\lambda$ in $\widehat \bH_\kappa$, and $\widehat H_{\cE_{\kappa,\lambda}}$ the associated coendoscopic group;
\item $\bH_{\kappa,\lambda}$, the connected centralizer of $\kappa$ in $\bH_\lambda$, and $H_{\cE_{\kappa,\lambda}}$ the associated coendoscopic group.
\end{enumerate}
\[\begin{tikzcd}
	\bG & {\widehat \bG} \\
	{\bH_\kappa} & {\widehat \bH_\lambda} \\
	{\bH_\lambda} & {\widehat \bH_\kappa} \\
	{\bH_{\kappa,\lambda}} & {\widehat \bH_{\kappa,\lambda}}
	\arrow[no head, from=1-1, to=1-2]
	\arrow["\kappa", color={rgb,255:red,214;green,92;blue,92}, from=2-1, to=1-1]
	\arrow[no head, from=2-1, to=3-2]
	\arrow["\lambda"', color={rgb,255:red,92;green,92;blue,214}, from=2-2, to=1-2]
	\arrow[no head, from=3-1, to=2-2]
	\arrow["\kappa", color={rgb,255:red,214;green,92;blue,92}, from=4-1, to=3-1]
	\arrow[no head, from=4-1, to=4-2]
	\arrow["\lambda"', color={rgb,255:red,92;green,92;blue,214}, from=4-2, to=3-2]
\end{tikzcd}\]
The red and blue arrows indicate passage to the connected centralizer of $\kappa$ and $\lambda$, respectively. The black lines indicate Langlands duality. Below we explain why $\bH_{\kappa,\lambda}$ and $\widehat\bH_{\kappa,\lambda}$ are Langlands dual and why the associated pointed coendoscopic data coincide whenever they exist.
\medskip

Taking centralizers in the two possible orders gives dual root data $\mathcal R_{\kappa,\lambda}$ and $\mathcal R_{\kappa,\lambda}^\vee$ with root systems
\[
\Phi_{\kappa,\lambda}
=\big\{\alpha\in\Phi(G,T):
\alpha(\kappa)=1,\ \alpha^\vee(\lambda)=1\big\}.
\]

Let $M$ be a semi-standard Levi subgroup of $G$, let $a\in\A_{M-\elliptique}(k)$, and let \[\kappa : \hmu\to \bT^{W_a}\quad \text{and} \quad \lambda : \hmu\to \widehat\bT^{W_a}\] be two types invariant under cameral monodromy. By Lemma \ref{lem_co_standardisation}, we may assume that $M$ is standard.

\begin{prop}[Double descent]\label{prop_double_descente}
Both double descents exist if and only if $I_a\subset W_{\kappa, \lambda}$. In this case the two groups $H_{\cE_{\kappa,\lambda}}$ and $\widehat H_{\cE_{\kappa,\lambda}}$ are dual over $X$, and the characteristics correspond under the identification of their Hitchin bases.

In particular, this condition holds when $\kappa$ is central in $M$ and $\lambda$ is admissible over $a$.
\end{prop}

\begin{proof}
By Proposition \ref{prop_co_monodromie}, the groups $W_a$ and $I_a$ are unchanged at each step of the descent. The existence criterion \ref{lem_co_unicite} thus shows that both double descents exist if and only if $I_a\subset W_{\kappa,\lambda}$. We obtain the diagram \[
\begin{tikzcd}[column sep=large]
 & \pi_1(U,\infty)
   \arrow[dl]
   \arrow[d]
   \arrow[dr] & \\
\Aut^{\mathrm{pin}}(\mathcal R_{\kappa,\lambda})
 & \mathbf W_a \arrow[l] \arrow[r]
 & \Aut^{\mathrm{pin}}(\mathcal R_{\kappa,\lambda}^\vee).
\end{tikzcd}
\]
where the diagonal arrows kill $I_a$ and hence factor through $\pi(X,\infty)$.
    \medskip

Since the root data $\mathcal R_{\kappa,\lambda}$ and $\mathcal R_{\kappa,\lambda}^\vee$ are dual, the actions of $W_a$ on them induce dual pinned actions upon passage to the quotient by $W_{\kappa,\lambda}$. These actions give precisely the monodromy data of $\bH_{\kappa,\lambda}$ and $\widehat \bH_{\kappa,\lambda}$, so these groups are dual over $X$. The assertion about the characteristics follows in the same way.
\medskip

Finally, when $\kappa$ is central in $M$ and $\lambda$ is admissible, we have
    $$I_a\subset W_M\cap W_{\widehat H_\lambda} = W_{\Phi_M\cap \, \Phi_\lambda}\subset W_{\kappa,\lambda}.$$

The middle equality follows from the admissibility of $\lambda$ and the inclusion on the right from the centrality of $\kappa$ in $M$.
\end{proof}

\subsubsection{Induction in the non-standard case}
\begin{cor}\label{cor_stab_NS_v2}
Let $a\in\A_{M-\elliptique}(k)$, with $M$ a semi-standard Levi subgroup of $G$. We have
\[N^\stab_a(G) = \frac{|Z_\hG^\Gamma|\,|Z_M^\Gamma/(Z_M^\Gamma)^0|}{|Z_G^\Gamma|\,|Z_\hM^\Gamma/(Z_\hM^\Gamma)^0|}\cdot\frac{\Vol(\fa_M/\cX_*(M))}{\Vol(\fa_\hM/\cX_*(\hM))} N^\stab_a(\hG)\,.\]
\end{cor}
\begin{proof}
We may assume $M$ standard (Lemma \ref{lem_co_standardisation}), and we argue by induction on $\dim G = \dim \hG$. Set
\[\mathcal S \coloneqq c_G(M) C_M^{-1}\,\sum_{\kappa:\hmu\to Z_M^\Gamma}\sum_{\lambda:\hmu\to Z_\hM^\Gamma} |Z_{\widehat H_{\cE_{\kappa,\lambda}}}^\Gamma|^{-1}N^\stab_a(H_{\cE_{\kappa,\lambda}})\,.\]
If $\cE_\kappa$ is not elliptic, all the corresponding contributions vanish. Now fix $\kappa$ such that $\cE_\kappa$ is elliptic. If the coendoscopic datum $\widehat\cE_{\lambda}$ for $\hH_{\cE_\kappa}$ is not elliptic, the corresponding contribution again vanishes. We thus obtain
\[\sum_{\widehat\cE\in\mathscr E_{\hH_{\cE_\kappa},1}(a)} |Z_{(\hH_{\cE_\kappa})_{\widehat\cE}}^\Gamma|^{-1} N^\stab_a((H_{\cE_\kappa})_{\widehat\cE}) = N^1_a(H_{\cE_\kappa})\,,\]
by the definition of the normalized stable count, hence
\[\mathcal S = c_G(M)C_M^{-1}\,\sum_{\cE\in\mathscr E_{G,1}(a)} N^1_a(H_\cE)\,.\]
By Theorem \ref{thm_stab_NS}, then the same computation on the dual side,
\[\mathcal S = c_\hG(\hM)C_\hM^{-1}\, \sum_{\widehat\cE\in\mathscr E_{\hG,1}(a)}N^1_a(\hH_{\widehat\cE}) = c_\hG(\hM)C_\hM^{-1}\sum_{\kappa:\hmu\to Z_M^\Gamma}\sum_{\lambda:\hmu\to Z_\hM^\Gamma} |Z_{H_{\cE_{\kappa,\lambda}}}^\Gamma|^{-1} N^\stab_a(\hH_{\cE_{\kappa,\lambda}})\,.\]
By equation \eqref{eq_cGM},
\[c_G(M)\,C_\hM=\frac{\Vol(\fa_\hM/\cX_*(\hM))}{|Z_M^\Gamma/(Z_M^\Gamma)^0|}\,,\qquad c_\hG(\hM)\,C_M=\frac{\Vol(\fa_M/\cX_*(M))}{|Z_\hM^\Gamma/(Z_\hM^\Gamma)^0|}\,,\]
and these quantities depend only on $M$, independently of $G$. Since $H_{\cE_{\kappa,\lambda}}$ and $\hH_{\cE_{\kappa,\lambda}}$ are Langlands dual by Proposition \ref{prop_double_descente}, these two equalities allow us to write the induction hypothesis for the terms indexed by $(\kappa,\lambda)\notin\Hom(\hmu,Z_G^\Gamma)\times\Hom(\hmu,Z_\hG^\Gamma)$ as
\[c_G(M)C_M^{-1}|Z_{\hH_{\cE_{\kappa,\lambda}}}^\Gamma|^{-1}N^\stab_a(H_{\cE_{\kappa,\lambda}})=c_\hG(\hM)C_\hM^{-1}|Z_{H_{\cE_{\kappa,\lambda}}}^\Gamma|^{-1}N^\stab_a(\hH_{\cE_{\kappa,\lambda}})\,;\]
where the terms corresponding to non-elliptic data vanish. There remain the $|Z_G^\Gamma|\,|Z_\hG^\Gamma|$ terms with central index, for which $H_{\cE_{\kappa,\lambda}}=G$ and $\hH_{\cE_{\kappa,\lambda}}=\hG$. They give
\[c_G(M)C_M^{-1}|Z_G^\Gamma|\,N^\stab_a(G)=c_\hG(\hM)C_\hM^{-1}|Z_\hG^\Gamma|\,N^\stab_a(\hG)\,,\]
which, by the preceding two equalities, is the desired identity.
\end{proof}

The preceding argument treats Langlands dual pairs. Appendix \ref{sec_annexe} treats pairs related by a central isogeny. Together these cases yield the result for arbitrary pairs of \emph{groupes appariés} with anisotropic centre (Definition \ref{dfn_appariement}).

\begin{cor}[Non-standard weighted fundamental lemma]\label{cor_stab_geo_NS_v3}
Let $G_1,G_2$ be \emph{groupes appariés} satisfying Convention \ref{conv_hyp}, and let $M_1,M_2$ be semi-standard Levi subgroups corresponding under the \emph{appariement} of $G_1$ and $G_2$. Let $a\in\A_{G_1}(k)$ be an $M_1$-elliptic point. Equivalently, $a\in\A_{G_2}(k)$ is an $M_2$-elliptic point. Then
    \[N^\stab_a(G_1) = c^{G_1,G_2}_{M_1,M_2} N^\stab_a(G_2)\,,\]
where $c^{G_1,G_2}_{M_1,M_2}$ is Waldspurger's constant \cite[\S 3.7]{waldspurger_propos_2009}.
\end{cor}
\begin{proof}
If $G_3$ is \emph{apparié} with $G_1,G_2$ and $M_3$ is the corresponding Levi subgroup, then Waldspurger's constant satisfies
    \[c^{G_1,G_2}_{M_1,M_2} = c^{G_1,G_3}_{M_1,M_3}\cdot c^{G_3,G_2}_{M_3,M_2}\,,\]
by definition. The central isogenies $Z(G_i)^0\times G_i^\scc\to G_i$ have degree prime to $p$. The \emph{appariement} induces an \emph{appariement} of the semisimple factors and, after clearing denominators, an isogeny of degree prime to $p$ between the torus factors. By multiplicativity of stable counts and Waldspurger's constants, Lemma \ref{lem_dichotomie} and Construction \ref{cons_chaine} thus reduce the proof to the following two cases.
\begin{enumerate}
    \item $G_1=G,G_2=\hG$ ;
\item The \emph{appariement} is induced by a central isogeny $\varphi:G_2\to G_1$ of degree prime to $p$.
\end{enumerate}
Consider the first case. By Corollary \ref{cor_stab_NS_v2}, we must verify that Waldspurger's constant $c^{G,\hG}_{M,\hM}$ equals \[\frac{|Z_\hG^\Gamma|\,|Z_M^\Gamma/(Z_M^\Gamma)^0|}{|Z_G^\Gamma|\,|Z_\hM^\Gamma/(Z_\hM^\Gamma)^0|}\cdot\frac{\Vol(\fa_M/\cX_*(M))}{\Vol(\fa_\hM/\cX_*(\hM))}\,.\]
This is precisely the identification of Waldspurger's constant in the proof of \cite[Corollary 17.14]{halleck-dube_weighted_2026} (formula (17.2.4) there, applied to $(G_1,G_2)=(G,\hG)$), since $|\pi_0(Z_G^\Gamma)|=|Z_G^\Gamma|$ by anisotropy of the centre.

In the second case, Corollary \ref{cor_iso_stable} applied to $G'=G_2$ and $G=G_1$ gives $N^\stab_a(G_1)=N^\stab_a(G_2)$. Moreover, $\varphi$ identifies the coroots of $G_2$ and $G_1$, and likewise those of $M_2$ and $M_1$. Thus the function $c$ in Definition \ref{dfn_appariement} is identically $1$, and $c^{G_1,G_2}_{M_1,M_2}=1$ \cite[\S 3.7]{waldspurger_propos_2009}, since the constant is a ratio of indices of coroot lattices (see the end of the proof of \cite[Corollary 17.14]{halleck-dube_weighted_2026}).
\end{proof}

\subsubsection{Induction in the standard case}
\begin{cor}\label{cor_stab_lambda_v2}
Let $a\in\A_{M-\elliptique}(k)$, with $M$ a semi-standard Levi subgroup of $G$, and let $\lambda\in(\Sigma_a^G)^\vee$ be $M$-elliptic. We have
\[N^\lambda_a(G) = |Z_{\hM_\lambda}^\Gamma/Z_{\hM}^\Gamma|\sum_{\widehat\cE\in\mathscr E_{\hG,\lambda}(a)}|Z_{\hH_{\widehat{\cE}}}^\Gamma|^{-1} N^\stab_a(H_{\widehat \cE})\,.\]
\end{cor}
\begin{proof}
We may assume $M$ standard, and we argue by induction on $\dim G$. Set
\[\mathcal S \coloneqq c_\hG(\hM)C_{\hM_\lambda}^{-1}\sum_{\kappa:\hmu\to Z_M^\Gamma}\sum_{\lambda'\in\lambda^{-1}\Hom(\hmu,Z_\hM^\Gamma)} |Z_{H_{\cE_{\kappa,\lambda'}}}^\Gamma|^{-1}N^\stab_a(\widehat H_{\cE_{\kappa,\lambda'}})\,.\]
We first relate $C_{M_\lambda}$ to $C_M$. The character lattices of $M$ and $M_\lambda$ coincide as the annihilators of the same space of coroots, compatibly with monodromy. Hence the covolumes $\Vol(\fa_M/\cX_*(M))$ and $\Vol(\fa_{M_\lambda}/\cX_*(M_\lambda))$ agree. Moreover, $Z_M^0=Z_{M_\lambda}^0$ by ellipticity. Thus $C_M = C_{M_\lambda}$.

Fix $\lambda'$. From $Z_M^\Gamma = Z_G^\Gamma (Z_M^0)^\Gamma$ and $Z_{M_{\lambda'}}^\Gamma = Z_{H_{\cE_{\lambda'}}}^\Gamma (Z_{M_{\lambda'}}^0)^\Gamma$ (Lemma \ref{lem_racines}), and since $Z_{M_{\lambda'}}^0=Z_M^0$ (otherwise this term contributes zero), we obtain $Z_{M_{\lambda'}}^\Gamma = Z_{H_{\cE_{\lambda'}}}^\Gamma Z_M^\Gamma$ and then
\[Z_{H_{\cE_{\lambda'}}}^\Gamma/(Z_{H_{\cE_{\lambda'}}}^\Gamma\cap Z_M^\Gamma) = Z_{M_\lambda}^\Gamma/Z_M^\Gamma\,.\]
Taking the quotient of the sum over $\kappa$ by $Z_{H_{\cE_{\lambda'}}}^\Gamma\cap Z_M^\Gamma$ and using $Z_{H_{\cE_{\lambda'}}}^\Gamma$-invariance, we recognize the definition of the normalized stable counts,
\[\begin{aligned}\mathcal S &= c_\hG(\hM) C_{\hM_\lambda}^{-1}|Z_{M_\lambda}^\Gamma/Z_M^\Gamma|^{-1}\sum_{\lambda'\in\lambda^{-1}\Hom(\hmu,Z_\hM^\Gamma)} N^1_a(\hH_{\cE_{\lambda'}})\\
&= c_G(M)C_M^{-1}|Z_{M_\lambda}^\Gamma/Z_M^\Gamma|^{-1}\sum_{\kappa:\hmu\to Z_M^\Gamma} N^\lambda_a(H_{\cE_\kappa})\,,\end{aligned}\]
where the second equality follows from Theorem \ref{thm_stab_lambda}. On the other hand, Corollary \ref{cor_stab_NS_v2} gives
\[\begin{multlined}|Z_{\hM_\lambda}^\Gamma/(Z_{\hM_\lambda}^0)^\Gamma|^{-1} C_{\hM_\lambda} |Z_{H_{\cE_{\kappa,\lambda'}}}^\Gamma|^{-1}N^\stab_a(\hH_{\cE_{\kappa,\lambda'}})\\ = |Z_{M_\lambda}^\Gamma/(Z_{M_\lambda}^0)^\Gamma|^{-1} C_{M_\lambda} |Z_{\widehat H_{\cE_{\kappa,\lambda'}}}^\Gamma|^{-1}N^\stab_a(H_{\cE_{\kappa,\lambda'}})\,,\end{multlined}\]
whence
\[\mathcal S = \frac{|Z_{\hM_\lambda}^\Gamma/Z_\hM^\Gamma|}{|Z_{M_\lambda}^\Gamma/(Z_M^0)^\Gamma|}C_{M_\lambda}\sum_{\kappa:\hmu\to Z_M^\Gamma}\sum_{\lambda'\in\lambda^{-1}\Hom(\hmu,Z_\hM^\Gamma)}|Z_{\widehat H_{\cE_{\kappa,\lambda'}}}^\Gamma|^{-1}N^\stab_a(H_{\cE_{\kappa,\lambda'}})\,.\]
The induction hypothesis, applied to the $\kappa$ not taking values in $Z_G^\Gamma$, gives the result.
\end{proof}

\begin{rmk}
This recovers Halleck-Dubé's global weighted fundamental lemma \cite[Theorem 15.18]{halleck-dube_weighted_2026} (see also \cite[Theorem 15.1.1]{chaudouard_lemme_2012}) via the theorem relating point counts to weighted orbital integrals \cite[Theorem 15.11]{halleck-dube_weighted_2026}. More precisely, we obtain a factor $|Z_{\hH_\cE}^\Gamma|^{-1}$ in place of $|Z_{\hH_\cE}^\Gamma/Z_\hG^\Gamma|^{-1}$ because we have not taken the quotient of the sum by the action of $Z_\hG^\Gamma$. In particular, our theorem requires $G$ to have anisotropic centre. The same arguments as in the proof of \cite[Theorem 15.18]{halleck-dube_weighted_2026} or in \cite[\S 8.6.1]{ngo_lemme_2010} yield the general case. They rely essentially on classical facts about reductive groups.

Similarly, expressing point counts in terms of weighted orbital integrals turns Corollary \ref{cor_stab_geo_NS_v3} into the global non-standard weighted fundamental lemma of Waldspurger and Halleck-Dubé \cite[Corollary 17.14]{halleck-dube_weighted_2026}. The subtle point is to identify the constants $c(J)$, as in \cite[eq. 17.2.3]{halleck-dube_weighted_2026}.
\medskip

Our result allows a more general choice of the point $a$ than the analogous results obtained by perverse sheaf methods cited above, since we do not require $a\in\A^{\mathrm{bon}}$ (see \cite[\S 7.8.4]{ngo_lemme_2010}, \cite[\S 9]{chaudouard_lemme_2012} and \cite[Definition 13.6]{halleck-dube_weighted_2026}).
\end{rmk}

\appendix
\section{Groupes appariés and central isogenies}\label{sec_annexe}

We relate two \emph{groupes appariés} by central isogenies and a single Langlands dual pair.

\subsection{Appariements}\label{ssec_apparies}

For a semisimple group $G$, write $\Phi\subset X^*(\bT)$ for its roots and $Q=\Z\Phi\subset\Lambda=X^*(\bT)\subset P$ for its root, character and weight lattices. The two quotients describe the centre and the fundamental group:
\[
Q\ \underset{X^*(Z_\bG)}{\subset}\ \Lambda\ \underset{\pi_1(\bG)^\vee}{\subset}\ P .
\]
The group is adjoint if $\Lambda=Q$ and simply connected if $\Lambda=P$. A central isogeny $G'\to G$ corresponds to an inclusion $\Lambda_G\subset\Lambda_{G'}$ with quotient $X^*(\ker)$.

\begin{dfn}\label{dfn_appariement}
Let $G_1,G_2$ be two quasi-split reductive $X$-groups with anisotropic centre satisfying Convention \ref{conv_hyp}, split by the same pointed cover $(X',\infty')$ with group $\Gamma$, and let $M_i\subset G_i$ be semi-standard Levi subgroups. An \emph{appariement} of $(G_1,M_1)$ and $(G_2,M_2)$ consists of a $\Gamma$-equivariant isomorphism $\psi:X_*(\bT_1)\otimes\Q\to X_*(\bT_2)\otimes\Q$, a bijection $\tau:\Phi_1\to\Phi_2$ and a function $c:\Phi_1\to\Q_{>0}$ satisfying the following conditions.
\begin{enumerate}
\item For every $\alpha\in\Phi_1$, we have $\psi(\alpha^\vee)=c(\alpha)\,\tau(\alpha)^\vee$ and $ {}^t\psi(\tau(\alpha))=c(\alpha)\,\alpha$.
\item $\tau(\Phi_{M_1})=\Phi_{M_2}$ ;
\item The prime $p$ is good with respect to $\psi$: it divides neither the index of $\psi(X_*(\bT_1))\cap X_*(\bT_2)$ in $\psi(X_*(\bT_1))$ nor its index in $X_*(\bT_2)$ \cite[1.12.5]{ngo_lemme_2010}.
\end{enumerate}
\end{dfn}

For $M_i=G_i$, condition (2) is vacuous. On the simply connected covers this recovers Waldspurger's notion of a non-standard endoscopic triple \cite[1.7]{waldspurger_endoscopie_2008}, with $j_*=\psi$ and $b=c$.

\medskip
\emph{Identifications.} Condition (1) gives $\psi s_\alpha\psi^{-1}=s_{\tau(\alpha)}$, hence a $\Gamma$-equivariant isomorphism $\bW_1\simeq\bW_2$ carrying $W_{M_1}$ to $W_{M_2}$ by (2). From ${}^t\psi(\tau(\alpha))=c(\alpha)\alpha$ we obtain $\langle\tau(\alpha),\psi(\lambda)\rangle=c(\alpha)\langle\alpha,\lambda\rangle$. Thus $\psi$ identifies the Arthur spaces $\fa_{M_1}\simeq\fa_{M_2}$, the walls and the parabolic subgroups with Levi factor $M_i$. We transport $\xi$ via $\psi$. Since $\alpha^\vee$ and $\tau(\alpha)^\vee$ are primitive over $\Zp$ (as $p\neq 2$), we have $c(\alpha)\in\Zp^\times$. By (3), $\psi$ reduces modulo $p$ to an isomorphism $\ft_1\simeq\ft_2$ equivariant under $\bW$ and $\Gamma$. This yields compatible identifications $\fc_{G_1}\simeq\fc_{G_2}$ and $\fc_{M_1}\simeq\fc_{M_2}$ \cite[Lemma 1.12.6]{ngo_lemme_2010}, hence $\A_{G_1}\simeq\A_{G_2}$, respecting the $M_i$-elliptic strata.

\begin{lem}[{\cite[1.7]{waldspurger_endoscopie_2008}}]\label{lem_dichotomie}
On each irreducible component of $\Phi_1$, one of the following holds.
\begin{enumerate}
\item[($=$)] The function $c$ is constant and $\tau$ preserves root lengths.
\item[($\times$)] The bijection $\tau$ exchanges long and short roots, and $c_\ell/c_s=1/r$, where $r\in\{2,3\}$ is the ratio of the squared lengths.
\end{enumerate}
We say that the component is \emph{of type $=$} or \emph{of type $\times$}, respectively.
\end{lem}

Simply laced components are therefore of type $=$. The type depends on the choice of $\psi$ as well as on the groups. Write $G_{i,=}^\scc$ and $G_{i,\times}^\scc$ for the products of the corresponding simple factors of $G_i^\scc$. They are defined over $X$ since $c$ is $\Gamma$-invariant. A Levi subgroup of $G_i^\scc$ containing $\bT$ is the product of its intersections with the two factors.

\begin{example}\label{ex_SL3Sp}
Let $G_1=\SL_3\times\Sp_{2n}$ and $G_2=\PGL_3\times\SO_{2n+1}$, with $n\geq3$, and take $\psi=\id$ in the standard coordinates (\emph{appariement} by eigenvalues). On the symplectic factor, $c(e_i-e_j)=1$ and $c(2e_i)=\tfrac12$: the coroot $e_i$ of $2e_i$ is half the coroot $2e_i$ of $e_i\in B_n$. This factor is therefore of type $\times$, while the factor $\SL_3$ is of type $=$. Construction~\ref{cons_chaine} gives the chain
\[
\SL_3\times\Sp_{2n}\longrightarrow\SL_3\times\PSp_{2n}\ \overset{\mathrm{dual}}{\dashrightarrow}\ \SL_3\times\Spin_{2n+1}\longrightarrow\PGL_3\times\SO_{2n+1}.
\]
\end{example}

\subsection{Factorization of an appariement}\label{sec_chaine}

\begin{cons}\label{cons_chaine}
Let $(G_1,M_1,G_2,M_2,\psi)$ be an \emph{appariement} of semisimple groups. Consider the diagram
\[
\begin{tikzcd}[column sep=large]
G_1 & G_{1,=}^\scc\times G_{1,\times}^\scc \arrow[l,"\pi_1"'] \arrow[r,"\id\times\adj"] & G_{1,=}^\scc\times H \arrow[d,dash,dashed,"\mathrm{dual}"] \\
G_2 & G_{2,=}^\scc\times G_{2,\times}^\scc \arrow[l,"\pi_2"'] & G_{1,=}^\scc\times\hH \arrow[l,"\sim"']
\end{tikzcd}
\]
where $\pi_i$ is the simply connected cover, $H=(G_{1,\times}^\scc)^\adj$, and $\hH$ is the Langlands dual of $H$. We have $\Lambda_\hH=X_*(\bT_H)$ and $\Phi_\hH=\Phi_{1,\times}^\vee$, so $\hH$ is simply connected. Levi subgroups are carried along the diagram by inverse image under central isogenies and, for the dual pair, by $M_H\mapsto\widehat M_H$ with root system $\Phi_{M_H}^\vee$ (Section~\ref{ssec_co_levis}).
\end{cons}

\begin{rmk}[The bottom arrow]\label{rmk_fleche_bas}
The bottom arrow in Construction~\ref{cons_chaine} identifies $G_{1,=}^\scc\times\hH$ with $G_{2,=}^\scc\times G_{2,\times}^\scc$ factor by factor. Since a simply connected root datum is determined by its roots, it suffices to find, on each component, a scalar multiple of $\psi$ carrying the roots of the group on the left to those of $G_2$.
\begin{itemize}
\item \emph{Type $=$.} If $c$ has value $c_j$ on the component, then $c_j^{-1}\psi$ sends $\alpha^\vee$ to $\tau(\alpha)^\vee$.
\item \emph{Type $\times$.} The roots of $\hH$ are the coroots $\alpha^\vee$. Let $\iota_2:X_*(\bT_2)_\Q\to X^*(\bT_2)_\Q$ be the identification given by an invariant form under which short coroots have squared length $2$. Then $\iota_2\psi(\alpha^\vee)=\mu_j\,\tau(\alpha)$ with $\mu_j=\tfrac12c(\alpha)(\tau(\alpha)^\vee,\tau(\alpha)^\vee)$. This scalar is independent of $\alpha$ since $c_\ell/c_s=1/r$ (Lemma~\ref{lem_dichotomie}), and is a unit of $\Zp$ since $p\nmid r$.
\end{itemize}
The homotheties used in this identification
are realized, after reduction modulo $p$, by
multiplying the Higgs field and the marking
by a unit on each factor. They preserve
parabolic reductions and their degrees.
\end{rmk}

\medskip
On character lattices, the chain changes only $\Lambda$ inside $P_1=P_=\oplus P_\times$:
\[
\Lambda_{G_1}\ \underset{\pi_1(\bG_1)^\vee}{\subset}\ P_=\oplus P_\times\ \underset{P_\times/Q_\times}{\supset}\ P_=\oplus Q_\times=\Lambda_{G_{1,=}^\scc\times H}.
\]
The type-$=$ part remains simply connected. The type-$\times$ part goes from $P_\times$ to $Q_\times$, so that $\hH$ is simply connected.

The Hitchin fibration, Picard stack and stable counts of a product are the products of the corresponding objects for the factors. The comparison of $G_1$ and $G_2$ thus factors along the diagram. The vertical arrow is a Langlands dual pair, treated in Theorem~\ref{thm_stab_NS}, with the factor $G_{1,=}^\scc$ fixed. The arrows $\pi_1$, $\id\times\adj$ and $\pi_2$ are central isogenies, treated in Theorem~\ref{thm_iso_centrale}.

\medskip
\emph{Notation.} Let $\varphi:G'\to G$ be a central isogeny of degree prime to $p$ between quasi-split reductive $X$-groups with anisotropic centre satisfying Convention \ref{conv_hyp}. Its kernel $K$ is finite étale of order prime to $p$. We identify the Hitchin bases via $d\varphi$. Let $M$ be a semi-standard Levi subgroup of $G$ and set $M'=\varphi^{-1}(M)$. We identify $\fa_{M'}=\fa_M$ and fix $a\in\A_{M-\elliptique}(k)$. Write
\[
f:B_{M'}=\pi_0(\Bun_{M'^{\mathrm{ab}}})\longrightarrow B_M=\pi_0(\Bun_{M^{\mathrm{ab}}})
\]
for the map induced by $M'^{\mathrm{ab}}\to M^{\mathrm{ab}}$. Its kernel and cokernel are finite. We define the following ratio of their orders: $\chi(f)=|\mathrm{coker}\,f|/|\ker f|$.

\begin{thm}\label{thm_iso_centrale}
For $\xi$ in general position, we have
\[
\#^\stab\sfM^\xi_{G,a}(k)=\chi(f)\,\#^\stab\sfM^{\xi}_{G',a}(k).
\]
\end{thm}

The anisotropic case is proved in Section~\ref{ssec_iso_anisotrope} (Corollary~\ref{cor_iso_anisotrope}) using central descent. The weighted case is proved in Section~\ref{ssec_iso_pondere} by further accounting for the map $f$ on abelianizations.

\subsection{Central isogenies in the anisotropic case}\label{ssec_iso_anisotrope}

Keep the notation of Theorem~\ref{thm_iso_centrale} and suppose $M=G$. Write $J=J_{G,a}$, $\cP=\mathrm{Bun}_J$ and $\cM=\cM_{G,a}$, and use $J',\cP',\cM'$ for the corresponding objects for $G'$. Set $[\mathfrak g_D/G]_a=X\times_{a,\fc_{G,D}}[\mathfrak g_D/G]$, so that $\cM=\mathrm{Map}_X(X,[\mathfrak g_D/G]_a)$. Finally, $\cE_K=\mathrm{Map}_X(X,B^2_XK)$ is the Picard $2$-stack of $K$-gerbes.

We carry out descent \emph{before} rigidification. The lifts of a $G$-torsor to $G'$ form a $K$-gerbe, which disappears from view after rigidifying by $Z(X,G')$ and $Z(X,G)$. We pass to $\sfM$ and $\sfP$ in Proposition~\ref{prop_iso_quotient}.

\begin{lem}[Descent]\label{lem_iso_descente}
\begin{enumerate}
\item There is an exact sequence $1\to K\to J'\to J\to1$ of smooth group schemes over $X$ and a commutative diagram whose rows are fibre sequences
\[
\begin{tikzcd}[row sep=small]
B_XJ'\arrow[r]\arrow[dd] & B_XJ\arrow[dr]\arrow[dd] & \\
 & & B^2_XK\\
{[\mathfrak g_D/G']_a}\arrow[r] & {[\mathfrak g_D/G]_a}\arrow[ur,"\ob"'] &
\end{tikzcd}
\]
where the vertical arrows are the orbits of the Kostant section.
\item Applying $\mathrm{Map}_X(X,-)$ gives compatible fibre sequences
\[
\cP'\longrightarrow\cP\xrightarrow{\ \partial\ }\cE_K,\qquad
\cM'\longrightarrow\cM\xrightarrow{\ \ob\ }\cE_K,\qquad \ob(u\cdot m)\simeq\partial(u)+\ob(m).
\]
\end{enumerate}
\end{lem}

\begin{proof}
For a regular section $Y'$ of $\mathfrak g$, we have $Z_{G'}(Y')=G'\times_GZ_G(d\varphi(Y'))$, since $d\varphi$ is an equivariant isomorphism. Thus the regular centralizers form the stated exact sequence over the entire curve. Since $K$ is central and acts trivially on $\mathfrak g$, the map $[\mathfrak g_D/G']\to[\mathfrak g_D/G]$ is a $K$-gerbe, and $\mathrm{Map}_X(X,-)$ preserves fibre sequences.
\end{proof}

It remains to show that the boundary map is surjective. At the marked point $\infty$, the group $J$ is the split torus $\bT$, and Abel--Jacobi modifications at $\infty$ produce every boundary class.

\begin{lem}[Surjectivity of the boundary map]\label{lem_iso_bord}
The morphism $\partial:\cP\to\cE_K$ is surjective on the sheaves $\pi_0$.
\end{lem}

\begin{proof}
The sheaf $\pi_0(\cE_K)$ is $R^2p_*K$, where $p:X\to\Spec k$. It is finite étale, so it suffices to work over $\bar k$. The isogeny $\bT'\to\bT$ induces an injection $\bbX_*(\bT')\to\bbX_*(\bT)$ with finite cokernel $K_\infty(-1)=\Hom(\hmu,K_\infty)$.

Since $X_{\bar k}\setminus\{\infty\}$ is an affine curve, $H^2(X_{\bar k}\setminus\{\infty\},K)=0$. The localization exact sequence therefore gives the surjectivity of $i_{\infty,*}:H^2_{\infty}(X_{\bar k},K)\to H^2(X_{\bar k},K)$. By purity, $H^2_{\infty}(X_{\bar k},K)=K_\infty(-1)$.

Since $J_\infty=\bT$ and $J'_\infty=\bT'$, localization at $\infty$ gives the following square, which commutes up to sign.
\[
\begin{tikzcd}[column sep=large]
\bbX_*(\bT)\arrow[r,two heads]\arrow[d,"\AJ_\infty"'] & K_\infty(-1)\arrow[d,"i_{\infty,*}"]\\
\pi_0(\cP_{\bar k})\arrow[r,"\partial"] & H^2(X_{\bar k},K).
\end{tikzcd}
\]
The composite $\bbX_*(\bT)\to K_\infty(-1)\to H^2(X_{\bar k},K)$ is surjective, so $\partial$ is surjective as well.
\end{proof}

\begin{prop}\label{prop_iso_quotient}
There are natural equivalences
\[
[\sfM_{G',a}/\sfP_{G',a}]\simeq[\cM'/\cP']\xrightarrow{\ \sim\ }[\cM/\cP]\simeq[\sfM_{G,a}/\sfP_{G,a}],
\]
where $\sfP_{G,a}$ is the rigidification of $\cP$ (denoted $\sfP^{\mathrm{tot}}$ in Section~\ref{ssec_detorsion}).
\end{prop}

\begin{proof}
By Lemma \ref{lem_iso_descente}, $\cM'=\ob^{-1}(0)$ and $\cP'=\ker\partial$ in the homotopical sense. By Lemma \ref{lem_iso_bord}, $\cP$ acts transitively on the fibres of $\ob$, hence
\[
[\cM/\cP]\simeq[\ob^{-1}(0)/\ker\partial]=[\cM'/\cP'].
\]
Rigidification by $Z(X,G)$, which acts on objects of $\cM$ through $J$, leaves the quotient unchanged.
\end{proof}

\begin{lem}\label{lem_iso_comptage_stable}
Let $\mathscr P/k$ be a smooth commutative algebraic group with finite constant component group $A=\pi_0(\mathscr P)$ acting on a stack $\mathscr X/k$ as in Lemma~\ref{lem_fourier}. If the point counts are finite, then
\[
\#^\stab\mathscr X(k)=|\mathscr P^0(k)|\,\#[\mathscr X/\mathscr P](k).
\]
\end{lem}
\begin{proof}
Lang's theorem gives $H^1(k,\mathscr P)\simeq H^1(k,A)\simeq A$ and $|\mathscr P(k)|=|A|\,|\mathscr P^0(k)|$. The groupoid $[\mathscr X/\mathscr P](k)$ decomposes by torsor class into the quotient groupoids of $\mathscr X^t(k)$ by $\mathscr P(k)$ for $t\in A$. The sum is independent of the convention for twisting. Thus
\[
\#[\mathscr X/\mathscr P](k)=\frac{1}{|\mathscr P(k)|}\sum_{t\in A}\#\mathscr X^t(k)=\frac{\#^\stab\mathscr X(k)}{|\mathscr P^0(k)|},
\]
with the last equality given by the Fourier formula of Lemma~\ref{lem_fourier}, taken from \cite[Lemma 6.6]{groechenig_geometric_2020}.
\end{proof}

\begin{cor}[The anisotropic case]\label{cor_iso_anisotrope}
If $a\in\A_{G-\elliptique}(k)$, then $\#^\stab\sfM_{G',a}(k)=\#^\stab\sfM_{G,a}(k)$.
\end{cor}

\begin{proof}
Here $\Sigma_a^G=(\bbX_*)_{W_a}$ surjects onto $\pi_0(\sfP_{G,a})$, and Lemma~\ref{lem_iso_comptage_stable} gives
\[
\#^\stab\sfM_{G,a}(k)=\#\sfP^0_{G,a}(k)\cdot\#[\sfM_{G,a}/\sfP_{G,a}](k),
\]
and similarly for $G'$. To apply Lemma \ref{lem_iso_comptage_stable}, we need $\sfP_{G,a}$ to be an algebraic group. We may assume this after rigidifying $\sfP_{G,a}$ and $\sfM_{G,a}$ by the automorphism group $\Aut_{\sfP_{G,a}(k)}(1)$, which does not change the count. The morphism $\sfP^0_{G',a}\to\sfP^0_{G,a}$ is an isogeny, so $\#\sfP^0_{G',a}(k)=\#\sfP^0_{G,a}(k)$. Indeed, more generally, let $H_1,H_2$ be connected commutative $k$-groups and let $\phi:H_1\to H_2$ be an isogeny. We obtain an exact sequence
\[1\to (\ker\phi)(k)\to H_1(k)\to H_2(k)\to H^1(k,\ker\phi)\to H^1(k,H_1)\,.\]
Lang's theorem gives $H^1(k,H_1)=1$ and $|(\ker\phi)(k)| = |H^1(k,\ker\phi)|$, so $|H_1(k)|=|H_2(k)|$. The result now follows from Proposition~\ref{prop_iso_quotient}.
\end{proof}

\subsection{Central isogenies in the weighted case}\label{ssec_iso_pondere}

Now let $M$ be arbitrary. The component group $\pi_0(\sfP_{G,a})$ can be infinite, and $\sfP_{G,a}$ need not preserve $\sfM^\xi_{G,a}$. We replace $\sfP_{G,a}$ by a Picard substack that preserves the truncation and whose quotient still computes the stable count. Its quotient in $\sfP_{G,a}$ is a discrete group $B_M$, and $f$ measures the discrepancy between these groups for $G'$ and $G$.

\subsubsection{Reformulation of \S\ref{ssec_detorsion}}
We apply \S\ref{ssec_detorsion} to the trivial datum $H=G$, $L=M$, $a_H=a$. The morphism $p:J\to M^{\mathrm{ab}}$ gives a morphism $p:\sfP_{G,a}\to\mathsf B$ to the rigidification of $\mathrm{Bun}_{M^{\mathrm{ab}}}$, inducing $p:\pi_0(\sfP_{G,a})\to B_M=\pi_0(\mathsf B)$. This last map is surjective by Fact \ref{fact_detorsion} (2) and the surjectivity of the Abel--Jacobi map. Its kernel is the image of $\Sigma_a^G$ by Fact \ref{fact_detorsion} (2). The degree relative to $M$ factors through $p$.

\begin{dfn}\label{dfn_iso_stable}
We define the \emph{stable Picard stack} $\sfP^\stab_{G,a}$ to be the kernel of the composite
$\sfP_{G,a}\to\pi_0(\sfP_{G,a})\xrightarrow{p} B_M$.
\end{dfn}

The following diagram has exact rows and columns.
\[
\begin{tikzcd}
 & \sfP^\stab_{G,a}\arrow[d,hook]\arrow[dr,hook] & & & \\
0\arrow[r] & \sfP^1_{G,a}\arrow[r]\arrow[d,"p"] & \sfP_{G,a}\arrow[r,"\deg_M"]\arrow[d,"p"] & \cX_*(M)\arrow[r]\arrow[d,equal] & 0\\
0\arrow[r] & (B_M)_{\mathrm{tor}}\arrow[r] & B_M\arrow[r] & \cX_*(M)\arrow[r] & 0
\end{tikzcd}
\]
Surjectivity of the degree map follows from Abel--Jacobi modifications as in Section~\ref{ssec_hitchin} (rational points). In particular, $\sfP^\stab_{G,a}\subset\sfP^1_{G,a}$ preserves $\sfM^\xi_{G,a}$. Since $\pi_0(\sfP^\stab_{G,a})$ is the image of $\Sigma_a^G$, Lemma~\ref{lem_iso_comptage_stable} gives
\begin{equation}\label{eq_iso_stable}
\#^\stab\sfM^\xi_{G,a}(k)=\#\sfP^0_{G,a}(k)\cdot\#[\sfM^\xi_{G,a}/\sfP^\stab_{G,a}](k).
\end{equation}
The same statements hold for $G'$ and $M'$.

\subsubsection{Parabolic degrees and central isogenies}
Fix $P\in\cP_G(M)$ and $P'=\varphi^{-1}(P)$. For a field $k'\supset k$ and $m\in\sfM_{G,a}(k')$, let $m_P$ be the unique $(e,P)$-reduction of $m$ (Section~\ref{ssec_co_convexes}). Set
\[
d_P(m)=[m_P\times^PM^{\mathrm{ab}}]\in B_M .
\]
Uniqueness of the reduction and naturality of $J\to M^{\mathrm{ab}}$ give
\begin{equation}\label{eq_iso_dP}
d_P(u\cdot m)=d_P(m)+p(u),\qquad d_P(\varphi_*m')=f(d_{P'}(m')).
\end{equation}

\begin{rmk}[Compatibility of convex sets]\label{rmk_iso_convexes}
Since $G'/P'=G/P$, the parabolic reductions of $m'$ and $\varphi_*m'$ correspond, as do their degrees under $\fa_{M'}=\fa_M$. Thus $\mathscr C_{m'}=\mathscr C_{\varphi_*m'}$, and the truncation on the $G'$ side is the inverse image of that on the $G$ side.
\end{rmk}

\begin{prop}\label{prop_iso_carre}
\begin{enumerate}
\item The map $[\sfM_{G',a}/\sfP^\stab_{G',a}]\to[\sfM_{G,a}/\sfP^\stab_{G,a}]$ induces an equivalence of stacks
\[
[\sfM_{G',a}/\sfP^\stab_{G',a}]\times^{B_{M'},f}B_M\xrightarrow{\ \sim\ }[\sfM_{G,a}/\sfP^\stab_{G,a}].
\]
\item For every finite field extension $k'\supset k$, the square of groupoids
\[
\begin{tikzcd}[column sep=large,row sep=large]
{[\sfM^{\xi}_{G',a}/\sfP^\stab_{G',a}](k')}\arrow[r]\arrow[d,"d_{P'}"'] & {[\sfM^\xi_{G,a}/\sfP^\stab_{G,a}](k')}\arrow[d,"d_P"]\\
B_{M'}\arrow[r,"f"'] & B_M
\end{tikzcd}
\]
is $2$-Cartesian.
\end{enumerate}
\end{prop}

\begin{proof}
(1) Both sides are $B_M$-torsors over $[\sfM_{G,a}/\sfP_{G,a}]$, since $\sfP_{G,a}/\sfP^\stab_{G,a}=B_M$, and Proposition \ref{prop_iso_quotient} identifies the bases. The map is $f$-equivariant and is therefore an isomorphism of torsors.

(2) On the groupoids of points, $d_P$ and $d_{P'}$ trivialize the untruncated torsors by equivariance and compatibility with Frobenius. In these trivializations the map in (1) is $(\mathrm{id},f)$. Compatibility of the convex sets (Remark \ref{rmk_iso_convexes}) allows us to restrict this square to the $\xi$-stable loci.
\end{proof}

\subsubsection{Proof of Theorem~\ref{thm_iso_centrale}}
\begin{proof}
The case $M=G$ is Corollary~\ref{cor_iso_anisotrope}. For $c\in\mathrm{coker}\,f$, write $[\sfM^\xi_{G,a}/\sfP^\stab_{G,a}](k)_c$ for the full subgroupoid of objects $x$ for which $d_P(x)\in c$. The fibres of $f$ over its image have $|\ker f|$ elements, so Proposition~\ref{prop_iso_carre} gives
\begin{equation}\label{eq_iso_classe_nulle}
\#[\sfM^{\xi}_{G',a}/\sfP^\stab_{G',a}](k)=|\ker f|\cdot\#[\sfM^\xi_{G,a}/\sfP^\stab_{G,a}](k)_0 .
\end{equation}
For each $c$, choose $b_c\in c$ and a rational Abel--Jacobi modification $u_c$ such that $p(u_c)=b_c$, and set $v_c=\deg_M(u_c)$. By \eqref{eq_iso_dP} and $\mathscr C_{u\cdot m}=\mathscr C_m-\deg_M(u)$, translation by $u_c$ induces an equivalence
\[
[\sfM^{\xi+v_c}_{G,a}/\sfP^\stab_{G,a}](k)_0\xrightarrow{\ \sim\ }[\sfM^\xi_{G,a}/\sfP^\stab_{G,a}](k)_c .
\]
After perturbing $\xi$, we may assume that the finitely many parameters $\xi+v_c$ are in general position. Applying \eqref{eq_iso_classe_nulle} to $\xi+v_c$ and then \eqref{eq_iso_stable} to $G'$ gives
\[
\#[\sfM^\xi_{G,a}/\sfP^\stab_{G,a}](k)_c
=\frac{\#^\stab\sfM^{\xi+v_c}_{G',a}(k)}{|\ker f|\,\#\sfP^0_{G',a}(k)}
=\frac{\#^\stab\sfM^{\xi}_{G',a}(k)}{|\ker f|\,\#\sfP^0_{G',a}(k)} ,
\]
where the second equality follows because the right-hand side of Halleck-Dubé's counting formula \cite[Theorem 15.11]{halleck-dube_weighted_2026} is independent of $\xi$. We sum over $c\in\mathrm{coker}\,f$ and apply \eqref{eq_iso_stable} to $G$ with $\#\sfP^0_{G',a}(k)=\#\sfP^0_{G,a}(k)$. Since both sides are independent of $\xi$, the equality holds for every $\xi$ in general position.
\end{proof}
\medskip

We conclude by computing $\chi(f)$.

\begin{cor}\label{cor_iso_normalise}\label{cor_iso_stable}
Under the hypotheses of Theorem \ref{thm_iso_centrale}, we have $\chi(f)=C_{M'}/C_M$, hence $N^1_a(G)=N^1_a(G')$ and $N^\stab_a(G)=N^\stab_a(G')$.
\end{cor}
\begin{proof} By Lemma \ref{lem_racines} (2), we have $|(B_M)_{\mathrm{tor}}|=|(Z^0_{\hM})^\Gamma/(Z^\Gamma_{\hM})^0|$, so $$C_M=\frac{\Vol(\fa_M/\cX_*(M))}{|(B_M)_{\mathrm{tor}}|},$$ and similarly for $M'$. Since the characteristic $\chi$ is multiplicative, the exact sequence
\[0\to(B_M)_{\mathrm{tor}}\to B_M\to\cX_*(M)\to 0\]
gives
\[
\chi(f)=\frac{|(B_M)_{\mathrm{tor}}|}{|(B_{M'})_{\mathrm{tor}}|}\,[\cX_*(M):\cX_*(M')]=\frac{C_{M'}}{C_M}.
\]
The Hitchin stacks for $G$ and $G'$ have the same dimension, so the equality of the counts $N^1$ follows from Theorem \ref{thm_iso_centrale}. Equality of the stable counts follows by induction.
\end{proof}

{\raggedright\printbibliography}

\bigskip
\noindent\textsc{Department of Mathematics, University of Chicago,
Chicago, IL 60637, USA.}\\
\textit{Email address:} \texttt{gratien@uchicago.edu}

\medskip
\noindent\textsc{Université de Lille, CNRS, UMR 8524,\\
Laboratoire Paul Painlevé, 59655 Villeneuve-d'Ascq, France.}\\
\textit{Email address:} \texttt{xavier.pige@univ-lille.fr}

\end{document}